\documentclass[11pt,a4paper]{article}
\usepackage[T1]{fontenc}
\usepackage[margin=25mm,top=23mm,bottom=24mm,footskip=12mm]{geometry}
\usepackage{amsmath,amssymb,amsthm,mathtools}
\usepackage{newtxtext,newtxmath,bm}
\let\le\leqslant
\let\ge\geqslant
\usepackage{microtype}
\usepackage{enumitem,needspace,etoolbox}
\usepackage{xcolor}
\usepackage[hidelinks,unicode,bookmarksnumbered,breaklinks,hyperfootnotes=false]{hyperref}
\hypersetup{
 pdftitle={Endpoint estimates and counterexamples for singular integrals with odd kernels in L(log log L)ᵝ},
 pdfauthor={Dang Zheng, Jinyu Jiang},
 pdfsubject={Singular integrals, spherical Hardy spaces and weak type (1,1)},
 pdflang={en}
}
\title{Endpoint estimates and counterexamples for\\[3pt]singular integrals with odd kernels in $L(\log\log L)^\beta$}
\author{Dang Zheng \and Jinyu Jiang}
\date{}
\numberwithin{equation}{section}
\allowdisplaybreaks[1]
\setlist[enumerate]{leftmargin=2.6em,label=\textup{(\roman*)},itemsep=2pt,parsep=0pt,topsep=3pt}
\setlist[itemize]{leftmargin=2.25em,itemsep=2pt,parsep=0pt,topsep=3pt}
\theoremstyle{plain}
\newtheorem{theorem}{Theorem}[section]
\newtheorem{lemma}[theorem]{Lemma}

\theoremstyle{definition}

\theoremstyle{remark}
\newtheorem*{introremark}{Remark}
\newcommand{\R}{\mathbb R}

\newcommand{\Z}{\mathbb Z}
\newcommand{\N}{\mathbb N}
\newcommand{\T}{\mathbb T}
\newcommand{\Sn}{S^{n-1}}
\newcommand{\dd}{\,\mathrm{d}}
\DeclareMathOperator{\supp}{supp}
\DeclareMathOperator{\sgn}{sgn}

\AtBeginEnvironment{theorem}{\Needspace{5\baselineskip}}
\AtBeginEnvironment{lemma}{\Needspace{4\baselineskip}}
\AtBeginEnvironment{proposition}{\Needspace{4\baselineskip}}

\newcommand{\E}{\mathbb E}
\newcommand{\Prob}{\mathbb P}
\newcommand{\Om}{\Omega}
\newcommand{\ind}{\chi}
\newcommand{\HH}{\mathcal H}
\newcommand{\LL}{\mathcal L}
\newcommand{\bx}{\mathbf X}
\newcommand{\by}{\mathbf Y}
\newcommand{\ii}{\mathrm i}
\newcommand{\wh}{\widehat}
\newcommand{\cE}{\mathcal E}
\newcommand{\cM}{\mathcal M}

\begin{document}

\renewenvironment{abstract}
  {\small{\centering\bfseries\abstractname\par}\smallskip\noindent}
  {\par}

\makeatletter
{\centering\LARGE\bfseries\boldmath\@title\par}
\makeatother
\vspace{8pt}
\begingroup
\centering\large
Dang Zheng\textsuperscript{1,*}\hspace{1.6em}Jinyu Jiang\textsuperscript{1}\par
\endgroup
\begingroup
\renewcommand{\thefootnote}{}
\footnotetext{%
  \begin{tabular}[t]{@{}r@{\hspace{.35em}}l@{}}
    \textsuperscript{1} & School of Mathematical Sciences, Zhejiang Normal University, Jinhua 321004, China.\\
    \textsuperscript{*} & \textit{Corresponding author.} Dang Zheng, \href{mailto:202520500542@zjnu.edu.cn}{\texttt{202520500542@zjnu.edu.cn}}.\\
    & J.~Jiang\quad \href{mailto:jyjiang@zjnu.edu.cn}{\texttt{jyjiang@zjnu.edu.cn}}
  \end{tabular}}
\endgroup
\vspace{8pt}

\begin{abstract}
For every $n\ge2$ we construct two real odd kernels in $H^1(S^{n-1})$. The first belongs to $L(\log\log L)^\beta$ for every $0\le\beta<1/2$. Its principal value fails weak type $(1,1)$, and its rough maximal operator fails restricted weak type $(1,1)$. The second belongs to $L(\log\log L)^\beta$ for every $0\le\beta<1$. Its principal value extends boundedly from $L^1$ to $L^{1,\infty}$, but its maximal truncation and rough maximal operator both fail restricted weak type $(1,1)$. In the plane we prove that $T_\Omega^*$ maps $H^1(\mathbb{R}^2)$ to $L^{1,\infty}(\mathbb{R}^2)$ for every odd $\Omega\in L\log\log L(S^1)$.
\end{abstract}

\smallskip
{\small\noindent\textit{2020 Mathematics Subject Classification.} Primary 42B20, secondary 42B25, 42B30.\par
\par}

\section{Introduction}\label{sec:intro}
Let $n\ge2$ and let $\sigma$ denote surface measure on $\Sn$. Given a mean-zero $\Omega\in L^1(\Sn)$, put $y'=y/|y|$ and $K_\Omega(y)=|y|^{-n}\Omega(y')$ for $y\ne0$. For $r>0$ define
\begin{equation}\label{eq:def-TOmega-pv}
\begin{aligned}
 T_\Omega^r f(x)&=\int_{|y|>r}K_\Omega(y)f(x-y)\dd y,
 &T_\Omega^*f(x)&=\sup_{r>0}|T_\Omega^r f(x)|,\\
 A_r^\Omega f(x)&=\frac1{r^n}\int_{|y|<r}|\Omega(y')|\,|f(x-y)|\dd y,
 &M_\Omega f(x)&=\sup_{r>0} A_r^\Omega f(x).
\end{aligned}
\end{equation}
For $f\in C_c^\infty(\R^n)$, cancellation gives $T_\Omega f(x)=\lim_{r\downarrow0}T_\Omega^r f(x)$ at every $x$. The weak type $(1,1)$ estimate
\[
 \|T_\Omega f\|_{1,\infty}\le C_\Omega\|f\|_1
 \qquad(f\in C_c^\infty(\R^n)),
\]
yields a unique continuous extension from $L^1(\R^n)$ to $L^{1,\infty}(\R^n)$.

In the plane, Hofmann~\cite{Hof} proved weak type $(1,1)$ for $T_\Omega$ when $\Omega\in L^q(S^1)$, $q>1$, and Christ and Rubio de Francia~\cite{CRdF1988} obtained the $L\log L$ estimate. Seeger~\cite{Seeger1996} proved the latter in all dimensions and Tao~\cite[Corollary~1.3]{Tao} extended it to homogeneous groups.

For $T_\Omega^*$, Di Plinio, Hyt\"onen and Li~\cite{DHL} proved sparse bounds for bounded kernels. Under the assumption $\Omega\in L\log L(\Sn)$, Bhojak and Mohanty~\cite[Theorem~1.1]{BM} obtained a distributional estimate with $L\log\log L$ growth in the input, and Lai~\cite[Theorem~1.1]{Lai2025} proved weak type $(1,1)$. Under the same assumption Bhojak and Shrivastava~\cite[Theorem~3.1]{BS} proved weak type $(1,1)$ for the $q$-variation of the truncations, $q>2$.

For even kernels the multiplier test of Calder\'on and Zygmund~\cite[pp.~289--290]{CZ1956} and Weiss and Zygmund~\cite[p.~102]{WZ1965} shows that weak type $(1,1)$ and strong type $(p,p)$ for all $1<p<\infty$ can fail under the weaker assumption $\Omega\in L(\log L)^\alpha$, $0\le\alpha<1$. For each Young function $\Phi(t)=o(t\log t)$ at infinity, Bhojak~\cite[Theorem~2]{Bhojak} constructed a planar kernel in $\Phi(L)$ for which $T_\Omega$ is bounded on $L^2$ and fails weak type $(1,1)$.

For odd kernels, Calder\'on and Zygmund~\cite[Theorem~1]{CZ1956} proved that $\Omega\in L^1(\Sn)$ suffices for both strong $(p,p)$ bounds when $1<p<\infty$. In the plane, Chen, Fan, Wang and Zheng~\cite[Theorems~1.3 and~1.4]{CFWZ} obtained sufficient conditions in terms of decompositions over arcs and an even $H^1$ counterexample.

Christ~\cite{Christ} proved weak type $(1,1)$ for $M_\Omega$ in the plane for $\Omega\in L^q(S^1)$, $q>1$. Christ and Rubio de Francia~\cite{CRdF1988} obtained the $L\log L$ estimate in every dimension. Chen, Ji and Wang~\cite{ChenJiWang2026} and Sun~\cite{Sun} gave counterexamples for integrable kernels. Sun's kernel belongs to $L(\log\log L)^\beta$ for every $0\le\beta<1$ and fails even the restricted weak type estimate. We write
\[
 \ell_2(t)=\log\log(e^e+t),\qquad \ell_3(t)=\log(e+\ell_2(t)),
\]
\[
 \Omega\in L(\log\log L)^\beta(\Sn)
 \quad\Longleftrightarrow\quad
 \int_{\Sn}|\Omega|\ell_2(|\Omega|)^\beta\dd\sigma<\infty .
\]

At $p=1$ we consider two questions. Here $H^1(\Sn)$ is the real Hardy space on the sphere~\cite{CW}. The first question appears in Grafakos and Stefanov~\cite[Tables~2 and~3]{GS}.
\begin{enumerate}[label=\textup{(\arabic*)},ref=(\arabic*)]
\item\label{q:hardy} If $\Omega\in H^1(\Sn)$ has mean zero, are $T_\Omega$ and $T_\Omega^*$ of weak type $(1,1)$? Do these estimates hold for every odd $\Omega\in L^1(\Sn)$?
\item\label{q:odd} For which $0<\alpha<1$ does every odd $\Omega\in L(\log L)^\alpha(\Sn)$ give a weak type $(1,1)$ estimate for $T_\Omega$? What is the corresponding range for $T_\Omega^*$?
\end{enumerate}

\Needspace{11\baselineskip}
Lai and Mi~\cite[Theorem~1.1(i)]{LaiMi2026} answered both parts of Question~\ref{q:hardy} in the negative. They constructed odd and even counterexamples in $H^1(\Sn)$. Since $H^1(\Sn)\subset L^1(\Sn)$, their odd kernel also gives a counterexample for integrable odd kernels.

Motivated by Question~\ref{q:odd}, we give a different construction of an odd counterexample in a proper subspace of $H^1(\Sn)$. The kernel also belongs to $L(\log\log L)^\beta(\Sn)$ for every $0<\beta<1/2$. The sharp ranges of $\alpha$ in Question~\ref{q:odd} remain open.

\begin{theorem}\label{thm:main-H1-pv}
For every $n\ge2$ there exists a real odd kernel
\[
 \Omega\in H^1(\Sn)\cap\bigcap_{0\le\beta<1/2}L(\log\log L)^\beta(\Sn)
\]
such that
\begin{equation}\label{eq:fail}
 \sup_{\substack{0\le f\in C_c^\infty(\R^n)\\\|f\|_1=1}}\|T_\Om f\|_{1,\infty}
 =\sup_{\substack{0\le f\in C_c^\infty(\R^n)\\\|f\|_1=1}}\|T_\Om^* f\|_{1,\infty}
 =\sup_{0<|E|<\infty}\frac{\|M_\Om\ind_E\|_{1,\infty}}{|E|}
 =\infty .
\end{equation}
\end{theorem}

\begin{introremark}
The kernel in Theorem~\ref{thm:main-H1-pv} satisfies the stronger estimate
\begin{equation}\label{eq:log}
 \int_{\Sn}|\Omega|\,
 \frac{\ell_2(|\Omega|)^{1/2}}{\ell_3(|\Omega|)^{1/2+\epsilon}}\dd\sigma<\infty
 \qquad(\epsilon>0).
\end{equation}
For this kernel $\int_{\Sn}|\Omega|\ell_2(|\Omega|)^{1/2}\dd\sigma=\infty$.
\end{introremark}

The next example separates the weak type $(1,1)$ behavior of $T_\Omega$ from that of $T_\Omega^*$ and $M_\Omega$.
\begin{theorem}\label{thm:separation}
For every $n\ge2$ there exists a real odd kernel
\[
 \Omega\in H^1(\Sn)\cap\bigcap_{0\le\beta<1}L(\log\log L)^\beta(\Sn)
\]
such that
\[
 \|T_\Omega f\|_{1,\infty}\le C_n\|f\|_1
 \quad(f\in C_c^\infty(\R^n)),\qquad
 \sup_{0<|E|<\infty}\frac{\|M_\Omega\chi_E\|_{1,\infty}}{|E|}=\infty .
\]
The maximal truncation $T_\Omega^*$ also fails restricted weak type $(1,1)$.
\end{theorem}
\begin{introremark}
\textup{(i)} For odd kernels in $H^1(\Sn)\cap L(\log\log L)^\beta(\Sn)$, Theorems~\ref{thm:main-H1-pv} and~\ref{thm:separation} give the following necessary conditions on $\beta$ for weak type $(1,1)$ to hold throughout this class.

\[
 T_\Omega:\quad\beta\ge\tfrac12,\qquad
 T_\Omega^*:\quad\beta\ge1,\qquad
 M_\Omega:\quad\beta\ge1.
\]
For $L^1(\R^n)$ inputs the sufficiency of each condition remains open.

\smallskip\noindent\textup{(ii)} In Theorem~\ref{thm:separation}, $\Omega(\theta)=\sgn(\theta_2)G(\theta)$, where $G$ is Sun's nonnegative kernel~\cite[(19)]{Sun}. Thus $M_\Omega=M_G$. The estimate for $T_\Omega$ extends by density.
\end{introremark}

For $\Omega\in L(\log L)^2(\Sn)$ of mean zero, Seeger and Tao~\cite[Theorem~1.1]{ST} proved that $T_\Omega$ maps $H^1(\R^n)$ into $L^{1,2}(\R^n)$. For planar inputs in the real Hardy space $H^1(\R^2)$, the exponent $\beta=1$ suffices for maximal truncations. We use the Luxemburg norm
\[
 \|\Omega\|_{L\log\log L(S^1)}
 =\inf\left\{a>0:\int_{S^1}\frac{|\Omega|}{a}
 \ell_2\!\left(\frac{|\Omega|}{a}\right)\dd\sigma\le1\right\}.
\]

\begin{theorem}\label{thm:hardy-input}
Let $\Omega\in L\log\log L(S^1)$ be odd. For every $f\in H^1(\R^2)$,
\begin{equation}\label{eq:hardy-input}
 \|T_\Omega^* f\|_{1,\infty}
 \lesssim \|\Omega\|_{L\log\log L(S^1)}\,\|f\|_{H^1(\R^2)} .
\end{equation}
\end{theorem}

Section~\ref{sec:prelim} collects the lemmas. Sections~\ref{sec:singular}, \ref{sec:separation} and~\ref{sec:planar-hardy} prove Theorems~\ref{thm:main-H1-pv}, \ref{thm:separation} and~\ref{thm:hardy-input}, respectively.

\smallskip\noindent\textit{Notation.} Write $\chi_E$ for the indicator of $E$ and $\|u\|_{1,\infty}=\sup_{\lambda>0}\lambda|\{|u|>\lambda\}|$. We use
\[
 \widehat f(\xi)=\int_{\R^n}f(x)\mathrm e^{-2\pi\mathrm i x\cdot\xi}\dd x,\qquad
 \T=\R/\Z,\quad S^1\simeq\R/(2\pi\Z).
\]
We normalize Haar measure on $\T$ to have mass one. The characters on $\T$ and $S^1$ are $\mathrm e^{2\pi\mathrm i\nu t}$ and $\mathrm e^{\mathrm i\nu\alpha}$, respectively. Implicit constants may depend on $n$ and the fixed smooth cutoffs.

\section{Some lemmas}\label{sec:prelim}

For a spherical cap $B$ of geodesic radius $\delta\in(0,\pi]$, $\sigma(B)\asymp_n\delta^{n-1}$. A $(1,\infty)$-atom $a$ on $\Sn$ satisfies
\[
 \supp a\subset B,\qquad \|a\|_\infty\le \sigma(B)^{-1},\qquad
 \int_{\Sn}a\dd\sigma=0 .
\]
For mean-zero functions we use the following equivalent norm on the spherical Hardy space~\cite{Colzani1982,RicciWeiss1979},
\begin{equation}\label{eq:H1-atomic-norm}
 \|\Omega\|_{H^1(\Sn)}
 =\inf\left\{\sum_i|\lambda_i|\ \bigg|\ \Omega=\sum_i\lambda_i a_i\ \text{in } L^1(\Sn)\right\}.
\end{equation}
Here each $a_i$ is an atom. To check the Poisson maximal bound for our kernels, let $a$ be an atom on the cap of center $\theta_0$ and radius $\delta$. Write $d=|\theta-\theta_0|$. For $d>2\delta$ and $\omega$ in the cap,
\[
 P_t(\theta,\omega)=\frac{1-t^2}{\sigma(\Sn)|t\theta-\omega|^n},\qquad
 |P_t(\theta,\omega)-P_t(\theta,\theta_0)|\lesssim_n\delta d^{-n}.
\]
Indeed $|t\theta-\omega|^2=(1-t)^2+t|\theta-\omega|^2$. Use cancellation for $d>2\delta$ and the $L^\infty$ bound elsewhere. Integration in geodesic distance $u$ gives
\[
 \int_{\Sn}\sup_{0\le t<1}|P_t*a|\dd\sigma
 \lesssim_n1+\delta\int_{2\delta}^\infty u^{-2}\dd u\lesssim_n1 .
\]
Summation and Fatou's lemma give the same bound multiplied by $\|\Omega\|_{H^1(\Sn)}$ for a general atomic sum.

Even among odd kernels, the additional integrability in Theorem~\ref{thm:main-H1-pv} defines a proper subspace. Choose caps $B_i$ such that all $B_i,-B_i$ are disjoint and $\ell_2(2^{-i}/\sigma(B_i))\ge 2^{4i}$. Take atoms $a_i$ equal to $\pm\sigma(B_i)^{-1}$ on the two equal halves of $B_i$. Then
\begin{gather*}
 \Omega(\theta)=\sum_{i\ge1}2^{-i}\big(a_i(\theta)-a_i(-\theta)\big)\in H^1(\Sn),\\
 \int_{\Sn}|\Omega|\ell_2(|\Omega|)^{1/4}\dd\sigma
 \ge 2\sum_{i\ge1}2^{-i}2^i=\infty .
\end{gather*}

\begin{lemma}\label{lem:odd-mult}
Let $\Omega\in L^1(\Sn)$ be odd. Then $T_\Omega$ is bounded on $L^2(\R^n)$ with multiplier
\begin{equation}\label{eq:general-pv-multiplier}
 m_\Omega(\xi)=-\frac{\pi\mathrm i}{2}
 \int_{\Sn}\Omega(\theta)\sgn(\theta\cdot\xi)\dd\sigma(\theta),\qquad \xi\ne0 .
\end{equation}
Let $V$ be a trigonometric polynomial on $\T^n$ of mean zero and let $\zeta\in C_c^\infty(\R^n)$. Put $\zeta_R(x)=\zeta(x/R)$ and
\[
 W(x)=\sum_{\xi\in\Z^n\setminus\{0\}}\widehat V(\xi)m_\Omega(\xi)
                   \mathrm e^{2\pi\mathrm i\xi\cdot x}.
\]
Then
\begin{equation}\label{eq:periodic-local-L2}
 \lim_{R\to\infty}R^{-n}\|T_\Omega(\zeta_R V)-\zeta_R W\|_2^2=0 .
\end{equation}
\end{lemma}
\begin{proof}
For $g\in C_c^\infty(B(0,R_g))$ cancellation gives
\[
 T_\Omega^r g(x)=\int_{\Sn}\Omega(\theta)\int_r^\infty
 \big(g(x-t\theta)-g(x)\ind_{(0,1)}(t)\big)\frac{\dd t}t\dd\sigma(\theta).
\]
On $(0,1)$ the difference is bounded by $t\|\nabla g\|_\infty$. Each ray meets $B(0,R_g)$ in a segment of length at most $2R_g$. Thus $T_\Omega g(x)$ exists everywhere and
\begin{equation}\label{eq:fixed-smooth-Linf}
 T_\Omega^* g(x)\le
 (\|\nabla g\|_\infty+2R_g\|g\|_\infty)\|\Omega\|_1 .
\end{equation}
By oddness, truncating the kernel to $r<|z|<L$ gives the multiplier
\[
 -\mathrm i\int_{\Sn}\Omega(\theta)\int_r^L
 \sin(2\pi t\theta\cdot\xi)\frac{\dd t}t\dd\sigma(\theta).
\]
The inner integral is uniformly bounded and tends to $\frac{\pi}{2}\sgn(\theta\cdot\xi)$ as $r\downarrow0$, $L\uparrow\infty$. Dominated convergence and Plancherel's theorem give the $L^2$ limit with multiplier~\eqref{eq:general-pv-multiplier}. For $g$ as above this agrees almost everywhere with the pointwise limit.

For $\xi\ne0$ the equator $\{\theta:\theta\cdot\xi=0\}$ has measure zero, so $m_\Omega$ is continuous at $\xi$. Writing $e_\xi(x)=\mathrm e^{2\pi\mathrm i\xi\cdot x}$, we have
\[
 \begin{aligned}
 &R^{-n}\|T_\Omega(\zeta_R e_\xi)-m_\Omega(\xi)\zeta_R e_\xi\|_2^2\\
 &\quad=\int_{\R^n}|m_\Omega(\xi+\eta/R)-m_\Omega(\xi)|^2
                    |\widehat\zeta(\eta)|^2\dd\eta\longrightarrow0.
 \end{aligned}
\]
Summing over the finitely many frequencies gives~\eqref{eq:periodic-local-L2}.
\end{proof}

For $n=2+s>2$ fix a nonnegative radial $\psi\in C_c^\infty(B_{\R^s}(0,1/2))$ of integral one. For $\theta\in S^1$, $v\in\R^s$, set
\begin{equation}\label{eq:lifting-kernel-def}
 \Psi(\theta,v)=\frac{(\theta,v)}{\sqrt{1+|v|^2}},\qquad
 (\mathcal E\Omega_2)(\Psi(\theta,v))=(1+|v|^2)^{n/2}\Omega_2(\theta)\psi(v).
\end{equation}
Set $\mathcal E\Omega_2=0$ where the first two coordinates vanish.

\begin{lemma}\label{lem:dimension-lifting}
If $\Omega_2\in H^1(S^1)$ is real and odd, so is $\Omega_n=\mathcal E\Omega_2$ on $\Sn$, and
\begin{equation}\label{eq:lifting-H1-bound}
 \|\Omega_n\|_{H^1(\Sn)}\lesssim_n\|\Omega_2\|_{H^1(S^1)} .
\end{equation}
For each nonnegative $f\in C_c^\infty(\R^2)$ of integral one,
\begin{equation}\label{eq:lifting-weak11-lower}
 \sup_{\substack{0\le F\in C_c^\infty(\R^n)\\\|F\|_1=1}}
       \|T_{\Omega_n}F\|_{1,\infty}
 \gtrsim_n\|T_{\Omega_2} f\|_{1,\infty}.
\end{equation}
\end{lemma}
\begin{proof}
The parity follows from $\psi(-v)=\psi(v)$. The map $\Psi$ covers the sphere except for the null set where the first two coordinates vanish. With $B=1+|v|^2$ its metric matrix in angular and $v$ coordinates is
\[
 B^{-1}\begin{pmatrix}1&0\\0&I_s-B^{-1}vv^{\mathsf T}\end{pmatrix}.
\]
Its determinant is $B^{-s-1}(1-|v|^2/B)=B^{-n}$. Thus
\begin{equation}\label{eq:cylindrical-jacobian}
 \dd\sigma_{n-1}(\Psi(\theta,v))=(1+|v|^2)^{-n/2}\dd\sigma_1(\theta)\dd v .
\end{equation}
In particular $\mathcal E$ preserves the integral and the $L^1$ norm.

Let $a$ be an atom on a circular arc of radius $\delta$. For $\delta\ge1/4$, $\mathcal E a$ is bounded by a constant and has mean zero, so we can take the whole sphere as the cap. For $\delta<1/4$ divide $[-1/2,1/2)^s$ into $\lceil1/\delta\rceil^s$ equal cubes $Q$ and set
\[
 a_Q(\Psi(\theta,v))=(\mathcal E a)(\Psi(\theta,v))\ind_Q(v).
\]
By~\eqref{eq:cylindrical-jacobian}, $\int a_Q=(\int a)(\int_Q\psi)=0$. Since $\Psi$ is Lipschitz on this compact region, $a_Q$ is supported in a cap $B_Q$ of radius at most $C_n\delta$. Therefore
\[
 \|a_Q\|_\infty\,\sigma(B_Q)\lesssim_n\delta^{-1}\delta^{n-1}=\delta^s,\qquad
 \|\mathcal E a\|_{H^1}\lesssim_n\sum_Q\delta^s\lesssim_n1 .
\]
Applying $\mathcal E$ to an atomic expansion in~\eqref{eq:H1-atomic-norm} gives~\eqref{eq:lifting-H1-bound}.

Choose $0\le\eta\in C_c^\infty(\R^s)$ of integral one, equal to a constant $c_s>0$ on $B(0,2)$. Take $L$ large enough that $\supp f\subset B(0,L)$ and put
\[
 F_L(X,Y)=f(X)L^{-s}\eta(Y/L),\qquad \|F_L\|_1=1.
\]
For $Z\in\R^2\setminus\{0\}$ and $W\in\R^s$,
\[
 K_{\Omega_n}(Z,W)=K_{\Omega_2}(Z)|Z|^{-s}\psi(W/|Z|).
\]
If $|X|,|Y|<L$, then $f(X-Z)\psi(W/|Z|)\ne0$ implies $|Z|<2L$, $|W|<L$ and $|Y-W|<2L$. Substituting $W=|Z|v$ gives
\[
 T_{\Omega_n}^r F_L(X,Y)=c_sL^{-s}\int_{\R^s}
        \psi(v)T_{\Omega_2}^{r/\sqrt{1+|v|^2}}f(X)\dd v
 \longrightarrow c_sL^{-s}T_{\Omega_2}f(X)
\]
as $r\downarrow0$, by~\eqref{eq:fixed-smooth-Linf}. Hence for every $\lambda>0$,
\[
 \|T_{\Omega_n}F_L\|_{1,\infty}\ge
 c_s|B_{\R^s}(0,1)|\lambda
 |\{X:|X|<L,\ |T_{\Omega_2}f(X)|>\lambda\}|.
\]
Let $L\to\infty$ and then take the supremum over $\lambda$.
\end{proof}

For the proof of Theorem~\ref{thm:separation}, write $d=n-1$ and $\theta=(\theta_1,\theta_\perp)\in\R\times\R^d$. For $s\in\Z_{\ge0}$ put
\begin{equation}\label{eq:caps}
 a_s=4\sqrt d\,2^{-3s},\qquad
 C_s=\{\theta\in\Sn:|\theta_\perp|\le a_s|\theta_1|\},\qquad
 U_s=\frac{\ind_{C_s}}{\sigma(C_s)} .
\end{equation}
Let $T_s$ be the principal value operator with angular kernel $\sgn(\theta_2)U_s(\theta)$.

\begin{lemma}\label{pv:max}
Let $\mathcal I\subset\Z_{\ge0}$ have cardinality $N\ge1$. For $v\in L^2(\R^n)$,
\[
 \left\|\max_{s\in\mathcal I}|T_sv|\right\|_2
 \lesssim_n\sqrt{\log(N+2)}\,\|v\|_2 .
\]
\end{lemma}
\begin{proof}
Parametrizing the positive half of $C_s$ by $(1,a_st)/(1+a_s^2|t|^2)^{1/2}$ gives
\[
 \sigma(C_s)=2a_s^d\int_{|t|\le1}(1+a_s^2|t|^2)^{-n/2}\dd t
 \asymp_n a_s^d .
\]
For $(\xi,\eta)\in\R\times\R^d$, formula~\eqref{eq:general-pv-multiplier} gives the multiplier of $T_s$ as
\[
 m_s(\xi,\eta)=-\pi\mathrm i\int b_s(t)\sgn(\xi+a_st\cdot\eta)\dd t,\qquad
 b_s(t)=\frac{a_s^d}{\sigma(C_s)}
 \frac{\ind_{\{|t|\le1\}}\sgn(t_1)}{(1+a_s^2|t|^2)^{n/2}} .
\]
Thus $\int b_s=0$, $\int|b_s|=1/2$, and $\|T_s\|_{2\to2}\le\pi/2$. In particular
\[
 m_s(\xi,\eta)=0\quad (|\xi|>a_s|\eta|),\qquad
 m_s(0,\eta)=m_0(0,\eta).
\]
Here we set $m_s(0,0)=0$. The first identity follows from $\int b_s=0$. For the second, in polar coordinates the two signs depend only on the direction of $t$, and the radial integral is fixed by $\int|b_s|=1/2$. This also holds for $d=1$ with counting measure on $S^0$.

Suppose $\widehat F$ is supported in $2^k\le|\eta|<2^{k+1}$. We claim that
\begin{equation}\label{pv:band}
 \left\|\max_{s\in\mathcal I}|T_sF|\right\|_2\lesssim_n\|F\|_2 .
\end{equation}
Let $V$ have multiplier $m_0(0,\eta)$ and let $Q_{s,k}$ have multiplier $\rho(\xi/(a_s2^k))$, where $\rho$ is smooth, equal to one on $[-2,2]$ and supported in $[-4,4]$. The signs in $m_s(\xi,\eta)$ and $m_s(0,\eta)$ can differ only for $|t\cdot\eta|\le|\xi|/a_s$. Estimating the volume of this slab in the unit ball gives
\[
 \left|\widehat{(T_s-Q_{s,k}V)F}\right|
 \lesssim_n \ind_{\{|\xi|\le4a_s2^k\}}
 \min\left(1,\frac{|\xi|}{a_s2^k}\right)|\widehat F|.
\]
Since $a_{s+1}=a_s/8$, the sum over $s$ of the squared factors multiplying $|\widehat F|$ is bounded. If $M_1$ denotes the Hardy--Littlewood maximal operator in the first variable, then
\[
 \max_{s\in\mathcal I}|Q_{s,k}VF|\lesssim M_1(VF),\qquad
 \sum_{s\in\mathcal I}\|(T_s-Q_{s,k}V)F\|_2^2\lesssim_n\|F\|_2^2 .
\]
This proves~\eqref{pv:band}.

It suffices to consider real $v$. Split each annulus $2^k\le|\eta|<2^{k+1}$ according to the least $h$ for which $|\eta_h|=\max_i|\eta_i|$. Write $P_{h,k}$ for the corresponding Fourier projections and $v_h=\sum_k P_{h,k}v$. The sets are symmetric, so $v_h$ is real. We have
\[
 v=\sum_{h=1}^d v_h,\qquad
 \sum_{h,k}\|P_{h,k}v\|_2^2=\|v\|_2^2,\qquad
 \supp\widehat{P_{h,k}v}\subset\{2^k/\sqrt d\le|\eta_h|\le 2^{k+1}\}.
\]
Fix $h$. In the spatial coordinate dual to $\eta_h$, let $M$ be the Hardy--Littlewood maximal operator and $E_j$ the average on dyadic intervals of length $2^{-j}$. Put
\[
 D_j=E_{j+1}-E_j,\qquad
 Su=\Big(\sum_j|D_ju|^2\Big)^{1/2},\qquad
 u^\#=\sup_j|E_ju|.
\]
For $F$ with Fourier support in the indicated strip in $\eta_h$,
\begin{equation}\label{pv:diff}
 |D_j F|\lesssim_n 2^{-|j-k|/3}\big(M(|F|^{3/2})\big)^{2/3}.
\end{equation}
Indeed $F=\psi_k*F$ in this coordinate, where $\psi_k(t)=2^k\psi(2^kt)$ and $\widehat\psi$ is smooth, compactly supported away from zero and equal to one for $1/\sqrt d\le |t|\le2$. For $j\ge k$, differentiating the kernel gives $|D_jF|\lesssim_n 2^{k-j}MF$. For $j<k$, let $I$ be either dyadic interval used at $x$ in $D_j$, of length $L\ge 2^{-k}$. Since $\int\psi=0$,
\[
 \left|\frac1L\int_I\psi_k(t-y)\dd t\right|
 \lesssim_n \frac{(1+2^k\operatorname{dist}(y,\partial I))^{-3}}{L}
 \lesssim \frac{(1+|x-y|/L)^{-3}}{L}.
\]
The middle expression has integral $O(2^{-k}/L)$ and the last one pairs with $|F|^{3/2}$ to give at most $CM(|F|^{3/2})(x)$. H\"older's inequality gives the factor $(2^{-k}/L)^{1/3}$ in~\eqref{pv:diff}.

Put $F_k=\max_{s\in\mathcal I}|T_sP_{h,k}v|$. Apply~\eqref{pv:diff} to each $T_sP_{h,k}v$ and use Young's inequality in $\ell^2(\Z)$, the $L^{4/3}$ bound for $M$ and~\eqref{pv:band}. This gives
\begin{equation}\label{pv:square}
\begin{aligned}
 \Big\|\max_{s\in\mathcal I} S(T_sv_h)\Big\|_2^2
 &\lesssim_n\sum_j\Big\|\sum_k2^{-|j-k|/3}
      \big(M(F_k^{3/2})\big)^{2/3}\Big\|_2^2\\
 &\lesssim_n\sum_k\|F_k\|_2^2
 \lesssim_n\sum_k\|P_{h,k}v\|_2^2=\|v_h\|_2^2 .
\end{aligned}
\end{equation}
One may first restrict $k$ to a finite range and then pass to the limit by $L^2$ convergence and Fatou's lemma.

For real $u\in L^2$, $\lambda>0$ and $0<\epsilon\le1/2$ we have
\begin{equation}\label{pv:good}
 |\{u^\#>2\lambda,\ Su\le\epsilon\lambda\}|
 \le 2\mathrm e^{-1/(8\epsilon^2)}|\{u^\#>\lambda\}| .
\end{equation}
Indeed, on almost every line $E_ju\to0$ as $j\to-\infty$ by Cauchy--Schwarz. Decompose $\{u^\#>\lambda\}$ into the dyadic intervals on which $|E_ju|$ first exceeds $\lambda$. On such an interval at level $j$, $|D_{j-1}u|$ is constant. If $Su\le\epsilon\lambda$ anywhere on the interval, then $|E_ju|\le(1+\epsilon)\lambda$ there. With normalized measure on this interval set
\[
 X_l=E_lu-E_ju,\qquad Y_l=\sum_{q=j}^{l-1}|D_qu|^2,\qquad l\ge j .
\]
Each difference takes opposite values on the two children. Thus $\cosh t\le\mathrm e^{t^2/2}$ makes $\exp(\pm tX_l-t^2Y_l/2)$ a nonnegative supermartingale for each sign. Stop at the first $l$ with $|X_l|>\lambda/2$, initially with a finite time bound. At a crossing with $Y_l\le\epsilon^2\lambda^2$, one of these two exponentials is at least $\exp(1/(8\epsilon^2))$ for $t=1/(2\epsilon^2\lambda)$. Summing the two probability bounds and letting the time bound tend to infinity gives~\eqref{pv:good}.

Take $\epsilon=(16\log(N+2))^{-1/2}$. Since $|u|\le u^\#$ almost everywhere,~\eqref{pv:good} gives
\[
 \left|\left\{\max_{s\in\mathcal I}|T_sv_h|>2\lambda\right\}\right|
 \le\left|\left\{\max_{s\in\mathcal I} S(T_sv_h)>\epsilon\lambda\right\}\right|
 +\frac{2}{(N+2)^2}\sum_{s\in\mathcal I}|\{(T_sv_h)^\#>\lambda\}| .
\]
Integrating against $\lambda\dd\lambda$ and using~\eqref{pv:square} and the dyadic maximal theorem yields
\[
 \Big\|\max_{s\in\mathcal I}|T_sv_h|\Big\|_2^2
 \lesssim_n\left(\epsilon^{-2}+\frac{N}{(N+2)^2}\right)\|v_h\|_2^2 .
\]
Summing the norms over $h$ proves the lemma.
\end{proof}

\begin{lemma}\label{pv:weak}
For $\mathcal I$ as in Lemma~\ref{pv:max} and $f\in C_c^\infty(\R^n)$,
\[
 \left\|\frac1N\sum_{s\in\mathcal I}T_sf\right\|_{1,\infty}
 \lesssim_n\sqrt{\log(N+2)}\,\|f\|_1 .
\]
\end{lemma}
\begin{proof}
Write $K_s$ for the convolution kernel of $T_s$ and put
\[
 A_s=\operatorname{diag}(1,a_s,\ldots,a_s),\qquad
 K_{s,j}(u,z)=K_s(u,z)\ind_{\{2^j\le |u|<2^{j+1}\}},
 \quad (u,z)\in\R\times\R^d .
\]
Under the change of variables $x=2^jA_s(u,z)$ the rescaled kernel is
\[
 2^{jn}a_s^d K_{s,j}(2^jA_s(u,z))
 =\frac{a_s^d}{\sigma(C_s)}
 \frac{\sgn(z_1)\ind_{\{1\le |u|<2,\, |z|\le|u|\}}}
 {(u^2+a_s^2|z|^2)^{n/2}} .
\]
On either side of $z_1=0$ the smooth factor and its first derivatives are uniformly bounded on the indicated set. Inside a fixed ball, the $\delta$-neighborhood of the boundary and the plane $z_1=0$ has volume $O_n(\delta)$ for $0<\delta\le1$. Comparing translates there and on the complement gives
\begin{equation}\label{pv:translate}
 \|K_{s,j}\|_1\lesssim_n1,\qquad
 \|K_{s,j}(\cdot-y)-K_{s,j}\|_1
 \lesssim_n\min(1,2^{-j}|A_s^{-1}y|) .
\end{equation}

Let $M_{\rm rec}$ be the maximal operator over axis-parallel rectangles. For bounded, compactly supported $v$ and integers $p\le q$ we claim that
\begin{equation}\label{pv:cotlar}
 \left|\sum_{j=p}^q K_{s,j}*v(x)\right|
 \lesssim_n \|v\|_\infty+M_{\rm rec}(T_sv)(x).
\end{equation}
It suffices to treat the tail $j\ge p$. Put $r=2^p$, $B_s(x,R)=x+A_s B(0,R)$, $v_0=v\ind_{B_s(x,8r)}$ and $v_1=v-v_0$. At $x$ the tail applied to $v_0$ has at most four nonzero terms, each bounded by $C_n\|v\|_\infty$ by~\eqref{pv:translate}. On $B=B_s(x,r/4)$ the tail applied to $v_1$ agrees almost everywhere with $T_sv_1$, since the support of $K_{s,j}$ lies in $B_s(0,3\cdot 2^j)$. By~\eqref{pv:translate}, for almost every $x'\in B$,
\[
 \left|\sum_{j\ge p}K_{s,j}*v_1(x)-T_sv_1(x')\right|
 \lesssim_n \|v\|_\infty\sum_{j\ge p}2^{p-j}\lesssim \|v\|_\infty.
\]
Average in $x'$ and use
\[
 \frac1{|B|}\int_B|T_sv_0|
 \le |B|^{-1/2}\|T_sv_0\|_2\lesssim_n\|v\|_\infty,\qquad
 \frac1{|B|}\int_B|T_sv|\lesssim_n M_{\rm rec}(T_sv)(x).
\]
Subtracting two tails gives~\eqref{pv:cotlar}.

Fix an integer $J\ge1$ and a real $f\in C_c^\infty$. Put
\[
 U=\frac1N\sum_{s\in\mathcal I}\sum_{j=-J}^{J}K_{s,j}*f,\qquad
 \mathcal M v=\max_{\substack{s\in\mathcal I\\-J\le p\le J}}
 \left|\sum_{j=p}^{J}K_{s,j}*v\right|.
\]
Let $E$ be a compact subset of $\{|U|>\lambda\}$ of positive measure. For $|v|\le\ind_E$, by~\eqref{pv:cotlar},
\[
 \mathcal M v\le C_n\Big(1+M_{\rm rec}\Big(\max_{s\in\mathcal I}|T_sv|\Big)\Big).
\]
The rectangular maximal operator is dominated by an iteration of the coordinate maximal operators. By its $L^2$ bound and Lemma~\ref{pv:max}, for a sufficiently large dimensional constant $C$ and $B=C\sqrt{\log(N+2)}$,
\begin{equation}\label{pv:exception}
 |\{\mathcal M v>B\}|\le |E|/2\qquad (|v|\le\ind_E).
\end{equation}
On the closed convex subset $\{h\in C(E):0\le h\le1\}$ consider the map
\[
 h\longmapsto
 \left.\left(1-\frac{\mathcal M(h\ind_E\sgn U)}{2B}\right)_+\right|_E ,
\]
where $h$ is extended by zero. The map is continuous in the supremum norm and its image is uniformly bounded and equicontinuous, by continuity of translations in $L^1$ for the finitely many kernels. By Schauder's fixed point theorem there is a fixed point $h$. For $v=h\ind_E\sgn U$, the fixed point equation and~\eqref{pv:exception} give
\[
 \int_E h\ge |E|/4,\qquad
 \mathcal M v(x)\le 2B\quad\text{if }x\in E,\ h(x)>0 .
\]

Fix $s\in\mathcal I$ and $y\in\R^n$. If any term $(K_{s,j}*v)(y)$ with $-J\le j\le J$ is nonzero, take the least such $j_0$. There is $x_0\in E$ with $h(x_0)>0$ and $|A_s^{-1}(x_0-y)|\le3\cdot 2^{j_0}$. By~\eqref{pv:translate},
\[
 \left|\sum_{j=-J}^J K_{s,j}*v(y)\right|
 \le \mathcal M v(x_0)+C_n\sum_{j=j_0}^J2^{j_0-j}
 \lesssim_n B .
\]
This bound holds also when all the terms vanish. By oddness and Fubini's theorem,
\[
 \frac{\lambda|E|}{4}\le\int Uv
 =-\frac1N\sum_{s\in\mathcal I}\int f(y)
       \sum_{j=-J}^JK_{s,j}*v(y)\dd y
 \lesssim_n B\|f\|_1 .
\]
Take the supremum over $E$. By oddness we can subtract $f(x)$ in the unit ball. Smoothness of $f$ then gives pointwise convergence of each annular sum to $T_sf$ as $J\to\infty$. Fatou's lemma proves the assertion for real $f$. Splitting into real and imaginary parts gives the general case.
\end{proof}

The next four lemmas will be used in the proof of Theorem~\ref{thm:hardy-input}. Write $r_j=2^{-j}$ for $j\in\Z$. Let $\cM_{\R^2}$ be the Hardy--Littlewood maximal operator on the plane and $\cM_x,\cM_y$ the uncentered one-dimensional maximal operators. For an interval $I$ put $\langle u\rangle_I=|I|^{-1}\int_Iu$. We use three grids of half-open dyadic intervals with endpoints
\[
 2^k\big(m+(-1)^k\alpha/3\big),\qquad m,k\in\Z,\quad\alpha\in\{0,1,2\}.
\]

\begin{lemma}\label{hp:lem-tubes}
Let $\nu$ be a Borel probability measure on $[-1,1]$, extended by zero to $\R$, and put $m_v(t)=\nu([v-1000t,v+1000t])$. Suppose that $0\le F_j\le F_{j+1}\le F\in L^1(\R^2)$ and that for all $x,y,y'\in\R$ and $j\in\Z$,
\begin{equation}\label{hp:vert}
 F_j(x,y')\le (1+|y-y'|/r_j)^2 F_j(x,y).
\end{equation}
For $z=(x,y)$, $|u|\le1$ and $R,\tau>0$, define
\[
 T(z,u,R,\tau)=\{(x',y')\in\R^2:|x'-x|\le R,\ |y'-y-u(x'-x)|\le\tau\},
\]
and write $cT(z,u,R,\tau)=T(z,u,cR,c\tau)$. Let $E_0(\lambda)$ be the union of $10T(z,u,R,mr_j)$ over all $j,z,u$, $R\in2^\Z$ and $m\in2^\Z$, $m\ge1$, for which
\[
 \frac{\nu([u-mr_j/R,\,u+mr_j/R])}{r_j R}\int_{T(z,u,R,mr_j)}F_j>\lambda m^4
\]
Then for $\lambda>0$,
\begin{equation}\label{hp:union}
 |E_0(\lambda)|\lesssim\lambda^{-1}\|F\|_1 .
\end{equation}
Fix $v\in[-1,1]$. Put $\cE=E_0(2^{-45}\lambda)$ and denote its image under $(x,y)\mapsto(x,y-vx)$ by $\cE_v$. In these coordinates we write $F_j(x,y)$ for $F_j(x,y+vx)$.
\begin{enumerate}
\item For every bounded interval $I$ of positive length and intercept $y$,
\[
 m_v(r_j/|I|)\langle F_j(\cdot,y)\rangle_I>\lambda
 \ \Longrightarrow\ 5I\times[y-r_j,y+r_j]\subset\cE_v .
\]
\item Let $d,e\ge0$. For $q\in\Z$ let the section of $\Gamma_q$ at height $y$ be the union of the intervals $I$ in the three grids for which some $j$ satisfies
\[
 \langle F_j(\cdot,y)\rangle_I\ge 2^{q-d}\lambda,\qquad
 m_v(2^e r_j/|I|)\ge 2^{-q-e}
\]
Then
\[
 \sum_q2^q|\Gamma_q\setminus\cE_v|\lesssim
 2^d(1+d+e)\lambda^{-1}\|F\|_1 .
\]
In particular, if $Z_q$ vanishes almost everywhere outside $\Gamma_q$, then
\begin{equation}\label{hp:ctA}
 \sum_{q\in\Z}\|Z_q\|_{L^1(\cE_v^c)}
 \lesssim\left(\frac{2^d(1+d+e)\|F\|_1}{\lambda}\right)^{1/2}
         \left(\sum_{q\in\Z}2^{-q}\|Z_q\|_2^2\right)^{1/2}.
\end{equation}
\end{enumerate}
\end{lemma}
\begin{proof}
Translation continuity of the tube integrals and the strict test imply that the interiors of the dilates cover $E_0(\lambda)$. Take a countable subcover. By monotone convergence it suffices to consider finitely many tubes. Fix $m$. At scale $2^l$ the grid endpoints are separated by $2^l/3$. For each tube $T_0=T(z,u,R,mr_j)$ choose a horizontal interval $Q$ and a slope interval $I$ such that
\[
 [x-10R,x+10R]\subset Q,\quad |Q|\asymp R,\qquad
 [u-mr_j/R,\,u+mr_j/R]\subset I,\quad |I|\asymp mr_j/R .
\]
Fix one of the nine pairs of grids. Enlarge $T_0$ to
\[
 P=\{(s,t):s\in Q,\ |t-y-u(s-x)|\le |I||Q|\}\supset10T_0 .
\]
If $\theta\in I$ and the line $t=\theta s+c$ meets $P$, then $|t-\theta s-c|\lesssim mr_j$ throughout $T_0$. By \eqref{hp:vert},
\[
 \frac{\lambda m^4r_j R}{\nu(I)}<\int_{T_0}F_j
 \lesssim m^3r_j\int_Q F(s,\theta s+c)\dd s .
\]
Hence
\begin{equation}\label{hp:line}
 \int_Q F(s,\theta s+c)\dd s\gtrsim\frac{\lambda m|Q|}{\nu(I)} .
\end{equation}

Process the tubes in decreasing order of $|Q|$, breaking ties by decreasing $|I|$. Write $P^{(c)}$ for the vertical dilate by $c$. Discard $P$ if a retained tube $P'$ satisfies
\[
 Q\subseteq Q',\quad I\subseteq I',\qquad P^{(5)}\cap(P')^{(5)}\ne\varnothing .
\]
Then $P\subset(P')^{(12)}$, since the vertical distance to the center line of $P'$ is at most
\[
 6|I||Q|+5|I'||Q'|+|u-u'||Q|\le12|I'||Q'| .
\]
For the union $U$ of the retained tubes, the one-dimensional maximal theorem gives
\[
 \Big|\bigcup_P P\Big|\le|\{\cM_y\ind_U>1/16\}|\lesssim |U|.
\]
Partition $U$ into disjoint Borel sets $E_P\subset P$ indexed by the retained tubes. Since $\nu(I)>0$,
\[
 \sum_P |E_P|
 =\int_{[-1,1]}\dd\nu(\theta)\int_\R
   \sum_{P:\,\theta\in I}\frac1{\nu(I)}
   \int_Q\ind_{E_P}(s,\theta s+c)\dd s\dd c .
\]
Fix $\theta,c$ and consider only retained tubes meeting the line with $\theta\in I$. The line stays in $P^{(2)}$ over $Q$, and the slope intervals are nested. The selection rule therefore gives $Q\ne Q'$ for distinct tubes and $Q\subsetneq Q'\Rightarrow I\supsetneq I'$. For every maximal $Q'$, disjointness and \eqref{hp:line} give
\[
 \sum_{P:\,Q\subseteq Q'}\frac1{\nu(I)}\int_Q\ind_{E_P}(s,\theta s+c)\dd s
 \le\frac{|Q'|}{\nu(I')}
 \lesssim\frac1{\lambda m}\int_{Q'}F(s,\theta s+c)\dd s .
\]
Sum over the disjoint maximal intervals, integrate in $c,\theta$ and use $\sum_{k\ge0}2^{-k}=2$ for $m=2^k$. This proves \eqref{hp:union}.

For (i), take $|I|\le R<2|I|$ dyadic, $m=2048$ and $z_I=(x_I,y+vx_I)$, where $x_I$ is the midpoint of $I$. In the original coordinates, \eqref{hp:vert} gives
\begin{align*}
 \int_{T(z_I,v,R,mr_j)}F_j
 &\ge\int_I F_j(x,y+vx)\dd x\int_{-r_j}^{r_j}(1+|t|/r_j)^{-2}\dd t\\
 &=r_j\int_I F_j(x,y+vx)\dd x .
\end{align*}
Since $m/R\ge1000/|I|$, the tube test exceeds $\lambda |I|/R>\lambda/2=2^{-45}\lambda m^4$. The sheared image of the tenfold dilate contains the desired rectangle.

For (ii), fix one grid and a horizontal line. Suppose its intervals carry indices $(q,j)$ such that
\[
 \langle F_j\rangle_I\ge\alpha_0 2^q,\qquad I\subsetneq I'
 \ \Longrightarrow\ \langle F_{\min(j,j')}\rangle_I\le\beta_0 2^{q'} .
\]
Choose the least positive integer $P$ with $2^P\alpha_0\ge2\beta_0$. In a finite family fix $q\bmod P$. Process intervals in decreasing length, keeping the largest index $q$ on each interval and discarding it if a retained ancestor has at least that index. For a retained $I$ and its nearest retained ancestor $I'$,
\[
 \beta_0 2^{q'}\le\alpha_0 2^{q-1}
 \quad\Longrightarrow\quad j>j',\qquad
 \alpha_0 2^{q-1}|I|\le\int_I(F_j-F_{j'}).
\]
Use $F_{j'}=0$ at roots. The differences telescope to at most $F$ on each chain. At each point the sum of all distinct weights in the class is at most twice the largest retained weight. Summing over classes and passing to the limit gives, for the unions $G_q$ of intervals at $q$,
\[
 \sum_{q\in\Z}2^q|G_q|\lesssim\frac{1+\log^+(\beta_0/\alpha_0)}{\alpha_0}\int_\R F\dd x .
\]
Now retain only intervals meeting $\cE_v^c$. If $I\subsetneq I'$, take $(x_0,y)\in (I\times\{y\})\setminus\cE_v$ and $k=\min(j,j')$. Test at $(x_0,y+vx_0)$ with $R=|I|$ and dyadic $2048\cdot2^e\le m<4096\cdot2^e$. The slope interval contains the one tested for $I'$. Since the center is outside $\cE$, \eqref{hp:vert} gives
\[
 2^{-q'-e}r_k\int_I F_k\lesssim\lambda m^4 r_k|I|,
 \qquad \alpha_0=2^{-d}\lambda,\quad\beta_0=C2^{5e}\lambda .
\]
Integrate the interval estimate in $y$, sum over the grids and apply Cauchy--Schwarz to get \eqref{hp:ctA}.
\end{proof}

\begin{lemma}\label{hp:lem-fourier}
\begin{enumerate}
\item Let $\mathcal R\subset2^\Z$ be finite and $V_R\in L^2(\R^2)$ for $R\in\mathcal R$. Suppose that for some nonnegative $G\in L^2(\R^2)$,
\[
 |\wh V_R(\xi,\eta)|\le C_0\min(R|\xi|,(R|\xi|)^{-1})G(\xi,\eta).
\]
Then
\begin{equation}\label{hp:prefixA}
 \left\|\sup_{T\in 2^\Z}\left|\sum_{R\ge T}V_R\right|\right\|_2\lesssim C_0\|G\|_2 .
\end{equation}
If, for fixed $0<c_1\le c_2$, $a>0$ and one choice of $\zeta=\xi,\eta$ or $(\xi,\eta)$,
\[
 \supp\wh V_R\subset\{c_1a\le R|\zeta|\le c_2a\}\qquad(R\in\mathcal R),
\]
then, uniformly in $a$ and $\mathcal R$,
\begin{equation}\label{hp:annular-max}
 \left\|\sup_{T\in 2^\Z}\left|\sum_{R\ge T}V_R\right|\right\|_2^2
 \lesssim\sum_{R\in\mathcal R}\|V_R\|_2^2 .
\end{equation}
\item Let $Z_1,\ldots,Z_N\in L^2(\R^2)$. Extend the sequence by zeros to length $2^M\ge N$. Let $\mathcal D_m$ be the partition of $\{1,\ldots,2^M\}$ into $2^m$ consecutive intervals of equal length. Then
\begin{equation}\label{hp:rm-prefix}
 \left\|\max_{1\le k\le N}\left|\sum_{i=1}^k Z_i\right|\right\|_2
 \le\sum_{m=0}^M\left(\sum_{I\in\mathcal D_m}\left\|\sum_{i\in I}Z_i\right\|_2^2\right)^{1/2}.
\end{equation}
\item Let $\psi\in C_c^\infty((-1,1))$ have integral zero and put $\psi_r(y)=r^{-1}\psi(y/r)$. Suppose $0\le F_j\le F_{j+1}$ and \eqref{hp:vert} holds. For $j$ in a finite set $\mathcal J\subset\Z$, let $e_j$ be an indicator function and $g_j\in L^2(\R^2)$ vanish almost everywhere on $\{F_j=0\}$. Put
\[
 W(x,y)=\max_{j\in\mathcal J}\operatorname*{ess\,sup}_{|y'-y|<2r_j}(e_jF_j)(x,y'),
 \qquad 0/0=0 .
\]
For $H\in L^2(\R^2)$ we have
\begin{equation}\label{hp:dual-psi}
 \left|\left\langle\sum_j\psi_{r_j}*_y(e_j g_j),\,H\right\rangle\right|^2
 \lesssim\left(\sum_j\int_{\R^2}\frac{e_j|g_j|^2}{F_j}\right)\int_{\R^2}W|H|^2 .
\end{equation}
In particular, suppose that on a bounded interval $I_0$ we have, for each $j$ and almost every $y$,
\[
 \int_{I_0}e_j(x,y)\dd x>0\quad\Longrightarrow\quad\int_{I_0}F_j(x,y)\dd x\le M_0 ,
\]
then
\begin{equation}\label{hp:mixedA}
 \int_\R\left(\int_{I_0}\left|\sum_j\psi_{r_j}*_y(e_j g_j)(x,y)\right|\dd x\right)^2\dd y
 \lesssim M_0\sum_j\int_{I_0\times\R}\frac{e_j|g_j|^2}{F_j} .
\end{equation}
\end{enumerate}
\end{lemma}
\begin{proof}
For (i), let $\varrho$ be a smooth compactly supported cutoff equal to one near zero. Let $S_T$ have multiplier $\varrho(T\xi)$ and put $V=\sum_RV_R$. Summing the geometric series for $R<T$ and $R\ge T$ gives
\[
 \left|\sum_{R\ge T}\wh V_R-\varrho(T\xi)\wh V\right|
 \lesssim C_0\min(T|\xi|,(T|\xi|)^{-1})G .
\]
By Plancherel's theorem,
\[
 \|V\|_2^2+\sum_{T\in 2^\Z}\left\|\sum_{R\ge T}V_R-S_T V\right\|_2^2\lesssim C_0^2\|G\|_2^2 ,
\]
so $|S_TV|\lesssim\cM_xV$ gives \eqref{hp:prefixA}. Under the support condition use the multiplier $\varrho(T\zeta/a)$ in the corresponding variables. Only $R\asymp T$ contribute to the difference. Bounded overlap gives
\[
 \|V\|_2^2+\sum_T\left\|\sum_{R\ge T}V_R-S_TV\right\|_2^2
 \lesssim_{c_1,c_2}\sum_R\|V_R\|_2^2 .
\]
Apply the maximal theorem in the same variables to obtain \eqref{hp:annular-max}.

For (ii), decompose $\{1,\ldots,k\}$ into disjoint intervals, at most one from each generation. Bounding each generation by its square function and taking the $L^2$ norm proves \eqref{hp:rm-prefix}.

For (iii), write $\widetilde\psi(y)=\overline{\psi(-y)}$. By Cauchy--Schwarz,
\[
 \left|\left\langle\sum_j\psi_{r_j}*_y(e_j g_j),\,H\right\rangle\right|^2
 \le\left(\sum_j\int_{\R^2}\frac{e_j|g_j|^2}{F_j}\right)
    \sum_j\int_{\R^2}e_j F_j\,|\widetilde\psi_{r_j}*_y H|^2 .
\]
Fix $t>0$. Almost every point of a vertical section of $\{e_jF_j>t\}$ is a density point of that section. If $y'$ is such a point, then $W(x,y)>t$ whenever $|y-y'|<r_j$. Thus almost everywhere on $\{e_jF_j>t\}$,
\[
 \widetilde\psi_{r_j}*_y H
 =\widetilde\psi_{r_j}*_y(H\ind_{\{W>t\}}).
\]
Since $\int\psi=0$, $\sum_j|\wh{\widetilde\psi}(r_j\eta)|^2\lesssim1$. Plancherel's theorem in $y$ gives
\begin{align*}
 \sum_j\int e_jF_j|\widetilde\psi_{r_j}*_yH|^2
 &\le\int_0^\infty\sum_j
 \|\widetilde\psi_{r_j}*_y(H\ind_{\{W>t\}})\|_2^2\dd t\\
 &\lesssim\int_0^\infty\int_{\{W>t\}}|H|^2\dd x\dd y\dd t
 =\int W|H|^2 .
\end{align*}
This proves \eqref{hp:dual-psi}. For \eqref{hp:mixedA}, restrict $e_j$ to $I_0\times\R$. By Fubini and \eqref{hp:vert}, for almost every $(x,y)$,
\[
 \operatorname*{ess\,sup}_{|y'-y|<2r_j}(e_jF_j)(x,y')>0
 \quad\Longrightarrow\quad\int_{I_0}F_j(w,y)\dd w\le9M_0 .
\]
Let $j_0(y)$ be the largest $j\in\mathcal J$ satisfying the integral bound. With the right side taken as zero if no such $j$ exists, monotonicity gives
\[
 W(x,y)\le9F_{j_0(y)}(x,y),\qquad \int_{I_0}W(x,y)\dd x\le81M_0 .
\]
Test \eqref{hp:dual-psi} against $|H(x,y)|\le\ind_{I_0}(x)u(y)$, $u\ge0$, $\|u\|_2=1$, and take the supremum.
\end{proof}

\begin{lemma}\label{hp:lem-kernels}
Let $k\in C_c^\infty(\R)$ be supported in $1/4\le|s|\le1$ and $\psi\in C_c^\infty((-1,1))$ have integral zero. Write $k_R(s)=R^{-1}k(s/R)$ and $\psi_r(y)=r^{-1}\psi(y/r)$. Let $\mu$ be a complex Borel measure on $[-1,1]$ with $\dd|\mu|(v)\le K\dd v$, $K\ge1$. For $R\in2^\Z$, $0<r<R/100$ and measurable $\Theta\subset[-1,1]$, put
\[
 L_{R,r,\Theta}(z)=k_R(z_1)\int_\Theta\psi_r(z_2-vz_1)\dd\mu(v),\qquad z=(z_1,z_2)\in\R^2 .
\]
For dyadic $0<\delta\le1/8$ let $P_R$ average over the vertical dyadic intervals of length $\delta R$ and put $P_R^\perp=I-P_R$.
\begin{enumerate}
\item For all $x,z\in\R^2$,
\begin{align}
 |L_{R,r,\Theta}(z)|+r|\partial_2 L_{R,r,\Theta}(z)|
 &\lesssim K R^{-2}\ind_{\{|z|\le 2R\}}(z),\label{hp:ksize}\\
 \big|P_R[L_{R,r,\Theta}(\cdot-x)](z)\big|
 &\lesssim K R^{-2}\min(1,r/(\delta R))\ind_{\{|z-x|\le 3R\}}(z);\label{hp:projA}
\end{align}
\item For $R,S\in2^\Z$, $R\ge S$, $0<r<R/100$, $0<s<S/100$, measurable $\Theta_1,\Theta_2\subset[-1,1]$ and $x,y\in\R^2$, put
\[
 L_R=L_{R,r,\Theta_1}(\cdot-x),\quad L_S=L_{S,s,\Theta_2}(\cdot-y),
 \quad\omega(r,s)=\min(r/s,s/r).
\]
If $|H|\le1$ and $H$ is constant on each dyadic square of side $\delta S$, the integral $\mathcal I=\int_{\R^2}H(P_R^\perp L_R)\overline{P_S^\perp L_S}$ satisfies
\begin{align}
 |\mathcal I|&\lesssim K^2 R^{-2}\delta^{-1}\omega(r,s),\label{hp:crossA}\\
 |\mathcal I|&\lesssim K^2 R^{-2}\delta^{-1}d^{-1/2}(s/S)^{1/8}\omega(r,s)^{1/2}
 \qquad(|x_1-y_1|\ge dR,\ 0<d\le1).\label{hp:crossB}
\end{align}
If $R\ge16S$ and $\mathcal I\ne0$, then $|x_1-y_1|\ge R/16$.
\end{enumerate}
\end{lemma}
\begin{proof}
On the support of $k_R$ we have $|z_1|\asymp R$. Integration in $v$ yields \eqref{hp:ksize}, even with absolute values inside the integral. In a vertical interval of length $\delta R$, cancellation leaves only the lines passing within $r$ of either endpoint. This gives \eqref{hp:projA}.

For (ii), the horizontal supports give $|x_1-y_1|\ge R/4-S\ge3R/16$ when $R\ge16S$ and $\mathcal I\ne0$. Since $P_SP_R=P_R$ and $P_S$ commutes with multiplication by $H$,
\[
 \mathcal I=\int_{\R^2}H L_R\overline{L_S}-\int_{\R^2}H(P_S L_R)\overline{P_S L_S}.
\]
We first prove \eqref{hp:crossA}, suppressing the factor $K^2R^{-2}$. If $r>S$, use
\[
 \mathcal I=\int H(L_R-P_SL_R)\overline{L_S},\qquad
 \|L_R-P_SL_R\|_\infty\lesssim K R^{-2}\delta S/r .
\]
In the integral against $\psi_s$ subtract the value of $H(L_R-P_SL_R)$ on the center line. Within each cell use the vertical derivative in \eqref{hp:ksize}. A change of cell confines $z$ to horizontal strips of relative area $O(\min(1,s/(\delta S)))$ in $B(y,4S)$. The resulting bound is
\[
 C\left(\frac sr+\frac{\delta S}{r}\min\left(1,\frac{s}{\delta S}\right)\right)\lesssim\frac sr=\omega(r,s).
\]
For $r\le S$ put $r_-=\min(r,s)$ and $r_+=\max(r,s)$. In the first integral use the cancellation of $\psi_{r_-}$ against the factor at width $r_+$. Within a cell this costs $r_-/r_+$, and the strips have relative area $O(r_-/(\delta S))$. In the second integral apply the endpoint argument of \eqref{hp:projA} to both factors at length $\delta S$. The respective bounds are
\[
 \omega(r,s)+\frac{r_-}{\delta S}\lesssim\delta^{-1}\omega(r,s),\qquad
 \min\left(1,\frac{r}{\delta S}\right)\min\left(1,\frac{s}{\delta S}\right)\lesssim\delta^{-1}\omega(r,s),
\]
which proves \eqref{hp:crossA}.

For \eqref{hp:crossB} write $\kappa=s/S$. If $r>\kappa^{1/2}S$, then $\omega(r,s)<\kappa^{1/2}$ and \eqref{hp:crossA} suffices. Assume $r\le\kappa^{1/2}S$. The term containing the averages satisfies
\[
 \left|\int H(P_SL_R)\overline{P_SL_S}\right|
 \lesssim K^2R^{-2}\min(1,s/(\delta S))\le K^2R^{-2}\delta^{-1}\kappa .
\]
In the first integral smooth $H$ at scale $\kappa^{1/4}S$ to obtain $H_0$. The boundary strips give
\[
 \|\nabla H_0\|_\infty\lesssim(\kappa^{1/4}S)^{-1},\qquad
 \left|\int(H-H_0)L_R\overline{L_S}\right|
 \lesssim K^2 R^{-2}\delta^{-1}\kappa^{1/4}.
\]
For $v\in\Theta_1$, $w\in\Theta_2$ with $\tau=|v-w|\le\kappa^{1/4}$, intersecting supports require
\[
 |x_2-y_2-w(x_1-y_1)|\lesssim\kappa^{1/4}R .
\]
Thus $w$ ranges over an interval of length $O(\kappa^{1/4}/d)$. By the absolute estimate in \eqref{hp:ksize} the contribution is $O(K^2R^{-2}\kappa^{1/4}/d)$. For $\tau>\kappa^{1/4}$ change variables to
\[
 \zeta_1=z_2-x_2-v(z_1-x_1),\qquad \zeta_2=z_2-y_2-w(z_1-y_1),\qquad \dd z=\tau^{-1}\dd\zeta_1\dd\zeta_2 .
\]
At fixed $\zeta_1$, replacing $\zeta_2$ by zero moves $z$ by at most $Cs/\tau$ on the support of $\psi_s$. Subtract the value of $H_0(z)k_R(z_1-x_1)\overline{k_S(z_1-y_1)}$ there. By $\int\psi_s=0$ the integral for fixed $v,w$ is bounded by
\[
 \frac C{RS\tau}\frac{s}{\tau\kappa^{1/4}S}.
\]
For fixed $w$ and $\tau\asymp E$ we must have
\[
 |x_2-y_2-v(x_1-y_1)|\lesssim ES+r+s\lesssim ES .
\]
The admissible $v$ form a set of length $O(ES/(dR))$. Integration in $v,w$ and summation over dyadic $E$ give
\[
 \frac{C K^2}{d R^2}\sum_{E\gtrsim\kappa^{1/4}}\frac{\kappa^{3/4}}{E}
 \lesssim\frac{K^2}{d R^2}\kappa^{1/2}.
\]
Take the geometric mean of the resulting bound $CK^2R^{-2}\delta^{-1}d^{-1}\kappa^{1/4}$ and \eqref{hp:crossA} to get \eqref{hp:crossB}.
\end{proof}

\begin{lemma}\label{hp:lem-annulus}
Let $K\ge100$ and put
\[
 J=1000+\lceil1000\log_2 K\rceil,\quad L=1+\log J,\quad
 b=2^{-J},\quad m=\lceil12\log_2 J\rceil,\quad h=2^{-m}.
\]
Let $\nu_0$ be a positive measure of mass at most one supported on an arc of length at most $1/2$ in $S^1$. In an angular coordinate on this arc write
\[
 \theta(\alpha)=(\cos\alpha,\sin\alpha),\qquad
 \dd\nu_0(\theta(\alpha))=p(\alpha)\dd\alpha,\qquad 0\le p\le K .
\]
Extend $p$ by zero on the line. For a nonempty finite set $\mathcal R\subset(0,\infty)$ and $0\le g\in L^1(\R^2)$ put
\[
 \mathcal M_{h,\mathcal R}g(z)
 =\max_{t\in\mathcal R}\frac1t\int_{S^1}\int_t^{(1+h)t}g(z-s\theta)\dd s\dd\nu_0(\theta).
\]
For each $\lambda>0$ there are a measurable set $E$ and nonnegative functions $X,Y$ such that, with absolute constants,
\[
 |E|\lesssim\frac{\|g\|_1}{\lambda},\qquad
 \mathcal M_{h,\mathcal R}g\le X+Y\quad\text{on }E^c,\qquad
 \|X\|_1\lesssim L\|g\|_1,\quad \|Y\|_2^2\lesssim\lambda\|g\|_1 .
\]
\end{lemma}
\begin{proof}
For each $z$ take the first maximizing $t=t(z)$ in a fixed ordering of $\mathcal R$ and choose $T\in2^\Z$ with $T/2<t\le T$. Let $Q$ be the maximal dyadic squares with $\langle g\rangle_Q>\lambda$. Write
\[
 a_Q=\ell(Q),\quad u_Q=(g-\langle g\rangle_Q)\ind_Q,\quad
 g^0=g-\sum_Q u_Q,\quad E_1=\bigcup_Q20Q .
\]
Then
\[
 |E_1|\lesssim\lambda^{-1}\|g\|_1,\qquad
 \|g^0\|_2^2\le4\lambda\|g\|_1,\qquad \|u_Q\|_1\le8\lambda a_Q^2 .
\]
Outside $E_1$ the squares with $a_Q>T$ do not contribute. For $hT<a_Q\le T$ enlarge the radial interval to $[T/2,2T]$. The sum of the $L^1$ bounds is at most
\[
 C\sum_T\sum_{hT<a_Q\le T}\int_Q g\lesssim(1+m)\|g\|_1\lesssim L\|g\|_1 .
\]

For $a_Q\le bT$ round the endpoints of $[t,(1+h)t]$ outwards to the grid of step $hT$. Up to a factor of two the resulting kernel is one of $O(h^{-1})$ kernels
\[
 L_T(z)=\frac{p(\arg z)}{T|z|}\ind_{\{cT\le|z|\le dT\}}(z),\qquad
 1/4\le c<d\le2,\quad d-c\lesssim h .
\]
Positivity gives
\[
 L_T*\sum_{a_Q\le bT}g\ind_Q
 \le L_T*g^0+\sum_{l\ge J}\left|L_T*\sum_{a_Q=2^{-l}T}u_Q\right|.
\]
The terms $L_T*g^0$ and the contribution from the complement of the bad squares are bounded by a constant times
\[
 \int_{S^1}\sup_{r>0}\frac1r\int_0^r g^0(z-s\theta)\dd s\dd\nu_0(\theta).
\]
By Minkowski's inequality and the one-dimensional maximal theorem on parallel lines its squared $L^2$ norm is $O(\lambda\|g\|_1)$. For the mean-zero terms we claim, uniformly in $c,d$,
\begin{equation}\label{hp:corrA}
 \sum_{T\in 2^\Z}\left\|L_T*\sum_{a_Q=2^{-l}T}u_Q\right\|_2^2
 \lesssim K^2 2^{-l/4}\lambda\|g\|_1\qquad(l\ge J).
\end{equation}
Set $\tau=2^{-l}$. The correlation kernel satisfies
\[
 C_T(x)=\int L_T(z)L_T(z-x)\dd z,\qquad \|C_T\|_\infty\lesssim K^2T^{-2}.
\]
We show that
\[
 |x|\ge\tau^{1/4}T,\quad |x-x'|\le4\tau T
 \quad\Longrightarrow\quad |C_T(x')-C_T(x)|\lesssim K^2T^{-2}\tau^{1/4}.
\]
Scale to $T=1$ and write $z=r\theta(\alpha)$, $z-x=s\theta(\beta)$, $\gamma=|\sin(\alpha-\beta)|$. For $\gamma\le\sqrt\tau$ we have
\[
 |\sin(\alpha-\arg x)|=s\gamma/|x|\le2\tau^{1/4}.
\]
The same bound with constant four holds for $x'$. This part is $O(K^2\tau^{1/4})$. For $\gamma>\sqrt\tau$ keep $\alpha,\beta$ fixed. Then
\[
 \dd z=\frac{rs}{\gamma}\dd\alpha\dd\beta,\qquad
 \max(|r-r'|,|s-s'|)\le4\tau/\gamma\le4\sqrt\tau .
\]
The factor $rs$ cancels. On the symmetric difference of the two radial tests, at least one radius in the accepted pair is within $4\sqrt\tau$ of $c$ or $d$. In its own $z$ coordinates this strip has area $O(\sqrt\tau)$, proving the difference estimate.

Let $x_Q$ be the center of $Q$. Disjointness gives
\[
 \sum_{\substack{a_{Q'}=\tau T\\ |x_{Q'}-x_Q|\le aT}}\|u_{Q'}\|_1
 \lesssim\lambda a^2T^2\qquad (a\ge\tau).
\]
In the square expansion use $\|C_T\|_\infty$ for distances at most $2\tau^{1/4}T$. For larger distances use $\int u_Q=0$ and the difference bound. Only distances at most $5T$ occur. Thus
\[
 \left\|L_T*\sum_{a_Q=\tau T}u_Q\right\|_2^2
 \lesssim K^2\lambda(\tau^{1/2}+\tau^{1/4})\sum_{a_Q=\tau T}\|u_Q\|_1 .
\]
Sum over $T$ to get \eqref{hp:corrA}. Taking the square sum over the rounded intervals and then summing in $l$ gives an $L^2$ bound of
\[
 Ch^{-1/2}K\sum_{l\ge J}2^{-l/8}(\lambda\|g\|_1)^{1/2}
 \lesssim(\lambda\|g\|_1)^{1/2}.
\]

For the intermediate squares disjointness gives
\[
 g_T=\sum_{bT<a_Q\le hT}g\ind_Q,\quad
 \sum_T\|g_T\|_1\lesssim J\|g\|_1,\quad
 \int_{B(x,ChT)} g_T\lesssim_C\lambda(hT)^2 .
\]
In each of the three grids on the angle line start with all intervals $I_0$ of length $16h$ having positive mass. In a selected $I$ choose the maximal proper dyadic subintervals $I'$ with
\[
 d_{I'}>2d_I,\qquad d_I=\nu_0(I)/|I|.
\]
Write $\mathcal I$ for all selected intervals. Densities double along each chain. Since $\sum_{I_0}|I_0|\lesssim1$, concavity of $t\log(K/t)$ gives
\begin{equation}\label{hp:entropyA}
 \sum_{I\in\mathcal I}\nu_0(I)
 \le\sum_{I_0}\nu_0(I_0)\big(1+\log_2(K/d_{I_0})\big)
 \lesssim 1+\log K\lesssim J .
\end{equation}
If $0<|\alpha-\beta|<h$, choose dyadic $e$ with $e/2<|\alpha-\beta|\le e$. Take a grid interval of length $8e$ containing both angles and assign the pair to its smallest selected ancestor $I$, allowing equality. For fixed $\alpha,e,I$ the mass of admissible $\beta$ is at most $Ce d_I$ by maximality.

For the midpoint direction $\theta_I$ put $X_I(w)=w\cdot\theta_I$ and $Y_I(w)=w\cdot\theta_I^\perp$. Use only dyadic scales $S$ with $(S/2,S]\cap\mathcal R\ne\varnothing$. Let $S(x,\alpha)$ be the largest such scale for which some $I\in\mathcal I$ containing $\alpha$ satisfies
\begin{equation}\label{hp:recordA}
 \frac{d_I}{S^2}\int_{\substack{|X_I(y-x)|\le C_1 hS\\|Y_I(y-x)|\le C_1|I|S}}g_S(y)\dd y>\lambda J^{-4}
\end{equation}
Here $C_1$ is a large absolute constant. If there is no such scale, put $S(x,\alpha)=0$. For $hS(x,\alpha)<T\le S(x,\alpha)$ enlarge the radial interval as above. Integrating with $z=x+s\theta(\alpha)$ gives the $L^1$ bound
\[
 C\int g(x)\int\sum_{hS(x,\alpha)<T\le S(x,\alpha)}1\dd\nu_0(\theta(\alpha))\dd x
 \lesssim (1+m)\|g\|_1 .
\]
When $T\le hS(x,\alpha)$, take a witnessing $I$ and set $S=S(x,\alpha)$. Then
\[
 |X_I(z-x)|\le2hS,\qquad |Y_I(z-x)|\lesssim |I|hS .
\]
Hence \eqref{hp:recordA} holds at $z$ with $2C_1$ in place of $C_1$. Add the union of these level sets over $I,S$ to $E_1$. By Chebyshev's inequality, Fubini and \eqref{hp:entropyA}, the added measure is at most
\[
 \frac{CJ^4}{\lambda}\sum_{I\in\mathcal I}\sum_S h|I|d_I\|g_S\|_1
 \lesssim\frac{h J^6\|g\|_1}{\lambda}\lesssim\frac{\|g\|_1}{\lambda}.
\]

Square the remaining part with $T>S(x,\alpha)$. For fixed $T,\alpha,\beta$ off the null diagonal, the two factors use the same $t(z)$. Thus
\begin{gather*}
 x=z-s\theta(\alpha),\quad y=z-r\theta(\beta),\qquad
 T/2\le s,r\le2T,\quad |s-r|\le hT,\\
 \dd z\dd s\dd r=|\sin(\alpha-\beta)|^{-1}\dd x\dd y
 \asymp |\alpha-\beta|^{-1}\dd x\dd y .
\end{gather*}
If $e=|\alpha-\beta|\ge h$, then
\[
 y-x\in[T/2,T](\theta(\alpha)-\theta(\beta))+B(0,2hT).
\]
Covering this set by $O(e/h)$ balls of radius $ChT$ bounds the $y$ integral by $C\lambda ehT^2$. The contribution is at most
\[
 C\sum_T\|g_T\|_1\iint_{|\alpha-\beta|\ge h}
 \frac{\lambda ehT^2}{eT^2}\dd\nu_0(\theta(\alpha))\dd\nu_0(\theta(\beta))
 \lesssim\lambda hJ\|g\|_1 .
\]
For $0<|\alpha-\beta|<h$ use the assigned $e,I$. Then
\begin{gather*}
 |X_I(y-x)|\le C_1hT,\qquad |Y_I(y-x)|\le C_1|I|T,\\
 |(y-x)\cdot\theta(\alpha)^\perp|=r|\sin(\beta-\alpha)|\asymp eT .
\end{gather*}
For fixed $x,y,\alpha,T$ the last relation allows only boundedly many $e$. Integration in $\beta$ cancels $e^{-1}$ against the bound $Ce d_I$. Since $T>S(x,\alpha)$, the test \eqref{hp:recordA} fails at $T$ for every $I\ni\alpha$. The bound is therefore
\begin{align*}
 &C\sum_T\int_{\R^2}g_T(x)\int_{\{\alpha:\,T>S(x,\alpha)\}}\sum_{I\ni\alpha}
 \lambda J^{-4}\dd\nu_0(\theta(\alpha))\dd x\\
 &\qquad\lesssim\lambda J^{-4}\Big(\sum_T\|g_T\|_1\Big)\Big(\sum_{I\in\mathcal I}\nu_0(I)\Big)
 \lesssim\lambda\|g\|_1 .
\end{align*}
Collect the parts estimated in $L^1$ in $X$ and those estimated in $L^2$ in $Y$.
\end{proof}

\section{Proof of Theorem~\ref{thm:main-H1-pv}}\label{sec:singular}

We first construct the kernel on $S^1$. Choose an even function $0\le\eta_0\le1$ in $C_c^\infty((-2,2))$, equal to $1$ on $[-1,1]$. Write $\theta(\alpha)=(\cos\alpha,\sin\alpha)$. For $0<\rho<1/8$ put
\begin{equation}\label{eq:2D-A-kernels}
 \Theta_\rho(\theta(\alpha))=
 -\frac{\sgn(\cos\alpha)}{2\pi}\frac{\dd}{\dd\alpha}
                  \eta_0\left(\frac{\tan\alpha}{\rho}\right)
 \qquad(\cos\alpha\ne0)
\end{equation}
and set it to zero at $\cos\alpha=0$. This real odd function is supported where $\rho\le|\tan\alpha|\le2\rho$. On each of the arcs $|\alpha|\le\arctan(2\rho)$ and $|\alpha-\pi|\le\arctan(2\rho)$ modulo $2\pi$, it has integral zero and size $O(1/\rho)$. By~\eqref{eq:H1-atomic-norm},
\[
 \|\Theta_\rho\|_{H^1(S^1)}+\|\Theta_\rho\|_1\lesssim1 .
\]
By~\eqref{eq:general-pv-multiplier} the two arcs contribute equally. On $(-\pi/2,\pi/2)$ the sign of $\xi_1+\xi_2\tan\alpha$ changes at $\tan\alpha=-\xi_1/\xi_2$ if $\xi_2\ne0$. Integrating on either side yields
\begin{equation}\label{eq:2D-Theta-mult}
 \begin{aligned}
 m_{\Theta_\rho}(\xi)
 &=\frac{\mathrm i}2\int_{-\pi/2}^{\pi/2}
 \sgn(\xi_1+\xi_2\tan\alpha)\frac{\dd}{\dd\alpha}
              \eta_0\left(\frac{\tan\alpha}{\rho}\right)\dd\alpha\\
 &=-\mathrm i\sgn(\xi_2)\eta_0\left(\frac{\xi_1}{\rho\xi_2}\right).
 \end{aligned}
\end{equation}
For $\xi_2=0$, $\xi_1\ne0$ the multiplier vanishes.

For $j\ge1$ take the depth $D_j$ and mass $c_j$ of the $j$th group to be
\[
 D=D_j=2^{4\cdot2^j+6},\qquad c_j=\frac j{\sqrt{D_j}},\qquad \sum_{j\ge1}c_j<1 .
\]
Put
\[
 m=\lceil\log_2(100D)\rceil,\qquad a=2^{-m},\qquad b=2-a,\qquad
 T=\lceil a^{-1}\log(100D)\rceil .
\]
Starting with $K_0=\{0\}$, $w_0=L_0=0$, define for $1\le d\le D$
\begin{equation}\label{eq:2D-B-tree-params}
 \begin{aligned}
 u&=w_{d-1},\qquad U_d=m+L_{d-1},\qquad \gamma_d=2U_d+2u+1,\\
 K_d&=K_{d-1}\cup(\gamma_d+K_{d-1}),\qquad
 w_d=\gamma_d+u,\qquad L_d=T(2U_d+u+w_d).
 \end{aligned}
\end{equation}
Thus $\#K_d=2^d$ and $\max K_d=w_d$. Write $\mathcal K_j=K_D$, $N_j=w_D+L_D+1$. Since $T\asymp D\log D$ and
\[
 2T(1+L_{d-1})\le L_d\le m+w_d+L_d\le CT(m+w_{d-1}+L_{d-1}),
\]
we obtain $\log N_j\asymp D_j\log D_j$. Choose the following powers of two, starting from $r_0^-=1/2$,
\begin{equation}\label{eq:2D-C-apertures}
 \begin{aligned}
 M_j&=2^{(N_j+10)^2},\quad Q_j=M_j^4,\quad
 P_j=32M_j Q_j^{N_j}/r_{j-1}^-,\\
 r_j^-&=(4M_j P_j Q_j^{N_j})^{-1},\quad
 r_j^+=4M_j Q_j^{N_j}/P_j,\quad
 \rho_{j,k}=Q_j^{1/2-k}/P_j\quad(k\in\mathcal K_j).
 \end{aligned}
\end{equation}
As $0\le k<N_j$,
\[
 r_j^-<\rho_{j,k}<r_j^+=r_{j-1}^-/8,\qquad
 cN_j^3\le\log\frac{1}{\rho_{j,k}}
 \le\log\frac1{r_j^-}\le C\sum_{i\le j}N_i^3\le\exp(CD_j\log D_j).
\]
Indeed the last sum is at most $j\exp(CD_j\log D_j)$, and we enlarge $C$ to absorb $j$. Set
\begin{equation}\label{eq:2D-D-fixed-kernel}
 \Gamma_j=2^{-D_j}\sum_{k\in\mathcal K_j}\Theta_{\rho_{j,k}},
 \qquad \Omega_2=\sum_{j\ge1}c_j\Gamma_j .
\end{equation}
The supports are pairwise disjoint since distinct apertures differ by a factor of at least eight. The series converges absolutely in $H^1(S^1)$ to a real odd kernel. By~\eqref{eq:general-pv-multiplier} and~\eqref{eq:2D-Theta-mult},
\[
 m_{\Omega_2}=\sum_{j\ge1}c_j2^{-D_j}\sum_{k\in\mathcal K_j}m_{\Theta_{\rho_{j,k}}},
 \qquad \|m_{\Omega_2}\|_\infty\le1.
\]

Fix $1<\lambda_-<\lambda_+<2$ such that $\inf_{[\lambda_-,\lambda_+]}|\eta_0'|>0$. If $\rho=\rho_{j,k}$, then~\eqref{eq:2D-A-kernels} gives
\begin{equation}\label{eq:m-strip}
 |\Omega_2(\theta(\alpha))|\asymp c_j2^{-D_j}/\rho
 \qquad(\lambda_-\rho\le|\tan\alpha|\le\lambda_+\rho).
\end{equation}
These arcs have total length comparable to $\rho$. Since $\log(2^{D_j}/c_j)=O(D_j)$, here $\ell_2(|\Omega_2|)\asymp D_j\log D_j$, and the upper bound holds throughout the support of $\Gamma_j$. Thus
\begin{equation}\label{eq:first-log}
 \int_{S^1}|c_j\Gamma_j|\ell_2(|c_j\Gamma_j|)^\beta\dd\sigma_1
 \asymp_\beta c_j(D_j\log D_j)^\beta\qquad(\beta\ge0).
\end{equation}
The sum over $j$ is finite exactly when $\beta<1/2$. For every $\epsilon>0$, $u^{1/2}/\log^{1/2+\epsilon}(e+u)$ is eventually increasing. Hence
\[
 \int_{S^1}|\Omega_2|\frac{\sqrt{\ell_2(|\Omega_2|)}}{\ell_3(|\Omega_2|)^{1/2+\epsilon}}\dd\sigma_1
 \lesssim_\epsilon\sum_{j\ge1}\left(c_j+\frac j{(\log D_j)^\epsilon}\right)
 \lesssim_\epsilon\sum_{j\ge1}(c_j+j2^{-j\epsilon})<\infty .
\]

We now construct a polynomial for the $j$th group. Its conditional averages will give the lower bound for $M_{\Omega_2}$, and their partial derivatives will give the coefficients in the estimate for $T_{\Omega_2}$. We use the first-hit rule of Tseng~\cite[(3.5)]{Tseng2026} and the equal weights in Sun~\cite[(14)--(16)]{Sun}.

Fix $D=D_j$. The root carries the shifts $K_D$ and occupies the integer times from $w_D+1$ to $w_D+L_D$. A node $v$ of height $d\ge1$ carries $q+K_d$ and occupies $L_d$ consecutive times. With $u=w_{d-1}$, $U=U_d$ and $\gamma=\gamma_d$, divide these times into $T$ rounds. Round $i$ consists of the following intervals in order.
\[
 \begin{array}{c|cccccc}
  &I_{i,L}&v_{i,L}&\text{gap}&I_{i,R}&v_{i,R}&\text{gap}\\ \hline
  \text{length}&m&L_{d-1}&u&m&L_{d-1}&w_d
 \end{array}
\]
Here $I_{i,L},I_{i,R}$ are the test blocks. The two children $v_{i,L},v_{i,R}$ have height $d-1$ and carry shifts $q+K_{d-1}$ and $q+\gamma+K_{d-1}$, respectively. Leaves occupy no time. For each test time $s$ let
\[
 h(s)=
 \begin{cases}
 s-q-u,&s\in I_{i,L},\\
 s-q-w_d,&s\in I_{i,R}.
 \end{cases}
\]
Denote the set of test times by $\mathcal J$. If the round starts at $t+1$, the ranges of $h(s)-(t-q)$ are contained in
\begin{equation}\label{eq:first-hrange}
 \begin{array}{c|c}
 I_{i,L}&[1-u,m-u]\\
 v_{i,L}&[m+1-u,U]\\
 I_{i,R}&[U+1-\gamma,U+m-\gamma]\\
 v_{i,R}&[U+m+1-\gamma,-u-1].
 \end{array}
\end{equation}
Indeed, in each subtree $s-h(s)$ lies between the smallest and largest shifts of that subtree. The four intervals are disjoint, and the upper bound $-U-u-w_d$ for the preceding round is below $U+1-\gamma$. Induction gives injectivity of $h$, and $1\le h(s)\le s<N_j$ follows from the starting time at the root.

For $z\in[-1,1]^{\mathcal J}$ set $F_v=1$ at a leaf. At an internal node put
\begin{equation}\label{eq:2D-E-poly}
 \begin{aligned}
 \ell_i&=\prod_{s\in I_{i,L}}\frac{1+z_s}2,\quad
 r_i=\prod_{s\in I_{i,R}}\frac{1+z_s}2,\quad C_i=(1-\ell_i)(1-r_i),\\
 F_v&=\sum_{i=1}^T\Big(\prod_{\nu<i}C_\nu\Big)
       \frac ba\ell_i r_i F_{v_{i,L}}F_{v_{i,R}}+\prod_{i=1}^TC_i .
 \end{aligned}
\end{equation}
All factors in each product use disjoint variables. Thus $F=F_{\rm root}$ is multilinear and nonnegative. At $z=0$, $\ell_i=r_i=a$ and $C_i=1-ab$. Inductively,
\[
 F_v(0)=ab\sum_{i=0}^{T-1}(1-ab)^i+(1-ab)^T=1 .
\]
The same identity holds for any remaining sequence of rounds. If the $z_s$ are independent fair signs, $\mathbb EF=1$. Since $b/a=2^{m+1}-1$, $F$ takes nonnegative integer values on signs. Its coefficients satisfy
\[
 F(z)=\sum_{S\subset\mathcal J}a_S\prod_{s\in S}z_s,\qquad
 |a_S|=\left|\mathbb E\left(F(z)\prod_{s\in S}z_s\right)\right|\le1 .
\]

At each node the $2T$ variables $\ell_i,r_i$ are independent Bernoulli variables of mean $a$. Follow the first round with at least one of $\ell_i,r_i$ equal to $1$, descending into the corresponding child if exactly one equals $1$. Each newly entered subtree uses signs independent of the earlier tests. At a given height the probabilities of no hit and of a double hit in the first successful round are
\[
 (1-ab)^T\le\frac1{100D},\qquad
 a^2\sum_{i=0}^{T-1}(1-ab)^i\le a/b\le\frac1{100D}.
\]
Thus with probability at least $49/50$ the first hit at each height is single-sided. Conditional on this event, the sides $B_d\in\{L,R\}$, $1\le d\le D$, are independent and fair by symmetry and independence of the descendant signs. Let $\mathcal G$ require in addition that each first round is a miss, both sides occur at least $D/4$ times each and at least one of $B_D,\ldots,B_{D-5}$ is $R$. A first-round hit has probability at most $2a$ at any reached node. By the union bound and Chebyshev's inequality for the number of left hits,
\begin{equation}\label{eq:first-prob}
 \mathbb P(\mathcal G)\ge49/50-2aD-4/D-2^{-6}>9/10 .
\end{equation}

For integers $p$ and $k\in K_D$ put
\begin{equation}\label{eq:first-G}
 G_{p,k}(z)=F\left((z_s\ind_{\{h(s)\le p,\ s\le p+k\}})_{s\in\mathcal J}\right).
\end{equation}
We call a variable visible if it satisfies both inequalities. By multilinearity, setting all other variables to zero gives the conditional average given the visible signs for fixed $p,k$. We shall evaluate these polynomials at indices selected along a path in $\mathcal G$.

At a node of height $d$ on the path let $t+1$ be the starting time of the first successful round. If $k$ belongs to the shift set of the selected child and
\begin{equation}\label{eq:first-window}
 p+q-t\in
 \begin{cases}
 [m,U],& B_d=L,\\
 [U+u+m-\gamma,\,2U+u-\gamma],& B_d=R,
 \end{cases}
\end{equation}
then all earlier rounds are visible since $s\le t-w_d$, $h(s)\le t-q-w_d$ and $p+q\ge t-w_d$. In the successful round the lower endpoints in~\eqref{eq:first-window} ensure that the whole successful test is visible. The opposite test and its descendants are hidden by~\eqref{eq:first-hrange}, since
\[
 \begin{aligned}
 B_d=L&\ \Longrightarrow\ p+k\le t+U+u<s &&\text{on the right},\\
 B_d=R&\ \Longrightarrow\ p\le t-q-u-1<h(s) &&\text{on the left}.
 \end{aligned}
\]
Thus the opposite test and subtree have values $a$ and $1$, respectively. The visible hit makes $C_i=0$. By~\eqref{eq:2D-E-poly} the node contributes $b$ times the selected child's polynomial with the same substitution. This equality holds as an identity in the remaining variables of that child.

To verify~\eqref{eq:first-window}, let $s_0$ be the last time of a successful test along the path in the selected subtree, and $k_0$ any shift of this subtree. The first round in that subtree is a miss and has length at least $u$. Thus, writing $t'$ for the time just before the successful test at the current node and $q'$ for the least shift of the selected child, we have
\[
 (t',q')=
 \begin{cases}
 (t,q),&B_d=L,\\
 (t+U+u,q+\gamma),& B_d=R,
 \end{cases}\qquad
 t'+m+u\le s_0\le t'+U,\qquad q'\le k_0\le q'+u .
\]
Hence $p=s_0-k_0$ satisfies~\eqref{eq:first-window}. The same holds at height one for the last time of its own successful test and the shift of the terminal leaf, since $u=0$.

First take $s_0$ at height one and $k_0$ the terminal shift. Use the same $p=s_0-k_0$ for all $k$. At each right hit of height $d$, take all $k\in q+K_{d-1}$. By \eqref{eq:first-window},
\[
 p+k\le t+2U+u-\gamma+u=t-1 .
\]
All earlier rounds are visible and missed, while this and all remaining rounds are hidden. Thus the value at this node is $1$. Each of the $D-d$ ancestors contributes the factor $b$ above. The sets of shifts are disjoint since their first departures from the path occur at different heights. Consequently, on $\mathcal G$,
\begin{equation}\label{eq:m-tree}
 2^{-D}\sum_{k\in K_D}G_{p,k}(z)
 \ge 2^{-D}\sum_{d:B_d=R}2^{d-1}b^{D-d}
 \ge\frac D8(1-a/2)^D\ge\frac D{10}.
\end{equation}

For the principal value, fix a left hit of height $d\le D-6$ and let $s$ be the last time of that test. Write $\partial_s$ for differentiation in $z_s$ before evaluating at the signs. For each $k\in K_D$ we claim that
\begin{equation}\label{eq:first-derivative}
 \partial_s G_{s-k,k}(z)=\frac{b^{D-d}}2\ind_{\{k\in q+K_{d-1}\}},
 \qquad
 \partial_s F\big((z_\nu\ind_{\{\nu\le s\}})_\nu\big)=0 .
\end{equation}
Here $q+K_d$ is the set of shifts at the chosen node. For $k\in q+K_{d-1}$, $p=s-k$ satisfies~\eqref{eq:first-window} at every ancestor. Each contributes $b$. At the chosen node $s=t+m$, $h(s)=s-q-u\le p$. The earlier rounds and the left test are visible. All later times are hidden, so the remaining rounds have mean one. The expression at the node is therefore
\[
 \frac ba\ell_i a+(1-\ell_i)(1-a)=1-a+\ell_i,\qquad
 \partial_s\ell_i=\frac12\prod_{\nu\in I_{i,L}\setminus\{s\}}\frac{1+z_\nu}2=\frac12 .
\]
If $k$ departs from the path by moving right at a left hit, including the chosen hit, then $k>s-h(s)$ and $z_s$ is hidden. If it departs by moving left at a right hit, denote the parameters of that ancestor by $t,q,u,U$. We have
\[
 s>t+U+u,\qquad k\le q+u,\qquad s-k>t-q+U .
\]
Thus the left test is visible and has value $\ell_i=0$. In~\eqref{eq:2D-E-poly} every occurrence of $z_s$ in this ancestor is multiplied by $\ell_i$, so the derivative vanishes. When all times up to $s$ are visible, a right hit among the top six levels gives the same vanishing. This proves~\eqref{eq:first-derivative}.

To see how these derivatives arise, test $F$ on one-variable trigonometric polynomials. Let $Z$ have mean zero and degree at most $M_j$. Substitute
\[
 z_s=Z(u_s),\qquad u_s=Q_j^{h(s)}x+P_jQ_j^s y+\delta_s\pmod1,
 \qquad \delta\in\T^{\mathcal J}.
\]
A nonempty monomial indexed by $S$ contributes frequencies
\[
 \xi=\left(\sum_{s\in S}\nu_s Q_j^{h(s)},\ P_j\sum_{s\in S}\nu_s Q_j^s\right),
 \qquad 1\le|\nu_s|\le M_j .
\]
Let $s_*=\max S$ and $h(s^\sharp)=\max_{s\in S}h(s)$. Since $h$ is injective, each leading term has relative error at most $M_j/(Q_j-1)$, by summing the lower powers. Hence
\[
 \sgn\xi_2=\sgn\nu_{s_*},\qquad
 \frac{Q_j^{h(s^\sharp)-s_*}}{2M_jP_j}
 \le\left|\frac{\xi_1}{\xi_2}\right|
 \le\frac{2M_j Q_j^{h(s^\sharp)-s_*}}{P_j}.
\]
The ratio lies in $(r_j^-,r_j^+)$. Dividing by $\rho_{j,k}$ inserts the power $Q_j^{h(s^\sharp)-s_*+k-1/2}$, and $\sqrt{Q_j}>8M_j$. This gives the comparison of maxima in Tseng~\cite[(2.3)]{Tseng2026} in the form
\begin{equation}\label{eq:2D-eta0-01}
 \eta_0\left(\frac{\xi_1}{\rho_{i,k}\xi_2}\right)=
 \begin{cases}
 1,&i<j,\\
 \ind_{\{\max_{s\in S}h(s)\le s_*-k\}},&i=j,\\
 0,&i>j .
 \end{cases}
\end{equation}

Write $\mathcal H$ for the circular Hilbert transform on $\T$ with multiplier $-\mathrm i\sgn\nu$. By~\eqref{eq:2D-Theta-mult} and~\eqref{eq:2D-eta0-01}, the sign factor replaces $Z(u_{s_*})$ by $(\mathcal H Z)(u_{s_*})$. Thus the periodic output on $F(z)-1$ is $Y[Z](u)$, where on the product torus $\T^{\mathcal J}$ we put
\begin{equation}\label{eq:first-response}
 \begin{aligned}
 Y[Z](u)&=\sum_{s\in\mathcal J}A_s(z)(\mathcal H Z)(u_s),\qquad
 z=(Z(u_s))_{s\in\mathcal J},\\
 A_s(z)&=c_j2^{-D}\sum_{k\in K_D}\partial_s G_{s-k,k}(z)
   +\Big(\sum_{i<j}c_i\Big)\partial_s F\big((z_\nu\ind_{\{\nu\le s\}})_\nu\big).
 \end{aligned}
\end{equation}
Indeed, after the substitution in $G_{s-k,k}$, differentiation retains precisely the monomials with $\max S=s$ and $\max_{\nu\in S}h(\nu)\le s-k$, removing their factor $z_s$.

Take $Z_0(u)=\sgn(\cos2\pi u)$, $w=\mathcal H Z_0$ in~\eqref{eq:first-response}, with product Haar probability measure. Parseval gives $\int_\T w^2=1$. For the fourth moment we use the positive-frequency argument for the M.~Riesz theorem~\cite{Grafakos2014}. Let $Z_r,w_r$ be the Poisson means of $Z_0,w$. Then $Z_r+\mathrm i w_r$ has only strictly positive frequencies, so
\[
 \int_\T w_r^4=6\int_\T Z_r^2w_r^2-\int_\T Z_r^4\le6\|w_r\|_2^2\le6 .
\]
Fatou's lemma gives $w\in L^4$. Passing to the limit in $L^4$ yields
\[
 0=\operatorname{Re}\int_\T(Z_0+\mathrm i w)^4
 =1-6\int_\T w^2+\int_\T w^4,\qquad \int_\T w^4=5 .
\]
Reflection preserves $Z_0$ and negates $w$, while translation by $1/2$ negates both. Thus conditional on all signs $z_s=Z_0(u_s)$, the $w(u_s)$ are independent and centered, with second and fourth moments $1$ and $5$. By~\eqref{eq:first-derivative}, on $\mathcal G$ at least $D/4-6\ge D/5$ distinct times satisfy
\[
 A_s(z)=c_j2^{-D}2^{d-1}\frac{b^{D-d}}2
 =\frac{c_j}4(1-a/2)^{D-d}>\frac{c_j}5 .
\]
Consequently, for $Y=Y[Z_0]$,
\[
 \begin{aligned}
 \mathcal V&=\mathbb E(Y^2\mid z)=\sum_s A_s(z)^2\ge Dc_j^2/125=j^2/125,\\
 \mathbb E(Y^4\mid z)&=3\mathcal V^2+2\sum_s A_s(z)^4\le5\mathcal V^2.
 \end{aligned}
\]
Paley--Zygmund applied to $Y^2$ gives conditional probability at least $1/20$ for $|Y|>\sqrt{\mathcal V/2}$. With $\Lambda=j/32$ we obtain from~\eqref{eq:first-prob}
\[
 \mathbb P\{|Y[Z_0]|>2\Lambda\}\ge9/200.
\]

Let $Z$ be the Fej\'er mean of $Z_0$ of order $M_j$. Then $|Z|\le1$, $\int Z=0$, and $|\widehat Z_0(\nu)|\lesssim|\nu|^{-1}$ for $\nu\ne0$ gives
\[
 \|Z-Z_0\|_2^2\lesssim
 \sum_{\nu=1}^{M_j}\frac{\nu^2}{(M_j+1)^2}\frac1{\nu^2}
 +\sum_{\nu>M_j}\nu^{-2}\lesssim M_j^{-1}.
\]
In~\eqref{eq:first-response} each nonconstant monomial contributes one product with coefficient bounded by $|a_S|\sum_i c_i\le1$. Replacing one factor at a time, using independence and $\|\mathcal H\|_{2\to2}=1$, gives
\[
 \|Y[Z]-Y[Z_0]\|_{L^2(\T^{\mathcal J})}\lesssim 2^{N_j}N_jM_j^{-1/2}=o(1).
\]
Thus $\mathbb P\{|Y[Z]|>\Lambda\}\ge9/400$ for large $j$. At fixed $X=(x,y)$ the map $\delta\mapsto u$ is a translation on the torus. By Fubini we may fix $\delta$ so that the periodic polynomials
\[
 V(X)=F((Z(u_s))_s)-1,\qquad W(X)=Y[Z](u)
\]
satisfy $|\{X\in[0,1)^2:|W(X)|>\Lambda\}|\ge9/400$. Here $V$ has mean zero since $\xi_2\ne0$ for all nonempty monomials. Choose $0\le\zeta\le1$ in $C_c^\infty(\R^2)$ equal to one on $[0,1]^2$ and supported in $[-1,2]^2$. For positive integers $R$ put
\[
 \zeta_R(X)=\zeta(X/R),\qquad \varphi_R=\zeta_R(1+V)\ge0,\qquad
 R^2\le\|\varphi_R\|_1\le9R^2 .
\]
As $\|m_{\Omega_2}\|_\infty\le1$, Chebyshev's inequality and~\eqref{eq:periodic-local-L2} give
\[
 \begin{aligned}
 |\{|T_{\Omega_2}\zeta_R|>\Lambda/4\}|&\le144R^2/\Lambda^2,\\
 |\{|T_{\Omega_2}(\zeta_R V)-\zeta_R W|>\Lambda/4\}|&=o_j(R^2)
 \qquad(R\to\infty).
 \end{aligned}
\]
Take $j$ large and then $R$ sufficiently large. By periodicity, $|T_{\Omega_2}\varphi_R|>\Lambda/2$ on a subset of $[0,R]^2$ of measure at least $9R^2/800$. Thus $u_j=\varphi_R/\|\varphi_R\|_1$ satisfies
\[
 \|T_{\Omega_2}^*u_j\|_{1,\infty}\ge\|T_{\Omega_2}u_j\|_{1,\infty}\gtrsim j .
\]

We next realize~\eqref{eq:m-tree} by dyadic rectangles. Write $A=\log_2 Q_j\in4\N$, $B=\log_2 P_j\in\N$. For $X=(x,y)$ in $Q=[0,1)^2$ let $x_i,y_i$ denote the binary digits, using terminating expansions at dyadic rationals. Put
\[
 z_s=(-1)^{x_{Ah(s)}+y_{B+As}},\qquad g_j=\ind_Q F((z_s)_s).
\]
The positions in each coordinate are distinct, so the signs are independent and fair and $\|g_j\|_1=1$. At a point of $\mathcal G$ choose $p$ as in~\eqref{eq:m-tree}. For $k\in K_D$ let
\[
 \ell=A(p+3/4),\quad H=2^{-\ell},\quad \rho_k=\rho_{j,k},\quad
 v_k=\ell+\log_2(1/\rho_k)=B+A(p+k+1/4).
\]
Let $R_k$ be the half-open dyadic rectangle containing $X$ with sides $H,2^{-v_k}=H\rho_k$. For fixed $p,k$ the horizontal and vertical digits in $z_s$ are fixed on $R_k$ precisely for $h(s)\le p$ and $s\le p+k$, respectively. Each remaining sign retains an independent free digit. Neither coordinate uses any of the next $A/4-1$ positions after its depth. Hence for each dyadic subrectangle $P_k$ obtained by subdividing both sides $C<A/4$ generations,
\[
 \int_{P_k}g_j=2^{-2C}\int_{R_k}g_j
 =2^{-2C}H^2\rho_k G_{p,k}(z).
\]

Move from $X$ toward the farther endpoint on each axis of $R_k$ by distances $H/8$ and $\lambda_0 H\rho_k/8$, respectively, where $\lambda_-<\lambda_0<\lambda_+$. In coordinates normalized by the side lengths, both distances lie in $[1/8,1/4]$. A fixed neighborhood of the resulting point remains in $R_k$ and satisfies the strict slope bounds below. Thus we can fix $C$ independently of $j,k,X$ and choose $P_k$ so that all $X'\in P_k$, $Z=X-X'$, satisfy
\[
 H/16<|Z|<H,\qquad \lambda_-\rho_k<|Z_2/Z_1|<\lambda_+\rho_k .
\]
The $P_k$ are disjoint by the slope bounds. For large $j$ we have $C<A/4$. Combining~\eqref{eq:m-strip} and~\eqref{eq:m-tree} at the common radius $2H$ gives
\begin{equation}\label{eq:m-ball}
 A_{2H}^{\Omega_2}g_j(X)
 \gtrsim c_j2^{-D} H^{-2}\sum_{k\in K_D}\rho_k^{-1}\int_{P_k}g_j
 \gtrsim c_j D_j=j\sqrt{D_j}\qquad(X\in\mathcal G).
\end{equation}

Choose $r\in\N$ with $2^r\ge\max g_j$. Use $r$ new horizontal digits beyond all those used in $g_j$ and beyond all possible horizontal depths of $P_k$ to generate a uniform integer $U_r\in\{0,\dots,2^r-1\}$. Let $E_j=\{X\in Q: U_r<g_j(X)\}$. For $P=Q$ and every fixed candidate $P_k$, $U_r$ is independent of $(g_j,\ind_P)$. Since $g_j$ is integer valued,
\[
 2^r\int_P\ind_{E_j}=\int_Pg_j,\qquad |E_j|=2^{-r}.
\]
These identities hold simultaneously for all candidate rectangles. Applying the lower bound in~\eqref{eq:m-ball} to the selected $P_k$ and using~\eqref{eq:first-prob}, we obtain
\[
 \frac{\|M_{\Omega_2}\ind_{E_j}\|_{1,\infty}}{|E_j|}
 \gtrsim c_jD_j\longrightarrow\infty .
\]

Finally let $n=2+s>2$ and $\Omega_n=\mathcal E\Omega_2$. Lemma~\ref{lem:dimension-lifting} gives the spherical $H^1$ bound and the failure of weak type $(1,1)$ for $T_{\Omega_n}$, hence also for $T_{\Omega_n}^*$. By~\eqref{eq:lifting-kernel-def} and~\eqref{eq:cylindrical-jacobian},
\[
 |\Omega_n(\Psi(\theta,v))|\lesssim_n|\Omega_2(\theta)|,\qquad
 |\Omega_n|\dd\sigma_{n-1}=|\Omega_2(\theta)|\psi(v)\dd\sigma_1(\theta)\dd v .
\]
Thus \eqref{eq:log} and the moment bounds for all $0\le\beta<1/2$ persist. Restricting $v$ to a ball on which $\psi$ is bounded below by a positive constant also gives divergence at $\beta=1/2$ by~\eqref{eq:first-log}. For the displacements $Z$ used in~\eqref{eq:m-ball}, $|W|<|Z|/2$ implies $|(Z,W)|<2H$, and
\[
 \int_{|W|<|Z|/2}
 \left|\Omega_n\left(\frac{(Z,W)}{|(Z,W)|}\right)\right|\dd W
 \ge |Z|^s|\Omega_2(Z/|Z|)|\gtrsim_n H^s|\Omega_2(Z/|Z|)|.
\]
The inequality follows by setting $W=|Z|v$ and using $\int\psi=1$. Since $p=h(s_0)\ge1$, we have $2H\le2^{1-A}\to0$ as $j\to\infty$. Hence for large $j$, if $Y\in[1/4,3/4]^s$ and $|W|<|Z|/2$, then $Y-W\in[0,1)^s$. The factor $H^s$ above cancels the additional factor $H^{-s}$ in the average up to a dimensional constant. Applying~\eqref{eq:m-ball} on $\mathcal G\times[1/4,3/4]^s$ as in the plane, we obtain
\[
 \frac{\|M_{\Omega_n}\ind_{E_j\times[0,1)^s}\|_{1,\infty}}
      {|E_j\times[0,1)^s|}
 \gtrsim_n c_jD_j\longrightarrow\infty .
\]
This completes the proof.

\section{Proof of Theorem~\ref{thm:separation}}\label{sec:separation}

We use the caps $C_s$ and the functions $U_s$ in \eqref{eq:caps}. We recall the shifts in Sun~\cite[Proposition~2.3 and (19)]{Sun}. For each $j\ge2$ start a new recursion with
\[
 \ell=\ell(j)=2^{j^2},\qquad b=\lceil 3\log_2(\ell+1)\rceil,\qquad
 D=2^{2b},\qquad h_0=1,\quad S_0=\{0\}.
\]
For $1\le t\le\ell$ set
\begin{equation}\label{eq:sunshift}
\begin{aligned}
 H_t&=Db+D(h_{t-1}+b)+h_{t-1}+1,\qquad h_t=4H_t,\\
 S_t&=S_{t-1}\cup(2H_t+S_{t-1}).
\end{aligned}
\end{equation}
Since $H_t>h_{t-1}$, induction gives
\[
 S_t\subset [0,h_t)\cap\Z,\quad \# S_t=2^t,\quad
 (4D)^t\le h_t\le(CDb)^t,\quad
 \log h_\ell\lesssim\ell\log(\ell+1).
\]
Put
\begin{equation}\label{eq:sunkernel}
 G_j=2^{-\ell(j)}\sum_{s\in S_{\ell(j)}}U_s,\qquad
 A_0=\sum_{j\ge2}\frac{j^4}{\ell(j)},\qquad
 G=\frac1{A_0}\sum_{j\ge2}\frac{j^4}{\ell(j)}G_j,\qquad
 \Omega(\theta)=\sgn(\theta_2)G(\theta).
\end{equation}
Here $G$ is precisely the kernel of Sun~\cite[(19)]{Sun} with shift parameter $B=0$. Since $|\Omega|=G$ almost everywhere, Sun's Theorem~1.1 gives
\[
 \sup_{0<|E|<\infty}\frac{\|M_\Omega\chi_E\|_{1,\infty}}{|E|}
 =\sup_{0<|E|<\infty}\frac{\|M_G\chi_E\|_{1,\infty}}{|E|}=\infty .
\]
On either component of $C_s$, the integral of $\sgn(\theta_2)$ vanishes by reflection. Thus $\sgn(\theta_2)U_s$ is the average of two $(1,\infty)$-atoms. Since $G$ is even and the positive coefficients in \eqref{eq:sunkernel} sum to one, $\Omega$ is odd and \eqref{eq:H1-atomic-norm} gives $\|\Omega\|_{H^1(\Sn)}\lesssim_n1$.

The moment estimate of Sun~\cite[Theorem~1.1]{Sun} follows here from $\sigma(C_s)\asymp_n 2^{-3s(n-1)}$. Indeed,
\[
 \ell_2(2\|G_j\|_\infty)\lesssim_n 1+\log h_\ell\lesssim_n\ell(j)\log(\ell(j)+1).
\]
At each point the terms with $G_j<G/2$ contribute at most $G/2$ to the sum defining $G$. On the remaining terms $G\le2G_j$. Since $\int G_j\dd\sigma=1$, for $0\le\beta<1$ we obtain
\[
 \int_{\Sn}G\,\ell_2(G)^\beta\dd\sigma
 \le\frac2{A_0}\sum_{j\ge2}\frac{j^4}{\ell(j)}\ell_2(2\|G_j\|_\infty)^\beta
 \lesssim_n\sum_{j\ge2}j^4\ell(j)^{\beta-1}\log^\beta(\ell(j)+1)<\infty .
\]

For the principal value, apply Lemma~\ref{pv:weak} with $\mathcal I=S_{\ell(j)}$ and $N=2^{\ell(j)}$. For $f\in C_c^\infty(\R^n)$,
\[
 \left\|T_{\sgn(\theta_2)G_j}f\right\|_{1,\infty}
 =\left\|2^{-\ell(j)}\sum_{s\in S_{\ell(j)}}T_sf\right\|_{1,\infty}
 \lesssim_n\sqrt{\ell(j)}\,\|f\|_1 .
\]
By~\eqref{eq:fixed-smooth-Linf}, convergence in $L^1(\Sn)$ of the series defining $\Omega$ gives uniform convergence in $x$ of
\[
 T_\Omega f=\frac1{A_0}\sum_{j\ge2}\frac{j^4}{\ell(j)}T_{\sgn(\theta_2)G_j}f .
\]
Choose $c>0$ so that $\sum_{j\ge2}c/j^2=1$. Assigning the threshold $c\lambda/j^2$ to the $j$th summand gives
\begin{align*}
 \lambda|\{|T_\Omega f|>\lambda\}|
 &\le\frac1{cA_0}\sum_{j\ge2}\frac{j^6}{\ell(j)}
        \left\|T_{\sgn(\theta_2)G_j}f\right\|_{1,\infty}\\
 &\lesssim_n\frac{\|f\|_1}{A_0}\sum_{j\ge2}j^6 2^{-j^2/2}
 \lesssim_n\|f\|_1 .
\end{align*}
Thus $T_\Omega$ extends by density to a bounded operator from $L^1$ to $L^{1,\infty}$.

It remains to prove that $T_\Omega^*$ fails restricted weak type $(1,1)$. At each point we shall use one truncation radius for all the caps. Fix a large $j$ and put $\ell=\ell(j)$. Of the two halves of $S_\ell$ in \eqref{eq:sunshift}, we use $2H_\ell+S_{\ell-1}$ for the lower bound. Let
\begin{equation}\label{mx:parameters}
 r=\lfloor\ell/4\rfloor,\qquad t_0=\ell-1-r,\qquad L=h_{t_0}.
\end{equation}
We assign variables to the last $r$ levels of $S_{\ell-1}$, keeping all shifts in $S_{t_0}$. Since $H_t/h_{t-1}\ge D\ge(\ell+1)^6$ and $\log h_\ell\lesssim\ell\log(\ell+1)$, we have $L\ge(4D)^{t_0}$ and $2^r\log\ell+\log h_\ell=o(L)$.

Consider two finite families $\bx=(X_u)$ and $\by=(Y_v)$ of independent variables, each uniform on $\T$. The indices are integer positions, distinct within each family. Write $P_{a,b}F$ for the conditional expectation of $F$ given $X_u$ with $u\le a$ and $Y_v$ with $v\le b$. Let $\HH_v$ be the circle Hilbert transform in $Y_v$, with multiplier $-\ii\sgn m$ and $\sgn 0=0$. Put
\begin{equation}\label{mx:model}
 \LL_{s,k}F=\sum_{v\le k+s}\HH_v P_{v-s,v}F,\qquad
 \mathcal U_{t,k} F=2^{-t}\sum_{s\in S_t}\LL_{s,k}F .
\end{equation}
For a character with frequencies $(p_u),(m_v)$, denote the last positions of nonzero frequencies by $u,v$, respectively, taking $-\infty$ for an empty family. Only the last such $Y_v$ can contribute. The multiplier of $\LL_{s,k}$ is $-\ii\sgn m_v$ if $v>-\infty$ and $u\le v-s\le k$, and zero otherwise. Thus $\|\LL_{s,k}\|_{2\to2}\le1$.

For any ordered list $Z=(Z_1,\ldots,Z_T)$ write
\begin{equation}\label{mx:hilbert}
 \HH_Z W=\sum_{l=1}^T\HH_{Z_l}\E(W\mid Z_1,\ldots,Z_l).
\end{equation}
Here $\HH_{Z_l}$ acts in $Z_l$ and any external parameters are held fixed. Grouping the characters by the last nonzero frequency gives $\|\HH_Z W\|_2\le\|W\|_2$ and $\E(W\HH_Z W)=0$ for real $W$. We also use \eqref{mx:hilbert} for concatenated lists.

Adapting the two sequences of trials in Sun~\cite[Sections~2.1--2.2]{Sun}, we construct a nonnegative multiple $F$ of an indicator with $\E F=1$ and a finite set of integers $k$ such that
\begin{equation}\label{mx:prob}
 \Prob\left\{\max_k \mathcal U_{\ell-1,k}F\ge c\ell\right\}\ge 3/4.
\end{equation}
All positions and candidates will lie in $[1,h_{\ell-1}]$. Positions in the same family will be at least $L$ apart, and for every $u,v,k$ and $s\in S_{\ell-1}$ we require
\begin{equation}\label{mx:gaps}
 |v-s-u|\ge L,\qquad |v-s-k|\ge L .
\end{equation}

Set
\begin{equation}\label{mx:trial}
 T=\ell^2,\qquad q=T^{-1},\qquad M=T+T^2,\qquad \tau=1-q,\qquad
 \kappa=\left(q^2\sum_{m=1}^M\tau^{2(m-1)}\right)^{-1}.
\end{equation}
Thus $\kappa q=(2-q)/(1-\tau^{2M})$. At level $t_0$ take $F=1$ with no variables and the sole candidate $k=1$. Given the construction at level $t-1$, we now define $F$ and the candidates at level $t$, where $t_0<t\le\ell-1$.

Arrange the trials in three successive blocks of lengths $T,M-T,M-T$. At each trial $\nu$ take $A_\nu,X_\nu^0$ in the first family, $Y_\nu^0$ in the second, and two independent copies $F_\nu^L,F_\nu^R$ of the function at level $t-1$. Add to the second family $Z_\nu$ in the first block and $B_\nu$ in the other two blocks. All new variables and copies are independent. Addition in the trials is modulo one. Write $z_l=X_l^0+Z_l$ for $1\le l\le T$ and let
\begin{equation}\label{mx:event}
 \mathcal D=\bigcup_{l=1}^T\left\{2q<z_l<3q,\quad
 z_i\notin[-2q,3q]\pmod 1\quad(i\ne l)\right\}.
\end{equation}
Always use the first block, followed by the last block on $\mathcal D$ and the middle block on $\mathcal D^c$. Denote the $m$th active trial by $\nu(m)$, $1\le m\le M$. The two tests at an active trial $\nu$ are given by
\[
 \begin{array}{c|cc}
 & X\text{ hits}&Y\text{ hits}\\ \hline
 \text{first block}&z_\nu\in[0,q)&Y_\nu^0+A_\nu\in[0,q)\\
 \text{middle or last block}&X_\nu^0+B_\nu\in[0,q)&Y_\nu^0+A_\nu\in[0,q)
 \end{array}
\]
Let $I,J$ be the first hit times in the two families, counted in active trials, with value $\infty$ if there is no hit. Define
\begin{equation}\label{mx:function}
 F=\kappa\sum_{m=1}^M\ind_{\{I=J=m\}}F_{\nu(m)}^L F_{\nu(m)}^R .
\end{equation}
With $\bx,\by$ now including the variables of all copies, we claim that
\begin{equation}\label{mx:mean}
 \E(F\mid\bx)=\E(F\mid\by)=1,\qquad
 F\in\{0,\kappa^{\,2^{t-t_0}-1}\}.
\end{equation}
Indeed, given $\bx$, the $z_l$ are independent and uniform. The $B_\nu$ in the selected block remain independent and uniform, and all $Y_\nu^0$ are independent of the selection. Given $\by$, the $X_l^0$ make the $z_l$ independent and uniform, the selected block uses fresh $X_\nu^0$, and the independent $A_\nu$ determine the $Y$ hits. Thus in either case the conditional probability of $I=J=m$ is $q^2\tau^{2(m-1)}$. Each copy has conditional mean one by induction. By \eqref{mx:trial} the sum has conditional mean one, and at most one summand in \eqref{mx:function} is nonzero. This proves \eqref{mx:mean}.

Write $H=H_t$ and $h=h_{t-1}$. Give each $A_\nu,Z_l,B_\nu$ and the starting position $d_\nu$ of each trial a separate position. Use successive multiples of $10h$, starting with $10h$, in the order
\[
 \underbrace{A_\nu}_{\text{all}}\quad
 \underbrace{d_\nu}_{\text{first}}\quad
 \underbrace{d_\nu}_{\text{middle}}\quad
 Z_1,\ldots,Z_T\quad
 \underbrace{d_\nu}_{\text{last}}\quad
 \underbrace{B_\nu}_{\text{all}} .
\]
All these positions are below $H/4$, since there are $O(\ell^4)$ of them and $H/h\ge D\ge(\ell+1)^6$. Keep $A_\nu,Z_l,B_\nu$ at these positions. The table gives the positions of $X_\nu^0,Y_\nu^0$ and the translations to be added to the positions in each copy.
\begin{equation}\label{mx:positions}
 \begin{array}{c|cc}
 & X\text{ family}&Y\text{ family}\\ \hline
 X_\nu^0,\ Y_\nu^0 &d_\nu+3h&H+d_\nu+3h\\
 \text{translation for }F_\nu^L &d_\nu&2H+d_\nu\\
 \text{translation for }F_\nu^R &H+d_\nu&H+d_\nu
 \end{array}
\end{equation}
The candidates are all integers of the form
\begin{equation}\label{mx:candidates}
 k=d_\nu+k_L,\qquad k=H+d_\nu+k_R,
\end{equation}
where $k_L,k_R$ range over the candidates in the respective copies. All positions and candidates lie in $[1,4H]$, and trials within each group occur in their original order.

We verify \eqref{mx:gaps} inductively at level $t$. Let $a\in S_{t-1}$, so $0\le a<h$. For $s=a$, subtracting $s$ from the positions of $Z_l,B_\nu$ leaves them in the gaps between the other groups. The translated $Y$ positions of $F_\nu^R$ lie in $H+d_\nu+[-h,h]$. Only the $X$ positions and candidates of this same copy can be within distance $h$, and then both inequalities reduce to \eqref{mx:gaps} in the copy. The position of $Y_\nu^0$ moves into $H+d_\nu+[2h,3h]$. The translated $Y$ positions of all left copies still follow every $X$ position and candidate. For $s=2H+a$, only a left copy can have a translated $Y$ position within distance $h$ of an $X$ position or candidate, again in that same copy. All other distances are at least $h$. Within either family the separation by $L$ follows from \eqref{mx:positions} and induction.

If $J<I$, take $\nu=\nu(J)$, continue in the left copy, and use the first candidate in \eqref{mx:candidates}. If $I<J$, take $\nu=\nu(I)$, continue in the right copy, and use the second candidate. We call $I=J$ a failure. Put
\[
 V=\kappa q\,\ind_{\{I\le J,\ I<\infty\}},\qquad
 W=\E(V\mid\bx,Z_1,\ldots,Z_T).
\]
Apply \eqref{mx:hilbert} to the list of all $Z_l,B_\nu,Y_\nu^0$ in order of position, holding the current $X$ variables fixed and omitting the copies. Denote this transform by $\HH_{\rm root}$. For all candidates in the respective copies, we shall prove that
\begin{equation}\label{mx:step}
 \begin{aligned}
 \mathcal U_{t,d_\nu+k_L}F
 &=\frac{\kappa q}{2}\mathcal U_{t-1,k_L}F_\nu^L
 +\frac12\ind_{\{\nu\text{ in last block}\}}\HH_Z W,
 &&J<I, \\
 \mathcal U_{t,H+d_\nu+k_R}F
 &=\frac{\kappa q}{2}\mathcal U_{t-1,k_R}F_\nu^R
 +\frac12\HH_{\rm root} V,
 &&I<J.
 \end{aligned}
\end{equation}

First let $s=2H+a$, $a\in S_{t-1}$. At the positions $v$ of $Z_l,B_\nu,Y_\nu^0$ and the $Y$ variables of the right copies we have $v-s<0$. By \eqref{mx:mean} the corresponding conditional expectations are one and their Hilbert transforms vanish. At position $v=2H+d_\mu+v'$ in the left copy of trial $\mu$, the $X$ variables are retained up to $d_\mu+v'-a$. This includes every $A$ and the preceding $X^0$ variables but excludes $X_\mu^0$. For a trial in the first block, only the tests up to that trial enter the first hit conditions. For a later trial the choice of block is already determined. Only the term of \eqref{mx:function} using this copy depends on its current $Y$ variable. If $\mu$ is active at round $m$, the conditional expectation of this term is
\[
 \kappa q\,\ind_{\{\mu\text{ active},\ J=m,\ I\ge m\}}\,
 P^{L,\mu}_{v'-a,v'} F_\mu^L .
\]
Here $P^{L,\mu}$ acts within the left copy. Averaging over $X_\mu^0$ gives $q$, and the right copy has conditional mean one by \eqref{mx:mean}. An inactive trial gives zero. The indicator is independent of the variables of the copy, so it factors out of the Hilbert transform. On $J<I$ only the selected left copy remains, and the cutoff $v\le k+s$ becomes $v'\le k_L+a$. On $I<J$ all left copies give zero.

Now let $s=a$. At the $Z$ positions all first-block $X_l^0$ have been retained, but no $Y$ variable of a copy has been retained. With $B$ denoting the list of all $B_\nu$, \eqref{mx:mean} gives
\begin{align*}
 \E(F\mid\bx,Z,B)
 &=\kappa q\,\tau^{I-1}\ind_{\{I<\infty\}}=\E(V\mid\bx,Z,B),\\
 \E(F\mid\bx,Z)&=\E(V\mid\bx,Z)=W .
\end{align*}
Indeed, given $I=m<\infty$, the active $Y$ tests miss $m-1$ times and then hit with probability $\tau^{m-1}q$. Averaging in $B$ leaves only the first-block $X_l^0,Z_l$ in $W$. The identity therefore holds at each $Z_l$ after averaging over later $Z$ variables, even when some later $X_\nu^0$ are still hidden.

On $J<I$, the cutoff $k+a$ precedes all $Z$ positions if the selected trial is in the first or middle block. For a trial in the last block it follows all $Z$ positions and precedes all $B$ positions. This yields the second term of the first identity in \eqref{mx:step}, since each half of $S_t$ has weight $1/2$.

On $I=m<J$ the cutoff includes all $Z,B$ positions. Subtracting $a$ from any $B$ position leaves it after all $X^0$ positions. Thus the $B$ terms also agree with those of $\HH_{\rm root}V$. At the $Y$ positions of the right copies, $I=m$ is determined by $X^0,Z,B$. Only the right copy at $\nu(m)$ can contribute. Averaging over the unobserved $Y_{\nu(m)}^0$ gives $q$, and the left copy averages to one by \eqref{mx:mean}. Thus at $v=H+d_{\nu(m)}+v'$ the term involving the $Y$ variables of this right copy is
\[
 \kappa q\,\ind_{\{I=m,\ J\ge m\}}\,P^{R,\nu(m)}_{v'-a,v'}F_{\nu(m)}^R.
\]
Here $J\ge m$ only involves the first $m-1$ active $Y$ tests. Since $J>m$ and the cutoff becomes $v'\le k_R+a$, this gives the first term of the second identity in \eqref{mx:step}.

It remains to consider the $Y_\mu^0$ preceding $\nu(m)$. Fix the $X$ variables of the trials and $Z,B$, so that $I=m$ is fixed. At the $l$th active trial, $l<m$, none of the $Y$ variables of the right copy at $\nu(m)$ has appeared. Averaging the remaining variables in \eqref{mx:function} gives
\[
 \kappa q\,\tau^{m-l-1}\ind_{\{\text{the first }l\text{ active }Y\text{ tests miss}\}} .
\]
This is the conditional expectation of $V$ given the same variables. Inactive trials give no increment. When $I=m$, only the first $m-1$ active $Y$ tests enter $V$, so all subsequent $Y^0$ increments of $V$ vanish. These identities hold as functions of the current variable before applying its Hilbert transform. Averaging over $a$ now proves \eqref{mx:step}.

Let $\zeta_*$ be the additive term in \eqref{mx:step} on each of the two success events and zero on $I=J$. Thus
\[
 \zeta_*=\tfrac12\ind_{\{J<I,\ \nu(J)\text{ in last block}\}}\HH_Z W
       +\tfrac12\ind_{\{I<J\}}\HH_{\rm root} V .
\]
By $\kappa q\le3$ and \eqref{mx:hilbert}, $\E\zeta_*^2\lesssim1$. Since $V=\kappa q\ind_{\{I\le J,\ I<\infty\}}$ and $\Prob(I=J<\infty)=\kappa^{-1}$, skew-adjointness gives
\begin{equation}\label{mx:skew}
 \begin{aligned}
 \E[\ind_{\{I<J\}}\HH_{\rm root}V] &
 =-\E[\ind_{\{I=J<\infty\}}\HH_{\rm root}V],\\
 \left|\E[\ind_{\{I<J\}}\HH_{\rm root}V]\right| &
 \le \kappa^{-1/2}\|V\|_2\lesssim\sqrt q .
 \end{aligned}
\end{equation}

To estimate the other term, suppose that the first $X$ hit is at $l\le T$. Then $W=\kappa q\,\tau^{l-1}$. If the first $l$ tests miss, averaging the remaining $Z,B$ variables gives
\[
 w_l=\kappa q\sum_{m=l+1}^M q\tau^{m-l-1}\tau^{m-1}
     =\frac{\kappa q}{2-q}\tau^l(1-\tau^{2(M-l)}).
\]
The increment in the conditional expectation at $Z_l$ is therefore
\[
 \ind_{\{I\ge l\}}\gamma_l(\ind_{[0,q)}(z_l)-q),
 \qquad
 \gamma_l=\kappa q\,\tau^{l-1}-w_l\ge c_0>0\qquad (1\le l\le T).
\]
Indeed, $\tau^{T-1}\gtrsim1$ and $1-\tau/(2-q)=1/(2-q)$. On $\mathcal D$ all the first $T$ tests in the $X$ family miss. Integrating the circle Hilbert kernel $\cot(\pi x)$ gives, on this event,
\[
 \HH_ZW=\sum_{l=1}^T\gamma_l h_q(z_l),\qquad
 h_q(z)=\frac1\pi\log\left|\frac{\sin\pi z}{\sin\pi(z-q)}\right|.
\]
For $2q<z<3q$ and $q$ sufficiently small, $h_q(z)\ge c_1>0$. Its integral over the complement of $[-2q,3q]$ in $\T$ vanishes by the identity $h_q(q-z)=-h_q(z)$. The events in \eqref{mx:event} are disjoint, and given $\bx$ the $z_l$ are still independent and uniform. Hence
\begin{equation}\label{mx:gain}
 \E[\ind_{\mathcal D}\HH_Z W]\ge c_0 c_1 Tq(1-5q)^{T-1}\ge c_2>0 .
\end{equation}
On $\mathcal D$, to have $J<I$ with $\nu(J)$ in the last block all the first $T$ tests in the $Y$ family must also miss. The two families then have $M-T$ independent trials each. Given $\bx,Z$, the conditional probability of this event is constant on $\mathcal D$, with value
\[
 \tau^T\sum_{l=1}^{M-T}q\tau^{2l-1}
 =\tau^T\frac{\tau}{2-q}(1-\tau^{2(M-T)})\ge c_3>0 .
\]
It is zero off $\mathcal D$. Combining this with \eqref{mx:skew} and \eqref{mx:gain}, we obtain, for all sufficiently large $\ell$,
\begin{equation}\label{mx:moments}
 \E \zeta_*\ge c_4>0,\qquad \E \zeta_*^2\le C_4 .
\end{equation}

At each level the local trials select an independent copy. On failure we choose the first left copy to define the subsequent variables. Thus the successive $\zeta_1,\ldots,\zeta_r$ are independent and identically distributed, with \eqref{mx:moments} at every level. The probability of failure at any given level is
\[
 \Prob(I=J)=\kappa^{-1}+\tau^{2M}\lesssim q .
\]
If all levels succeed, iterating \eqref{mx:step} gives a single candidate $k$ for which
\[
 \mathcal U_{\ell-1,k}F=\sum_{l=1}^r g^{l-1} \zeta_l,\qquad
 g=\frac{\kappa q}{2}=\frac{1-q/2}{1-\tau^{2M}} .
\]
The transform of the constant at level $t_0$ vanishes. Since $\tau^{2M}\le e^{-2qM}$ and $rq\to0$, we have $1/2\le g^{l-1}\le2$ for $1\le l\le r$ and large $\ell$. On the original probability space, without conditioning on success, the sum on the right has mean at least $c_4r/2$ and variance at most $4C_4r$. By Chebyshev's inequality and the union bound for failures,
\[
 \Prob\left\{\max_k\mathcal U_{\ell-1,k}F\ge c_4r/4\right\}
 \ge1-C/r-Crq .
\]
This proves \eqref{mx:prob} since $r=\lfloor\ell/4\rfloor$.

We next pass from \eqref{mx:prob} to spherical truncations. For $\Omega_s(\theta)=\sgn(\theta_2)U_s(\theta)$ the integral over $\varepsilon<|y|\le1$ acts on $\mathrm e^{2\pi\ii(\xi x_1+\eta x_2)}$ by the multiplier
\begin{equation}\label{mx:multiplier}
 m_{s,\varepsilon}(\xi,\eta)
 =-\ii\int_{S^{n-1}}\Omega_s(\theta)
 \int_\varepsilon^1\sin(2\pi r(\xi\theta_1+\eta\theta_2))\frac{\dd r}r\dd\sigma(\theta).
\end{equation}
The uniform bound for the sine integral gives $|m_{s,\varepsilon}|\lesssim1$. Let $R=\max(|\xi|,a_s|\eta|)>0$. In the coordinates $\theta=\pm(1,a_sz)/\sqrt{1+a_s^2|z|^2}$ on the caps, $U_s\dd\sigma$ has density bounded by a dimensional constant on $|z|\le1$. Thus for $0<\delta<1$,
\begin{equation}\label{mx:slab}
 \int_{\{|\xi\theta_1+\eta\theta_2|\le\delta R\}} U_s\dd\sigma\lesssim_n\delta .
\end{equation}
Indeed, if $a_s|\eta|\ge R/2$, it suffices to estimate the volume of the slab $|\xi+a_s\eta z_1|\lesssim_n\delta R$ in the unit ball. Otherwise $|\xi+a_s\eta z_1|\ge R/2$.

Replacing the radial interval in \eqref{mx:multiplier} by $(0,\infty)$ gives
\[
 m_s=-\frac{\pi\ii}2\int\Omega_s(\theta)\sgn(\xi\theta_1+\eta\theta_2)\dd\sigma(\theta).
\]
When $|\xi|<a_s|\eta|$, the sign in this formula agrees with $\sgn(\eta\theta_2)$ except possibly on $|z_1|\le|\xi|/(a_s|\eta|)$. Hence
\begin{equation}\label{mx:near}
 \left|m_s+\frac{\pi\ii}2\sgn\eta\right|\lesssim_n |\xi|/(a_s|\eta|).
\end{equation}
Integration by parts bounds the sine integral from $b_0$ to infinity by $C\min(1,(b_0|\xi\theta_1+\eta\theta_2|)^{-1})$. For $b_0 R\ge1$, splitting at $\delta=(b_0R)^{-1/2}$ in \eqref{mx:slab} bounds its angular average in absolute value by $C_n(b_0R)^{-1/2}$. The integral from $0$ to $\varepsilon$ is bounded by $C\varepsilon R$. We conclude that
\begin{equation}\label{mx:annulus}
 \begin{aligned}
 |m_{s,\varepsilon}-m_s|&\lesssim_n \varepsilon R+R^{-1/2} &&(R\ge1),\\
 |m_{s,\varepsilon}|&\lesssim_n(\varepsilon R)^{-1/2} &&(\varepsilon R\ge1).
 \end{aligned}
\end{equation}
If $a_s|\eta|\le|\xi|/2$ and $\xi\ne0$, pair $\theta_2$ with $-\theta_2$. The derivative of $\int_\varepsilon^1\sin(2\pi rb)\dd r/r$ in $b$ is $(\sin(2\pi b)-\sin(2\pi\varepsilon b))/b$. Since $|\eta\theta_2|\le a_s|\eta\theta_1|$, the mean value theorem gives
\begin{equation}\label{mx:away}
 |m_{s,\varepsilon}|\lesssim a_s|\eta|/|\xi| .
\end{equation}

For the function $F$ in \eqref{mx:prob}, use the independent variables in the two families as initial phases, denoted collectively by $\omega$. Put $P=2H_\ell$ and let
\[
 f_\omega(x)=F\left(
 (X_u+2^{3u}x_1)_u,\ (Y_v+2^{3(P+v)}x_2)_v\right),\qquad
 \varepsilon_k=2^{-3k}.
\]
Write $\omega_x$ for the translated phases inside the parentheses. For each fixed $x$, $\omega_x$ has product Haar distribution. For an angular kernel $\Lambda\in L^1(\Sn)$ put
\[
 R_{\Lambda,k}f(x)=\int_{\varepsilon_k<|y|\le1}
 \frac{\Lambda(y/|y|)}{|y|^n}f(x-y)\dd y .
\]
For the shifts $s=P+s'$ with $s'\in S_{\ell-1}$ we claim that
\begin{equation}\label{mx:main}
 \left\|R_{\Omega_s,k}f_\omega(x)-
 \frac\pi2(\LL_{s',k}F)(\omega_x)\right\|_{L^2(\dd\Prob(\omega))}
 \le C_n2^{-cL}.
\end{equation}
For $s\le h_{\ell-1}$ or $s>10h_\ell$ we claim that
\begin{equation}\label{mx:off}
 \left\|R_{\Omega_s,k}f_\omega(x)\right\|_{L^2(\dd\Prob(\omega))}
 \le C_n2^{-cL}.
\end{equation}
The bounds are uniform in $x,k,s$.

First restrict every phase frequency to absolute value at most $Q=\lfloor 2^{L/10}\rfloor$. The two frequency vectors $(p_u),(m_v)$ give spatial frequencies
\[
 \xi=\sum_u p_u2^{3u},\qquad
 \eta=\sum_v m_v2^{3(P+v)} .
\]
All the multipliers vanish on the constant term. By \eqref{mx:mean}, every other character with a nonzero coefficient has a nonzero frequency in each family. Write $u,v$ for the last such positions. Since successive positions in either family are separated by at least $L$,
\[
 \tfrac12 2^{3u}\le|\xi|\le2Q2^{3u},\qquad
 \tfrac12 2^{3(P+v)}\le|\eta|\le2Q2^{3(P+v)},\qquad
 \sgn\eta=\sgn m_v .
\]
For example, the sum over earlier positions in the first family has modulus at most $Q2^{3u}\sum_{l\ge1}2^{-3Ll}$. All variable positions are at least $10L$, so $R\ge 2^{3L}$.

For $s=P+s'$, \eqref{mx:gaps} leaves three cases.
\begin{enumerate}
\item If $v-s'>k$, then $\varepsilon_k a_s|\eta|\gtrsim_n 2^{3L}$. By \eqref{mx:annulus} the multiplier is $O_n(2^{-cL})$.
\item If $v-s'<k$ and $u<v-s'$, then
\[
 \frac{|\xi|}{a_s|\eta|}+\varepsilon_k a_s|\eta|\lesssim_n Q2^{-3L}.
\]
By \eqref{mx:near} and \eqref{mx:annulus} the multiplier is $-(\pi\ii/2)\sgn m_v+O_n(2^{-cL})$.
\item If $v-s'<k$ and $u>v-s'$, we have $a_s|\eta|/|\xi|\lesssim_n Q2^{-3L}$ and apply \eqref{mx:away}.
\end{enumerate}
Thus the multiplier differs from the one in \eqref{mx:main} by $O_n(2^{-cL})$ on each of these characters. If $s\le h_{\ell-1}$, then $P+v-s-k\ge2H_\ell-2h_{\ell-1}$, and the first estimate applies. If $s>10h_\ell$, then $P+v-s-u\le-8h_\ell$, and \eqref{mx:away} applies.

By \eqref{mx:mean} the only nonzero value of $F$ is $B=\kappa^{2^r-1}$, so $\|F\|_2^2=B$ and $\log B=O(2^r\log\ell)$. Fix all but one circle variable. Each variable occurs in just one sum modulo one, and the tests and the choice in \eqref{mx:event} use a bounded number of interval endpoints for that sum. All local decisions at other nodes are unchanged. Thus even if the selected path changes, $F$ as a function of this variable has only a bounded number of jumps. Its Fourier coefficient of order $m\ne0$ is bounded by $CB/|m|$. There are at most $2h_{\ell-1}$ variables. Parseval's identity and summation over the variables give
\begin{equation}\label{mx:tail}
 \sum_{\max(\|p\|_\infty,\|m\|_\infty)>Q}|\widehat F(p,m)|^2
 \lesssim h_{\ell-1} B^2/Q \le 2^{-cL}.
\end{equation}
The last bound follows from \eqref{mx:parameters} and $2^r\log\ell+\log h_\ell=o(L)$. For fixed $x$ the annular integral acts on each phase character by \eqref{mx:multiplier} times a translation factor of modulus one. Since the annular kernel is integrable, this holds first for polynomials and then by passage to the limit in $L^2(\dd\Prob)$. The uniform bound for \eqref{mx:multiplier} and the $L^2$ bound in \eqref{mx:model} control the tail by the square root of \eqref{mx:tail}. The error at the remaining frequencies is at most $C_n2^{-cL}\sqrt B$. Decreasing $c$ proves \eqref{mx:main} and \eqref{mx:off}.

By \eqref{eq:sunkernel}, the shifts in $P+S_{\ell-1}$ from group $j$ have total weight $j^4/(2A_0\ell)$. By \eqref{mx:main} their contribution to $R_{\Omega,k}f_\omega(x)$ is
\begin{equation}\label{mx:contribution}
 \frac{\pi j^4}{4 A_0\ell}\,
 (\mathcal U_{\ell-1,k}F)(\omega_x)
\end{equation}
up to an error of $L^2(\dd\Prob)$ norm at most $C_n2^{-cL}$. The other half of group $j$ and all earlier groups have shifts at most $h_{\ell-1}$, since the parameters in \eqref{eq:sunshift} are nondecreasing in $j$. These shifts and those exceeding $10h_\ell$ in the later groups satisfy \eqref{mx:off}. The sum of the weights is at most one. Writing $R_k$ for the sum of these contributions and the error in \eqref{mx:contribution}, we obtain
\[
 \left\|\max_k|R_k|\right\|_{L^2(\dd\Prob)}
 \le \left(\sum_k\|R_k\|_{L^2(\dd\Prob)}^2\right)^{1/2}
 \lesssim_n h_{\ell-1}^{1/2}2^{-cL}=o(1),
\]
since the candidates are integers in $[1,h_{\ell-1}]$.

It remains to consider the shifts $s\le10h_\ell$ from groups $m>j$. The shifts in each group are distinct, so their total angular $L^1$ mass is at most
\[
 \delta_j=\frac{10h_\ell+1}{A_0}\sum_{m>j}\frac{m^4}{\ell(m)}2^{-\ell(m)}
 \le (10h_\ell+1)2^{-\ell(j+1)}.
\]
Taking absolute values, enlarge the annulus to $2^{-3h_{\ell-1}}<|y|\le1$. Since $\E f_\omega(x-y)=1$ for fixed $x,y$, the expected maximum of the absolute contribution of these terms is at most
\[
 3(\log 2)h_{\ell-1}\delta_j=o(1).
\]
Here we used $\log h_\ell=O(\ell\log(\ell+1))$ and $\ell(j+1)/(\ell\log(\ell+1))=2^{2j+1}/\log(\ell+1)\to\infty$. All series can be integrated term by term on these annuli, since the inner radius is positive, the angular kernels are absolutely summable in $L^1$, and the input is bounded.

Combining \eqref{mx:prob}, \eqref{mx:contribution} and the error bounds, we obtain for each $x\in[0,1]^n$ and all sufficiently large $j$,
\begin{equation}\label{mx:large}
 \Prob\left\{\max_k |R_{\Omega,k} f_\omega(x)|\ge c j^4\right\}\ge 2/3 .
\end{equation}
Put $D_0=[-1,2]^n$. By Fubini's theorem, the expected measure of the set of $x\in[0,1]^n$ in \eqref{mx:large} is at least $2/3$, while $\E\int_{D_0}f_\omega=3^n$. Markov's inequality gives $\Prob\{\int_{D_0}f_\omega>6\cdot3^n\}\le1/6$. Discarding these phases loses at most $1/6$ in the expected measure. We can therefore fix $\omega$ with $\int_{D_0}f_\omega\le6\cdot3^n$ for which the lower bound in \eqref{mx:large} holds on a set of measure at least $1/3$.

Let $E_j=\{x\in D_0:f_\omega(x)=B\}$. By \eqref{mx:mean}, $f_\omega\ind_{D_0}=B\ind_{E_j}$. For $x\in[0,1]^n$ the integrals over $|y|\le1$ only use values in $D_0$. Hence
\[
 \begin{aligned}
 0<B|E_j|&\le6\cdot3^n,\\
 \max_k |R_{\Omega,k}f_\omega(x)|
 &=B\max_k |T_\Omega^{\varepsilon_k}\ind_{E_j}(x)-T_\Omega^1\ind_{E_j}(x)|\\
 &\le 2B\sup_{m\in\Z,\ m\ge0}|T_\Omega^{\,2^{-3m}}\ind_{E_j}(x)|.
 \end{aligned}
\]
The last step uses $\varepsilon_k=2^{-3k}$ and $1=2^0$. For the phase chosen above, the maximum on the left is at least $c j^4$ on a set of measure at least $1/3$. In particular $|E_j|>0$, and hence
\[
 \frac{\|T_\Omega^*\ind_{E_j}\|_{1,\infty}}{|E_j|}
 \ge \frac{1}{|E_j|}
 \left\|\sup_{m\in\Z,\ m\ge0}|T_\Omega^{\,2^{-3m}}\ind_{E_j}|\right\|_{1,\infty}
 \gtrsim \frac{j^4}{B|E_j|}\gtrsim_n j^4\longrightarrow\infty .
\]
For the single group $\sgn(\theta_2)G_j$, the coefficient in \eqref{mx:contribution} becomes $\pi/4$. Thus the restricted weak type constant for its maximal truncation is at least $c_n\ell(j)$, while the principal value estimate above gives a weak type constant at most $C_n\sqrt{\ell(j)}$. This completes the proof of Theorem~\ref{thm:separation}.

\section{Proof of Theorem~\ref{thm:hardy-input}}\label{sec:planar-hardy}

We use the atomic norm \cite{Latter} on the real Hardy space $H^1(\R^2)$ \cite{FS72}. An atom $a$ on a square $Q\subset\R^2$ satisfies
\[
 \supp a\subset Q,\qquad \int_Q a=0,\qquad \|a\|_\infty\le |Q|^{-1}.
\]
Choose an atomic decomposition $f=\sum_i c_i a_i$ with $\sum_i|c_i|\le2A$, where $A=\|f\|_{H^1(\R^2)}$. We first work with finite partial sums, still denoted by $f$, keeping $A$ fixed.

First suppose that $\Omega$ is odd, bounded and normalized by $\|\Omega\|_1=1$. Set
\[
 K=100+\|\Omega\|_\infty,\quad J=1000+\lceil1000\log_2 K\rceil,\quad
 L=1+\log J,\quad b=2^{-J},\quad \epsilon=b^{100}.
\]
For each $\lambda>0$ we shall find a measurable set $E$ and a nonnegative function $Z$ such that
\begin{equation}\label{hp:trimb}
 |E|\lesssim A/\lambda,\qquad
 T_\Omega^*f\le\lambda+Z\quad\text{on }E^c,\qquad
 \|Z\|_1\lesssim LA .
\end{equation}
We will use the $L^1$ bound for $Z$ when summing the angular pieces. To prove \eqref{hp:trimb} it suffices to dominate the output on $E^c$ by $X+Y$, where $X,Y\ge0$ and
\begin{equation}\label{hp:xyb}
 \|X\|_1\lesssim LA,\qquad \|Y\|_2^2\lesssim L\lambda A .
\end{equation}
Indeed, take $Z=X+Y\ind_{\{Y>\lambda\}}$. For a nonnegative output $G$, \eqref{hp:trimb} is equivalent up to absolute constants to
\[
 \int_{\R^2}\min\{(G-\lambda)_+,\,L\lambda\}\lesssim LA .
\]
For the converse take $E=\{G>(1+L)\lambda\}$ and $Z=\ind_{E^c}(G-\lambda)_+$. By Fatou's lemma we may first restrict the frequency bands, consecutive dyadic scales and test radii to finite sets.

Divide a half-open semicircle into finitely many arcs of length at most $1/8$. For each arc take the two horizontal axes making angles $\pm\pi/8$ with its midpoint direction. In either frame the directions on the arc have the form
\[
 \theta=e_v/|e_v|,\qquad e_v=(1,v),\qquad v\in V\subset[-1,1].
\]
The two cones $|\eta|>|(\xi,\eta)|/4$ in the respective frequency coordinates cover $\R^2\setminus\{0\}$. Choose a smooth homogeneous partition of unity subordinate to them and denote one of its terms by $\rho_0$. Rotation changes the atomic norm by at most a factor of two, since a rotated square fits in an axis-parallel square of twice its area. Pairing antipodal arcs by oddness, we obtain their contribution to $T_\Omega^t f(z)$ at the common radius $t>0$,
\[
 \int_V\int_{|s|\sqrt{1+v^2}>t}f(z-se_v)\frac{\dd s}{s}\dd\mu(v),\qquad
 \dd\mu(v)=\frac{\Omega(e_v/|e_v|)}{1+v^2}\ind_V(v)\dd v .
\]
On $[-1,1]$ introduce the probability measure
\[
 \dd\nu(v)=\dd|\mu|(v)+\tfrac12(1-\|\mu\|_{\mathrm{TV}})\dd v,\qquad
 \dd|\mu|\le\dd\nu\le K\dd v .
\]
We extend it by zero outside this interval.

Choose a smooth radial cutoff $\phi$ supported in $1/2\le|\cdot|\le2$ with $\sum_j\phi(r_j\,\cdot)=1$ off zero, $r_j=2^{-j}$. Put $\wh{\Delta_jf}=\phi(r_j\,\cdot)\wh f$. Take a nonnegative $\Psi\in C_c^\infty((-1,1))$ of integral one supported so close to zero that $\psi=\Psi^{(90)}$ satisfies
\[
 \int y^a\psi(y)\dd y=0\quad (0\le a<90,\ a\in\Z),\qquad
 \wh\psi(t)\ne0\quad(1/8\le|t|\le2).
\]
For finitely many bands put
\[
 w=\sum_j\psi_{r_j}*_y g_j,\qquad
 \wh g_j(\xi,\eta)=\frac{\rho_0(\xi,\eta)\wh{\Delta_j f}(\xi,\eta)}{\wh\psi(r_j\eta)} ,
\]
with the quotient set to zero off the support of its numerator. As the bands exhaust $\Z$, $w$ converges in $L^2$ to the corresponding cone component of $f$. Put $g_j=0$ on omitted bands and define
\[
 H_j(x,y)=\sup_{s,t\in\R}\frac{|g_j(x-s,y-t)|}{(1+|s|/r_j)^2(1+|t|/r_j)^2},\qquad
 F_j=\Big(\sum_{l\le j}H_l^2\Big)^{1/2},\qquad F=\sup_j F_j .
\]
Since $r_l\ge r_j$ for $l\le j$, \eqref{hp:vert} holds in both coordinates. We claim that uniformly in the chosen bands,
\begin{equation}\label{hp:bandsA}
 \|w\|_1+\|F\|_1\lesssim A,\qquad
 \sum_j\frac{|g_j|^2}{F_j}\le 2F,\qquad
 \sum_j|g_j|^2\le F^2 .
\end{equation}
The last two estimates follow by summing
\[
 |g_j|\le H_j,\qquad H_j^2/F_j\le2(F_j-F_{j-1})\qquad(0/0=0).
\]
By subadditivity it suffices to prove the first bound for a single atom on a square $Q$ of center $z_Q$ and side $\ell_Q$. Put
\[
 \Pi_r(z)=r^{-2}\prod_{i=1}^2(1+|z_i|/r)^{-2}.
\]
Reproducing $g_j$ by a smooth multiplier equal to one on its annulus gives $H_j\lesssim\Pi_{r_j}*|g_j|$. Young's inequality and Plancherel's theorem yield
\[
 \|F\|_2^2+\|w\|_2^2\lesssim\sum_j\|g_j\|_2^2\lesssim|Q|^{-1},
 \qquad \int_{4Q}(F+|w|)\lesssim1 .
\]
The kernels defining $g_j$ are dilates of a fixed Schwartz function. When $r_j>\ell_Q$, subtract its value at the center of the atom. This gives
\[
 H_j(z)\lesssim
 \begin{cases}
 (\Pi_{r_j}*|a|)(z),&r_j\le\ell_Q,\\
 (\ell_Q/r_j)\Pi_{r_j}(z-z_Q),&r_j>\ell_Q .
 \end{cases}
\]
Since $|\psi_{r_j}*_y g_j|\lesssim H_j$, we obtain
\begin{equation}\label{hp:atomtail}
 \int_{(4Q)^c}(F+|w|)\lesssim\sum_j\int_{(4Q)^c}H_j
 \lesssim\sum_j\min(r_j/\ell_Q,\,\ell_Q/r_j)\lesssim1 ,
\end{equation}
proving \eqref{hp:bandsA}.

Apply Lemma~\ref{hp:lem-tubes} with $\nu$ and $\{F_j\}$ to obtain the common exceptional set $\cE=E_0(2^{-45}\lambda)$, $|\cE|\lesssim A/\lambda$. Write
\[
 k*_v g(z)=\int_\R k(s)g(z-se_v)\dd s,\qquad
 \tau_v=\xi+v\eta,\qquad
 m_v(t)=\nu([v-1000t,v+1000t]).
\]
The measure-preserving shear $(x,y)\mapsto(x,y-vx)$ turns $*_v$ into $*_x$ and preserves $*_y$. Write $\cE_v$ for the image of $\cE$. In the sheared coordinates fix $v,j$ and the intercept $y$. At height $s>0$ let $\mathcal I_s$ consist of the maximal dyadic intervals satisfying
\begin{equation}\label{hp:sel}
 m_v(r_j/|I|)\langle F_j\rangle_I>s
\end{equation}
Let $\ell_s=\ell_s(v,j,x,y)$ be the length of the selected interval containing $x$, zero if there is none. The selection is measurable by countability. The parent test and differentiation give
\begin{equation}\label{hp:parentA}
 m_v\big(r_j/(2|I|)\big)\langle F_j\rangle_I\le 2s\quad(I\in\mathcal I_s),\qquad
 F_j\le s\quad\text{on }\{\ell_s=0\}.
\end{equation}
By Lemma~\ref{hp:lem-tubes}(i), $5I\times[y-r_j,y+r_j]\subset\cE_v$ for every $I\in\mathcal I_\lambda$.

Take a Schwartz function $\varphi$ of integral one with $\supp\wh\varphi\subset[-1/2,1/2]$. For an interval $I$ of center $c_I$ and length $a$ put $\varphi_I(x)=a^{-1}\varphi((x-c_I)/a)$. In the sheared coordinates let $\mathcal A_sg_j$ replace $g_j$ by its average on each $I\in\mathcal I_s$. Define
\[
 g_{v,j}^{\,s}(x,y)=g_j(x,y)\ind_{\{\ell_s=0\}}(x,y)+\sum_{I\in\mathcal I_s}\varphi_I(x)\int_I g_j(t,y)\dd t .
\]
We take two-dimensional Fourier transforms of these functions in the original coordinates. For $s,R,U>0$ and $t_j=r_j|\eta|$, we claim
\begin{align}
 \int_{[-1,1]}\sum_j\int_{\R^2}m_v(r_j|\tau_v|)\big|\wh g_{v,j}^{\,s}(\xi,\eta)\big|^2\dd\xi\dd\eta\dd\nu(v)
 &\lesssim sA ,\label{hp:hen}\\
 \int_{\{U\le R|\tau_v|<2U\}}\frac{|\wh\psi(r_j\eta)|^2}{m_v(r_j|\tau_v|)}\dd\nu(v)
 &\lesssim\min(t_j,t_j^{-1})\qquad(\text{zero if }\eta=0).\label{hp:alignA}
\end{align}
For disjoint intervals $I$ and functions $|b_I(x)|\le|I|^{-1}(1+|x-c_I|/|I|)^{-3}$, the bound $|\langle b_I,u\rangle|\lesssim\inf_I\cM_x u$ and duality give
\begin{equation}\label{hp:gramA}
 \left\|\sum_I\lambda_I b_I\right\|_{L^2(\R)}^2\lesssim\sum_I\frac{|\lambda_I|^2}{|I|} .
\end{equation}
In \eqref{hp:hen} change frequency variables to $(\zeta,\eta)=(\xi+v\eta,\eta)$. Write
\[
 m_v(r_j|\zeta|)=\int\ind_{\{|v-v'|\le1000r_j|\zeta|\}}\dd\nu(v').
\]
At fixed $v'$ the cutoff removes every smoothed term for which
\[
 |v-v'|>1000r_j/(2|I|),\qquad
 \supp\wh\varphi_I\subset[-(2|I|)^{-1},(2|I|)^{-1}] .
\]
Drop the cutoff in the squared norm of the remaining sum. Apply Plancherel in the intercept and \eqref{hp:gramA} on each line. Integrating in $v'$ bounds the frequency integral for fixed $v,j$ by
\begin{align*}
 &C\int_{\{\ell_s=0\}}|g_j|^2+
 C\int_\R\sum_{I\in\mathcal I_s}m_v\big(r_j/(2|I|)\big)
        \frac{|\int_I g_j|^2}{|I|}\dd y\\
 &\qquad\lesssim s\int_{\R^2}\frac{|g_j|^2}{F_j} .
\end{align*}
Here we used \eqref{hp:parentA} and $|\int_Ig_j|^2\le\int_I F_j\int_I |g_j|^2/F_j$. The bound for a subfamily of smoothed terms uses only its intervals on the right. Summing in $j$ and applying \eqref{hp:bandsA} proves \eqref{hp:hen}.

For \eqref{hp:alignA}, cover the indicated slopes by $O(1+t_j^{-1})$ intervals of length at most $r_jU/R$. On each interval the denominator dominates its $\nu$-mass. Thus the left side is at most
\[
 C(1+t_j^{-1})|\wh\psi(r_j\eta)|^2\lesssim\min(t_j,t_j^{-1}).
\]
Split $\varphi$ by smooth dyadic cutoffs. From each outer piece subtract its integral times a fixed smooth bump of mass one in $(-1,1)$ and add the sum of these corrections to the central piece. Then $\varphi=\sum_{k\ge0}\varphi_k$ with
\[
 \supp\varphi_k\subset[-2^{k+1},2^{k+1}],\qquad
 \int_\R\varphi_k=\ind_{\{k=0\}},\qquad
 \|\varphi_k\|_\infty\lesssim 2^{-120k}.
\]
Write $\varphi_{k,I}$ for the corresponding translate and dilate. Interval sums can first be taken over finite subfamilies. Disjointness and \eqref{hp:gramA} give $L^2$ convergence at each band, so Fatou's lemma applies along a subsequence.

We first treat smooth dyadic truncations common to all directions. Choose an even $\vartheta\in C_c^\infty((-1,1))$ equal to one on $[-1/2,1/2]$ with $\int\vartheta=0$. Set
\[
 k(s)=\frac{\vartheta(s)-\vartheta(2s)}s,\qquad k_R(s)=R^{-1}k(s/R).
\]
Then $\supp k\subset\{1/4\le|s|\le1\}$ and for dyadic $R,T$ we have
\begin{equation}\label{hp:kk}
 A_R g=\int_V k_R*_v g\dd\mu(v),\qquad
 \sum_{R\ge T}k_R(s)=\frac{1-\vartheta(2s/T)}{s} .
\end{equation}
Oddness and $\int sk(s)\dd s=0$ give a third-order zero at the origin. Integration by parts yields
\[
 |\wh k(u)|\lesssim\min(|u|^3,|u|^{-5}),\qquad
 \sup_\tau\sum_{R\in2^\Z}|\wh k(R\tau)|\lesssim1 .
\]
Restrict $R$ to a finite consecutive set of dyadic scales. We prove \eqref{hp:xyb} for $\sup_{T\in2^\Z}|\sum_{R\ge T} A_Rw|$ in three ranges.

For $R=2^{-l}<r_j$ put
\[
 u_{j,l}=A_{2^{-l}}(\psi_{r_j}*_y g_j),\qquad u_j=\sum_{l>j}u_{j,l},
\]
setting omitted terms to zero. The reproducing formula bounds the local gradient by $CF_j/r_j$. Thus, at $T=2^{-m}$, cancellation of $k$ gives
\[
 \left|\sum_{j\le m}u_j-\sum_{j<l\le m}u_{j,l}\right|
 \lesssim\sum_{j\le m}\sum_{l>m}2^{j-l}F_j\lesssim F .
\]
On the unit annulus the rescaled multiplier of $u_{j,l}$ acting on $\Delta_j f$ has derivatives of each fixed order bounded by $C2^{j-l}$. Thus the kernels for $u_j$ have uniform Schwartz bounds after rescaling. For one atom, \eqref{hp:annular-max} and \eqref{hp:atomtail} give
\begin{align*}
 \int\sup_m\Big|\sum_{j\le m}u_j\Big|
 &\lesssim |Q|^{1/2}\Big(\sum_j\|u_j\|_2^2\Big)^{1/2}
       +\sum_j\int_{(4Q)^c}|u_j|\\
 &\lesssim |Q|^{1/2}\|a\|_2+\sum_j\min(r_j/\ell_Q,\ell_Q/r_j)\lesssim1 .
\end{align*}
The short scales therefore contribute $O(A)$ in $L^1$.

For $r_j\le R\le\epsilon^{-1}r_j$ replace $g_j$ by $g_{v,j}^{\,\alpha}$ at height $\alpha=\lambda J^{-4}$. Fix $l,m$ and restrict to
\[
 R=2^l r_j,\qquad 0\le l\le100J,\qquad
 2^m\le r_j|\eta|<2^{m+1},\quad m\in\Z .
\]
Let $V_R$ denote the resulting output and $V_{R,U}$ its part integrated over $U\le R|\tau_v|<2U$, $U\in2^\Z$. By Cauchy--Schwarz in $v$ and \eqref{hp:alignA},
\begin{equation}\label{hp:freqbound}
 |\wh V_{R,U}(\xi,\eta)|^2\lesssim 2^{-|m|}\min(U^2,U^{-2})
 \int_{\{U\le R|\tau_v|<2U\}}m_v(r_j|\tau_v|)\big|\wh g_{v,j}^{\,\alpha}(\xi,\eta)\big|^2\dd\nu(v).
\end{equation}
At fixed $l$ each $R$ determines $j$. By \eqref{hp:hen} and the triangle inequality,
\[
 \Big(\sum_R\|V_R\|_2^2\Big)^{1/2}
 \lesssim 2^{-|m|/2}(\alpha A)^{1/2}\sum_U\min(U,U^{-1})
 \lesssim2^{-|m|/2}(\alpha A)^{1/2}.
\]
The vertical annuli satisfy $R|\eta|\asymp2^{l+m}$. Hence \eqref{hp:annular-max} gives
\[
 \sum_{l=0}^{100J}\sum_{m\in\Z}
 \Big\|\sup_T\Big|\sum_{R\ge T}V_R\Big|\Big\|_2
 \lesssim J(\alpha A)^{1/2}\lesssim(\lambda A)^{1/2}.
\]

We estimate the error in $L^1(\cE^c)$ for each $v$. Starting at $\alpha$, double the height until reaching $\lambda$, shortening the last step if necessary. There are at most $N_\alpha=1+\lceil\log_2(\lambda/\alpha)\rceil$ heights. In sheared coordinates, summing over consecutive pairs $s<s'$,
\begin{equation}\label{hp:splitH}
 g_j-g_{v,j}^{\,\alpha}=(g_j-\mathcal A_\lambda g_j)
 +\sum_{s<s'}(\mathcal A_{s'}g_j-\mathcal A_s g_j)
 +(\mathcal A_\alpha g_j-g_{v,j}^{\,\alpha}).
\end{equation}
At each starting height group the selected intervals by $a=|I|$ and $q\in\Z$, where
\[
 2^q\lambda\le\langle F_j\rangle_I<2^{q+1}\lambda,\qquad
 m_v(r_j/a)>2^{-q-N_\alpha-1}.
\]
Use $\lambda$ and $\alpha$ for the first and last terms, respectively. By \eqref{hp:bandsA},
\[
 \mathcal J_q=\sum_s\sum_j\int_\R
 \sum_{\substack{I\in\mathcal I_s\\2^q\lambda\le\langle F_j\rangle_I<2^{q+1}\lambda}}
 \int_I\frac{|g_j|^2}{F_j}\dd x\dd y,\qquad
 \sum_q\mathcal J_q\lesssim N_\alpha A .
\]
At a single height the bound is $CA$. The three types of mean-zero terms on $I$ in \eqref{hp:splitH} are
\[
 \ind_I(g_j-\langle g_j\rangle_I),\qquad
 \ind_I(\mathcal A_{s'}g_j-\langle g_j\rangle_I),\qquad
 \big(\ind_{\{k=0\}}a^{-1}\ind_I-\varphi_{k,I}\big)\int_I g_j .
\]
Take $k=0$ in the first two types and sum over $k\ge0$ in the third. A nonzero middle term requires
\[
 s<m_v(r_j/a)\langle F_j\rangle_I\le s',\qquad
 I'\in\mathcal I_{s'},\ I'\subsetneq I
 \ \Longrightarrow\
 \langle F_j\rangle_{I'}\le\frac{2s'}{m_v(r_j/a)}\le4\langle F_j\rangle_I .
\]
Apply weighted Cauchy--Schwarz on $I'$ and use $F_j\le s'$ on the remainder. Then
\[
 \int_I|\mathcal A_{s'}g_j-\langle g_j\rangle_I|^2
 \lesssim2^q\lambda\int_I|g_j|^2/F_j .
\]
Fix $v,q,k$ and treat each type separately. Denote a block by $b_{j,I}$ and set
\[
 b_{j,a}=\sum_{|I|=a}b_{j,I},\qquad
 H_{j,a}(x,y)=\frac1a\int_{-\infty}^x b_{j,a}(t,y)\dd t .
\]
Each earlier middle difference is constant on every later selected interval inside its support. Thus the middle terms are orthogonal across heights. For the last type apply \eqref{hp:gramA} to $2^{49k}(\ind_{\{k=0\}}a^{-1}\ind_I-\varphi_{k,I})$. For both types,
\[
 \sum_j\Big\|\sum_a b_{j,a}\Big\|_2^2\lesssim2^{-98k}\lambda 2^q\mathcal J_q .
\]
For all three types cancellation and support give
\[
 \frac1a\left|\int_{-\infty}^x b_{j,I}(t,y)\dd t\right|
 \lesssim\frac{2^{-110k}}{a}\ind_{2^{k+3}I}(x)\int_I|g_j(t,y)|\dd t .
\]
Each $I$ contributes at most once to a given type. At fixed $a$ the dilates overlap $O(2^k)$ times. Consequently
\begin{align*}
 \int_\R|H_{j,a}(x,y)|^2\dd x
 &\lesssim 2^k\sum_{|I|=a}\frac{2^{-220k}}{a^2}\,2^ka
                  \Big(\int_I |g_j|\Big)^2\\
 &\lesssim 2^{-218k}2^q\lambda\sum_{|I|=a}\int_I |g_j|^2/F_j .
\end{align*}
Integrating and summing gives
\begin{equation}\label{hp:primA}
 \sum_{j,a}\|H_{j,a}\|_2^2\lesssim 2^{-98k}\lambda 2^q\mathcal J_q .
\end{equation}

Fix $R=2^{k+l}a$ with $l\ge1$. In the sheared Fourier variables use $b_{j,a}=a\partial_xH_{j,a}$ and $\sum_j|\wh\psi(r_j\eta)|^2\lesssim1$. The modulus of the transform at scale $R$ is bounded by
\[
 C2^{-k-l}|R\xi\,\wh k(R\xi)|\Big(\sum_{j,a'}|\wh H_{j,a'}(\xi,\eta)|^2\Big)^{1/2}.
\]
Since $|u\wh k(u)|\lesssim\min(|u|,|u|^{-1})$, \eqref{hp:prefixA} and \eqref{hp:primA} bound the $L^2$ norm of the maximal partial sum by
\[
 C2^{-l-49k}(\lambda 2^q\mathcal J_q)^{1/2}.
\]
Group all $R\le2^k a$ under $l=0$. For the last two types first sum over all $a$. With the scale restriction on $j$ the Fourier bound is still
\[
 C|\wh k(R\xi)|\left(\sum_j\Big|\sum_a\wh b_{j,a}(\xi,\eta)\Big|^2\right)^{1/2}.
\]
Apply \eqref{hp:prefixA} and subtract the groups $l\ge1$. This gives the same bound with $l=0$. For the first type $R\le a$ implies that the output is supported in $\cE_v$ by Lemma~\ref{hp:lem-tubes}(i).

At output intercept $y$ a contributing interval at $y'$ has $|y-y'|\le r_j$. Take a shifted grid interval $D$ of length comparable to $2^{k+l}a$ containing $I$ and its translated support. By \eqref{hp:vert},
\[
 \langle F_j(\cdot,y)\rangle_D\gtrsim2^{q-k-l}\lambda,\qquad
 m_v(2^{N_\alpha+k+l+C} r_j/|D|)\ge 2^{-q-N_\alpha-1} .
\]
Thus \eqref{hp:ctA} applies with $d=k+l+C$, $e=N_\alpha+k+l+C$. Summing gives an $L^1(\cE_v^c)$ bound uniform in $v$ of
\[
 CA\sum_{k,l\ge0}2^{-48k-l/2}\sqrt{N_\alpha(N_\alpha+k+l)}
 \lesssim N_\alpha A\lesssim LA ,
\]
which after integration against $|\mu|$ gives the $L^1$ part of \eqref{hp:xyb}.

It remains to treat $r_j<\epsilon R$. Return to the original coordinates and put
\[
 O=\{\cM_{\R^2}F>\lambda\},\qquad D(x)=\operatorname{dist}(x,O^c),
 \qquad |O|\lesssim A/\lambda .
\]
By \eqref{hp:ksize} sources with $D(x)>4R$ give no contribution on $O^c$. For $D(x)\le r_j$ compare $F_j(x)$ with its average on a ball of radius $3r_j$ meeting $O^c$. By \eqref{hp:vert} in both coordinates and \eqref{hp:bandsA},
\begin{gather*}
 g_j^0=g_j\ind_{\{D\le r_j\}},\qquad F_j\lesssim\lambda\quad(D\le r_j),\\
 \sum_j\|g_j^0\|_2^2\lesssim\lambda\sum_j\int |g_j|^2/F_j\lesssim\lambda A .
\end{gather*}
For $R=2^lr_j$, $l>100J$, the density bound gives
\begin{align*}
 |\wh A_R(\xi,\eta)|&\lesssim K\min(1,(R|\eta|)^{-1}),\\
 |\wh A_R(\xi,\eta)\wh\psi(r_j\eta)|&\lesssim K2^{-l/2}
 \min((r_j|\eta|)^{1/2},(r_j|\eta|)^{-1/2}).
\end{align*}
On each vertical band $r_j|\eta|\asymp2^u$ use \eqref{hp:annular-max}. The maximal partial sum for $g_j^0$ has $L^2$ norm at most
\[
 C\sum_{l>100J}\sum_{u\in\Z}K2^{-l/2-|u|/2}
       \Big(\sum_j\|g_j^0\|_2^2\Big)^{1/2}\lesssim(\lambda A)^{1/2}.
\]

For the boundary region $r_j<D(x)\le bR$ fix an integer $l\ge J$. Put $\Sigma_R=\{2^{-l-1}R<D\le2^{-l}R\}$ and
\[
 v_R=\sum_{r_j<\epsilon R}A_R\big(\psi_{r_j}*_y(g_j\ind_{\Sigma_R\cap\{r_j<D\}})\big).
\]
Group $\log_2R$ by residue modulo five. In each class the $\Sigma_R$ are disjoint and successive scales differ by a factor of at least $32$. With $\delta=1/8$ in \eqref{hp:projA},
\[
 \sum_R\|P_R v_R\|_1\lesssim K\sum_R\int_{\Sigma_R}
 \sum_{r_j\le2^{-l}R}(r_j/R)|g_j|\lesssim K2^{-l}A .
\]
Let $E_R$ be the union of dyadic squares of side $R$ meeting the $3R$-neighborhood of $\Sigma_R$. Then $\supp(P_R^\perp v_R)\subset E_R$. Take a maximal $2^{-l-3}R$-separated subset of $\Sigma_R$. The balls of radius $2^{-l}R/20$ about these points are disjoint, and those of radius $6R$ cover $E_R$. Hence
\[
 |E_R|\lesssim2^{2l}|\{2^{-l-2}R<D<2^{-l+1}R\}|,\qquad
 \sum_R|E_R|\lesssim2^{2l}A/\lambda .
\]
In decreasing order of scale put
\[
 n_R=\sum_{T\ge R}\ind_{E_T},\qquad
 |\{\sup_R n_R>2^{4l}\}|\lesssim2^{-2l}A/\lambda .
\]
Add these sets to the exceptional set. For every generation $\mathcal D_m$ of dyadic intervals in $\{1,\ldots,2^{4l}\}$ we claim
\begin{equation}\label{hp:menschov}
 \sum_{I\in\mathcal D_m}\left\|\sum_R\ind_{\{n_R\in I\}}P_R^\perp v_R\right\|_2^2
 \lesssim K^2 2^{-l/16}\lambda A .
\end{equation}
In the square expansion the coefficient at $R\ge S$ is $\sum_{I\in\mathcal D_m}\ind_{\{n_R\in I\}}\ind_{\{n_S\in I\}}$. It is bounded by one and constant on each dyadic square of side $S$. By the summability of $2^{-|j-k|/2}$,
\begin{equation}\label{hp:bandpairs}
 \sum_{j,k}\omega(r_j,r_k)^{1/2}|g_j(x)g_k(y)|\lesssim F(x)F(y)
\end{equation}
For $x\in\Sigma_R$ disjointness and $D(x)\le2^{-l}R$ imply
\[
 \sum_{S\le R}\int_{\Sigma_S\cap B(x,6R)}F\lesssim\lambda R^2 .
\]
If $R>S$, use \eqref{hp:crossB} with $d=1/16$ since $R\ge32S$. For $R=S$ take $d=2^{-l/8}$. The gains in the two cases are
\[
 \begin{cases}
 (r_k/S)^{1/8}\le2^{-l/8},& R>S,\\
 d^{-1/2}(r_k/R)^{1/8}\le2^{-l/16},&R=S,\ |x_1-y_1|\ge dR .
 \end{cases}
\]
For the remaining pairs use \eqref{hp:crossA} and cover the strip by $O(d^{-1})$ balls of radius $CdR$ meeting $O^c$. Thus
\[
 \int_{\Sigma_R\cap B(x,6R)\cap\{|x_1-y_1|<dR\}} F(y)\dd y
 \lesssim\lambda dR^2 .
\]
Together with \eqref{hp:bandpairs} these estimates give \eqref{hp:menschov}. Outside the discarded set, every partial sum is a prefix of the sequence
\[
 Z_i=\sum_R\ind_{\{n_R=i\}}P_R^\perp v_R,\qquad 1\le i\le2^{4l},
\]
since $n_R$ increases by one on $E_R$. By \eqref{hp:rm-prefix} the $L^2$ bound summed over $l$ is
\[
 C\sum_{l\ge J}(1+4l)K2^{-l/32}(\lambda A)^{1/2}\lesssim(\lambda A)^{1/2}.
\]

For the remaining region $bR<D(x)\le4R$ put
\[
 B_R=\{bR<D\le 4R\},\qquad
 f_R=\sum_{r_j<\epsilon R}\psi_{r_j}*_y(\ind_{B_R}g_j),\qquad
 U_R=A_R f_R .
\]
For a ball $Q_0$ of radius at least $R$ test \eqref{hp:dual-psi} against $|H|\le\ind_{Q_0}$. Take $e_j=\ind_{B_R}$ for $r_j<\epsilon R$ and restrict it to the $\epsilon R$-neighborhood of $Q_0$. By \eqref{hp:vert},
\[
 W\lesssim F\ind_{2Q_0\cap\{bR/2<D<5R\}} .
\]
Apply \eqref{hp:bandsA} to the other factor. Letting the radius tend to infinity and using the $O(J)$ overlap of the distance ranges gives
\begin{equation}\label{hp:masslocal}
 \int_{Q_0}|f_R|\lesssim\int_{2Q_0\cap\{bR/2<D<5R\}}F,\qquad
 \sum_{R\in 2^\Z}\|f_R\|_1\lesssim JA .
\end{equation}
For $s>0$ pull the sheared length function $\ell_s$ back to the original coordinates, evaluating it at $(x,y-vx)$ for a source $(x,y)$. Put
\[
 U_R^s=\int_V k_R*_v\left(\sum_{r_j<\epsilon R}\psi_{r_j}*_y\big(g_j\ind_{B_R\cap\{\ell_s<R\}}\big)\right)\dd\mu(v).
\]
If $\ell_\lambda\ge R$, the support of the corresponding term lies in $\cE$ by Lemma~\ref{hp:lem-tubes}(i). Thus $U_R^\lambda=U_R$ on $\cE^c$. We first prove
\begin{equation}\label{hp:squareM}
 \sum_{R\in 2^\Z}\|U_R^s\|_2^2\lesssim sA .
\end{equation}
Write $m_R=m_v(r_j/(4R))$ and $d(u)=|u|/(1+|u|)^6$. For $U\ge1$ the set $|R\tau_v|\le U$ is covered by $O(1+U/(r_j|\eta|))$ slope intervals of length $r_j/R$. As in \eqref{hp:alignA}, using $|\wh k(u)|^2/d(u)\lesssim(1+|u|)^{-4}$, we get
\[
 \int_{[-1,1]}\sum_j\frac{|\wh\psi(r_j\eta)\wh k(R\tau_v)|^2}{m_R\,d(R\tau_v)}\dd\nu(v)\lesssim1 .
\]
For fixed $v,j$ and intercept $y$ write
\[
 \phi_R(x)=\big(g_j\ind_{B_R\cap\{r_j<\epsilon R\}\cap\{\ell_s<R\}}\big)(x,y+vx).
\]
By Cauchy--Schwarz in $(v,j)$, the change $\xi\mapsto\xi+v\eta$ and Plancherel in the intercept,
\[
 \sum_R\|U_R^s\|_2^2\lesssim
 \int\sum_j\int_\R\sum_R m_R\int_\R d(R\xi)|\wh\phi_R(\xi)|^2\dd\xi\dd y\dd\nu(v).
\]
In view of \eqref{hp:bandsA} it suffices to prove the following bound on each line, with $g_j,F_j$ in sheared coordinates,
\begin{equation}\label{hp:shiftM}
 \sum_{R\in 2^\Z}m_R\int_\R d(R\xi)|\wh\phi_R(\xi)|^2\dd\xi
 \lesssim s\int_\R\frac{|g_j|^2}{F_j}\dd x .
\end{equation}
On this line set $\dd\gamma=F_j\dd x$, $\beta=g_j/F_j$, and write $\phi_R=e_Rg_j$. For fixed $x$ the active dyadic scales form an interval, since
\[
 e_R(x)=1\ \Longleftrightarrow\
 D/4\le R<D/b,\quad R>\max(r_j/\epsilon,\ell_s).
\]
Extend $e_R$ by zero outside the finite range $R_{\min}\le R\le R_{\max}$. Put
\[
 \Lambda_R=\bigcup_{S\le2R}\{e_S=1\}\subset\{\ell_s<2R\},\qquad
 \dd\sigma_R=e_R\beta\dd\gamma .
\]
Selected intervals meeting $\Lambda_R$ have length at most $R$. For a dyadic $I$ of length $R$, \eqref{hp:parentA} yields
\[
 m_R\gamma(I\cap\Lambda_R)
 \le s|I|+2s\sum_{\substack{I'\in\mathcal I_s\\I'\subseteq I}}|I'|\le3sR .
\]
Consequently $m_R\gamma(I\cap\Lambda_R)\le6s\,2^iR$ for every interval of length $2^iR$, $i\ge0$. Define
\[
 q(u)=(1+|u|)^{-4},\quad\wh Q_R(\xi)=q(R\xi),\quad
 \mathcal Q_R(\sigma)=\langle Q_R*\sigma,\sigma\rangle\ge0 .
\]
Integration by parts on the two half-lines gives
\[
 |Q_R(x)|\lesssim R^{-1}(1+|x|/R)^{-2},\qquad d(u)\lesssim q(u/2)-q(u).
\]
Since $m_{2R}\le m_R$, shifting the first sum by one scale gives
\begin{align*}
 &\sum_Rm_R\int_\R d(R\xi)|\wh\phi_R(\xi)|^2\dd\xi\\
 &\quad\lesssim\sum_Rm_R\big(\mathcal Q_{R/2}(\sigma_R)-\mathcal Q_R(\sigma_R)\big)\\
 &\quad\le\sum_Rm_R\big(\mathcal Q_R(\sigma_{2R})-\mathcal Q_R(\sigma_R)\big)\\
 &\quad\le\int_\R|\beta|\sum_R|e_{2R}-e_R|\,m_R\sum_{S=R,2R}|Q_R*\sigma_S|\dd\gamma .
\end{align*}
For each shifted grid $\mathcal G$ and $i\ge0$ let $M_i^{\mathcal G}\beta(x)$ be the largest $\gamma$-average of $|\beta|$ over
\[
 x\in I\cap\Lambda_R,\quad I\in\mathcal G,\quad |I|=2^iR,\quad
 \gamma(I\cap\Lambda_R)>0,\quad R_{\min}/2\le R\le R_{\max} .
\]
At $R=R_{\min}/2$, $e_R=0$ while $e_{2R}$ may be nonzero. The empty maximum is zero. Since $\Lambda_R$ increases with $R$, the sets are nested or disjoint. For $E_t=\{M_i^{\mathcal G}\beta>t\}$, the disjoint maximal members give
\[
 t\gamma(E_t)\le\int_{E_t}|\beta|\dd\gamma
 \quad\Longrightarrow\quad
 \|M_i^{\mathcal G}\beta\|_{L^2(\gamma)}\le2\|\beta\|_{L^2(\gamma)} .
\]
Decompose $Q_R$ into dyadic annuli and cover each by a grid interval of comparable size containing $x$. By the mass bound, for $x\in\Lambda_R$,
\[
 m_R\sum_{S=R,2R}|Q_R*\sigma_S|(x)
 \lesssim s\sum_{\mathcal G}\sum_{i\ge0}2^{-i}M_i^{\mathcal G}\beta(x).
\]
Now $\{e_{2R}\ne e_R\}\subset\Lambda_R$ and $\sum_R|e_{2R}-e_R|\le2$. Cauchy--Schwarz bounds the last integral by $Cs\|\beta\|_{L^2(\gamma)}^2$. This proves \eqref{hp:shiftM} and hence \eqref{hp:squareM}.

Again fix a residue class of $\log_2R$ modulo five. Take $\delta=b^8$ in Lemma~\ref{hp:lem-kernels}. At a fixed source and band the condition $\ell_s<R$ restricts only the set of slopes. Thus \eqref{hp:projA} gives
\[
 \|P_R U_R^s\|_1
 \lesssim K\delta^{-1}\int_{B_R}\sum_{r_j<\epsilon R}\frac{r_j}R|g_j|
 \lesssim K\delta^{-1}\epsilon\int_{B_R}F .
\]
Since the sets $B_R$ overlap $O(J)$ times,
\begin{equation}\label{hp:meanM}
 \sum_R\|P_R U_R^s\|_1\lesssim K\delta^{-1}\epsilon JA\lesssim A .
\end{equation}
Let $|H_{R,S}|\le1$ be constant on each dyadic square of side $\delta S$. For $R>S$ we have $R\ge32S$. For $x\in B_R$ we also have
\[
 \sum_{S<R}\int_{B_S\cap B(x,6R)}F\lesssim J\lambda R^2 .
\]
Use \eqref{hp:crossB} with $d=1/16$ and $r_k/S<\epsilon$ for the second band. By \eqref{hp:bandpairs} and $\sum_R\int_{B_R}F\lesssim JA$,
\begin{equation}\label{hp:overM}
 \sum_{R>S}\left|\int_{\R^2}H_{R,S}(P_R^\perp U_R^s)\overline{P_S^\perp U_S^s}\right|
 \lesssim K^2\delta^{-1}\epsilon^{1/8}J^2\lambda A
 \lesssim L^{-1}\lambda A .
\end{equation}
For $0<\alpha<\lambda$ the change of height in each residue class satisfies
\begin{equation}\label{hp:switchM}
 \int_{\cE^c}\sup_{T\in 2^\Z}\left|\sum_{R\ge T}(U_R^\lambda-U_R^\alpha)\right|
 \lesssim\big(1+\log(\lambda/\alpha)\big)^{3/2}A .
\end{equation}
To prove this, take consecutive heights $s<s'\le2s$ as in \eqref{hp:splitH}. Work in sheared coordinates for fixed $v,j$ and use $B_R$ also for its image. On each line of intercept $y$ put
\begin{align*}
 G_q&=\bigcup\{I\in\mathcal I_s:2^q\lambda\le\langle F_j\rangle_I<2^{q+1}\lambda\},\\
 \Phi_{j,R}&=g_j\ind_{G_q\cap\{\ell_{s'}<R\le\ell_s\}\cap B_R\cap\{r_j<\epsilon R\}} .
\end{align*}
Before splitting into residue classes, the scales retained at each point form an interval. For each dyadic interval $D'$ of length $R$ we claim
\[
 \int_{D'\cap G_q\cap\{\ell_{s'}<2R\}}F_j\lesssim 2^q\lambda R .
\]
If all the contributing intervals $I$ lie in $D'$, sum their averages. Otherwise $D'\subsetneq I$ for one such $I$. Every contributing interval $I'\in\mathcal I_{s'}$ has length at most $R$ and lies in $D'$. By \eqref{hp:parentA},
\[
 \langle F_j\rangle_{I'}\le2s'/m_v(r_j/|I|)\le4\langle F_j\rangle_I,
 \qquad F_j\le s'\le2\langle F_j\rangle_I\quad(\ell_{s'}=0).
\]
This proves the claim. Repeat the proof of \eqref{hp:shiftM} with $m_R=1$ and $\dd\gamma=\ind_{G_q} F_j\dd x$. The corresponding $\Lambda_R$ on $G_q$ lies in $\{\ell_{s'}<2R\}$. Integrate in $y$, use Plancherel in that variable and then retain the chosen residue class. We obtain
\[
 \sum_{R,j}\int_{\R^2}d(R\xi)|\wh\Phi_{j,R}(\xi,\eta)|^2\dd\xi\dd\eta\lesssim 2^q\lambda\mathcal J_q ,
\]
where $\mathcal J_q=\sum_j\int_\R\int_{G_q}|g_j|^2/F_j\dd x\dd y$ satisfies $\sum_q\mathcal J_q\lesssim A$ for this pair of heights.

For $W_{R,q}=k_R*_x\sum_j(\psi_{r_j}*_y\Phi_{j,R})$ use $\sum_j|\wh\psi(r_j\eta)|^2\lesssim1$ and $|\wh k(u)|/\sqrt{d(u)}\lesssim\min(|u|,|u|^{-1})$. Then
\[
 |\wh W_{R,q}(\xi,\eta)|\lesssim\min(|R\xi|,|R\xi|^{-1})\Big(\sum_{R',j}d(R'\xi)|\wh\Phi_{j,R'}(\xi,\eta)|^2\Big)^{1/2},
\]
and $R\le\ell_s$ places the support in $\Gamma_q$ with $d=C$, $e=N_\alpha+C$ as above. By \eqref{hp:prefixA} and \eqref{hp:ctA},
\[
 \sum_q\Big\|\sup_{T\in 2^\Z}\Big|\sum_{R\ge T}W_{R,q}\Big|\Big\|_{L^1(\cE_v^c)}
 \lesssim N_\alpha^{1/2}A ,
\]
which gives \eqref{hp:switchM} after summing over at most $N_\alpha$ steps and integrating in $v$.

We group the scales in the fixed residue class at each output point $z$. Put $\rho=b^4$, $\kappa=\lambda J^{-5}$ and $p=\dd\nu/\dd v$, extended by zero off $[-1,1]$. For $q_1=z_1-x_1$ and $v=(z_2-x_2)/q_1$ set
\begin{align*}
 V_R(z)&=\int_{R/4\le|q_1|\le R}\frac{|f_R(x)|}{R^2}p(v)\dd x,\\
 W_R(z)&=\int_{R/16\le|q_1|\le 4R}\frac{|f_R(x)|}{R^2}
          \frac{\nu([v-C_0\rho,v+C_0\rho])}{\rho}\dd x .
\end{align*}
Here $C_0$ is a large absolute constant. Let $W_R^+(z)$ be the supremum of $W_R$ over the dyadic square of side $\delta R$ containing $z$. Moving within this square changes the slope by $O(\delta)$ on the indicated support. Enlarging the integration ranges by absolute factors, changing variables to slopes and using \eqref{hp:masslocal}, we get
\[
 |U_R|\lesssim V_R,\qquad \int W_R^+\lesssim\|f_R\|_1,\qquad
 \int\sum_R W_R^+\lesssim JA .
\]
All sums in $T$ use the same finite range as $R,S$, with $\log_2 T\equiv\log_2 R\equiv\log_2 S\pmod{5}$. Set
\[
 n_R(z)=\left\lfloor\kappa^{-1}\sum_{T\ge R}W_T^+(z)\right\rfloor ,
\]
and discard $\{\sup_R n_R>J^7\}$, of measure $O(JA/(\kappa J^7))\lesssim A/\lambda$. Since $n_R$ is nondecreasing as $R$ decreases, each prefix consists of complete groups of equal index and at most one incomplete group.

For the complete groups take $\alpha=\lambda/L$. Each prefix of complete groups ends at a scale cutoff. Hence on $\cE^c$ we may replace $U_R=U_R^\lambda$ by $U_R^\alpha$ using \eqref{hp:switchM}, then remove $P_R U_R^\alpha$ using \eqref{hp:meanM}. The combined $L^1$ error is at most
\[
 C\big(1+(1+\log L)^{3/2}\big)A\lesssim LA .
\]
Pad the indices $0,\ldots,J^7$ to a power of two. For each dyadic generation $\mathcal D_m$, the cross coefficient at $R>S$ is constant on dyadic squares of side $\delta S$. Thus \eqref{hp:squareM} and \eqref{hp:overM} on the whole plane give
\[
 \sum_{I\in\mathcal D_m}\Big\|\sum_R\ind_{\{n_R\in I\}}P_R^\perp U_R^\alpha\Big\|_2^2
 \lesssim \alpha A+L^{-1}\lambda A\lesssim\lambda A/L .
\]
There are $O(\log J)=O(L)$ generations. By \eqref{hp:rm-prefix} the maximal partial sum of these projected groups has $L^2$ norm at most $CL(\lambda A/L)^{1/2}$.

In the incomplete group keep $U_R$. On $\cE^c$ the square of any partial sum within a single group is bounded by
\[
 \sum_R|U_R^\lambda|^2+C\sum_{R>S}\ind_{\{n_R=n_S\}}V_RV_S .
\]
By \eqref{hp:squareM} it remains to prove
\begin{equation}\label{hp:unfinished}
 \sum_{R>S}\int_{\{n_R=n_S\}}V_R(z)V_S(z)\dd z\lesssim\lambda A .
\end{equation}
Fix sources $x,y$ and write $z=x+q_1e_v=y+p_1e_w$. Then
\[
 |q_1|\asymp R,\quad |p_1|\asymp S,\quad R\ge32S,\qquad
 |x_1-y_1|\ge R/4-S\gtrsim R .
\]
If $|v-w|\le b$, then $|x_2-y_2-w(x_1-y_1)|\le bR$, so $w$ lies in an interval of length $O(b)$. Using $\dd z=|p_1|\dd p_1\dd w$ gives a kernel bound $CK^2b/R^2$. For $x\in\supp f_R$ we have $D(x)\le5R$. By \eqref{hp:masslocal},
\[
 \sum_{S<R}\int_{B(x,6R)}|f_S|\lesssim J\int_{B(x,12R)}F\lesssim J\lambda R^2 .
\]
This part is at most $CK^2bJ^2\lambda A\lesssim\lambda A$. For the other pairs use dyadic $b\le E\le2$ and
\[
 E\le|v-w|<2E,\qquad \dd z=\frac{|q_1p_1|}{|v-w|}\dd v\dd w .
\]
Keep $v$ fixed and put $w'=w+\tau$, $|\tau|\le\rho$. The new intersection $z'=x+q'_1e_v=y+p'_1e_{w'}$ satisfies
\begin{equation}\label{hp:perturb}
 |q'_1-q_1|=|p'_1-p_1|=\frac{|p_1\tau|}{|v-w'|}\lesssim\frac{\rho S}{E},\qquad
 z'-z=(q'_1-q_1)e_v .
\end{equation}
Define
\[
 \mathcal B_T(z')=\int_{T/8\le|z'_1-y_1|\le 2T}\frac{|f_T(y)|}{T^2}
 \frac{\nu([w'-\rho,w'+\rho])}{\rho}\dd y\qquad\left(w'=\frac{z'_2-y_2}{z'_1-y_1}\right).
\]
Let $\mathcal B_{S,E}(z';v)$ restrict this integral at $T=S$ to $E/2\le|v-w'|\le3E$. If $n_R(z)=n_S(z)$, then $\sum_{S\le T<R}W_T^+(z)<\kappa$. To compare the tests at $z'$ and $z$, take any source $\widetilde y$ in $\mathcal B_{S,E}$ with slope $\widetilde w'$ at $z'$. By \eqref{hp:perturb},
\[
 |(z'_2-z_2)-\widetilde w'(z'_1-z_1)|
 \le3E|q'_1-q_1|\lesssim\rho S,\qquad
 S/16\le|z_1-\widetilde y_1|\le4S .
\]
Thus the slope changes by $O(\rho)$. For $T\ge C_1S/b$ we have $|z'-z|\lesssim\rho T$ and the slopes contributing to $\mathcal B_T$ are bounded by $1+\rho$. With $C_0,C_1$ sufficiently large,
\[
 \mathcal B_{S,E}(z';v)\le W_S^+(z),\qquad
 \mathcal B_T(z')\le W_T^+(z)\quad(C_1S/b\le T<R).
\]
Consequently the transformed domain is contained in the following two tests, independent of $\tau$,
\begin{equation}\label{hp:testM}
 \mathcal B_{S,E}(z';v)<\kappa,\qquad
 \sum_{C_1 S/b\le T<R}\mathcal B_T(z')<\kappa .
\end{equation}
For fixed $x,y,\tau$ the change $(v,w)\mapsto(v,w')\mapsto z'$ gives
\[
 \dd z=\frac{|q_1p_1|\,|v-w'|}{|q'_1p'_1|\,|v-w|}\dd z'\asymp\dd z',\qquad
 R/8\le|q'_1|\le2R,\quad S/8\le|p'_1|\le2S .
\]
Enlarge the domain to these bounds, $E/2\le |v-w'|\le3E$ and \eqref{hp:testM}. After the Jacobian bound only $p(w'-\tau)$ depends on $\tau$. Average it before integrating in $y$, using
\[
 \frac1{2\rho}\int_{-\rho}^{\rho}p(w'-\tau)\dd\tau
 =\frac{\nu([w'-\rho,w'+\rho])}{2\rho}.
\]
For fixed $R,z',v$ let $\mathcal A(z',v)$ consist of the pairs $(S,E)$ in our finite ranges with $S<R$ satisfying \eqref{hp:testM}. The remaining part of \eqref{hp:unfinished} is bounded by
\[
 C\sum_R\int |f_R(x)|\int_{R/8\le|q'_1|\le2R}
 \frac{p(v)}{R^2}\sum_{(S,E)\in\mathcal A(z',v)}
 \mathcal B_{S,E}(z';v)\dd z'\dd x,\qquad
 v=\frac{z'_2-x_2}{q'_1}.
\]
If the set is nonempty take its least scale $S_0$. For $S<C_1S_0/b$ there are $O(J)$ choices each for $S$ and $E$. For larger $S$ use bounded overlap in $E$ and the second test at $S_0$. This gives
\[
 \sum_{(S,E)\in\mathcal A(z',v)}\mathcal B_{S,E}(z';v)
 \lesssim J^2\kappa+\sum_{C_1S_0/b\le S<R}\mathcal B_S(z')
 \lesssim J^2\kappa .
\]
Since $\dd z'=|q'_1|\dd q'_1\dd v$, the bound is $CJ^2\kappa\sum_R\|f_R\|_1\lesssim J^3\kappa A\lesssim\lambda A$. This proves \eqref{hp:unfinished} and finishes \eqref{hp:xyb} for the smooth dyadic truncations.

We now pass to arbitrary truncation radii. Set $m=\lceil12\log_2 J\rceil$, $h=2^{-m}$. Take a smooth nondecreasing function $\zeta$ equal to zero on $(-\infty,0]$ and to one on $[1,\infty)$. For $R/2\le t\le R$ introduce the odd kernel
\[
 K_{v,R,t}(s)=\frac1s\left[\zeta\left(\frac{|s|\sqrt{1+v^2}/t-1}{h}\right)-1+\vartheta(2s/R)\right].
\]
Adding this kernel to \eqref{hp:kk} with $T=R$ gives the smooth truncation at physical radius $t$. Direct differentiation gives
\begin{gather*}
 \supp K_{v,R,t}\subset\{cR\le|s|\le2R\},\\
 \|K_{v,R,t}\|_\infty+\|\partial_s K_{v,R,t}\|_1\lesssim R^{-1},
 \qquad \|\partial_s K_{v,R,t}\|_2\lesssim h^{-1/2}R^{-3/2}.
\end{gather*}
For a family $\phi=(\phi_{v,j,R})$ write
\[
 \mathcal D_{R,t}[\phi]=\int_V K_{v,R,t}*_v\Big(\sum_j\psi_{r_j}*_y\phi_{v,j,R}\Big)\dd\mu(v).
\]
On each sheared line use $\mathcal I_\lambda$ to write
\begin{equation}\label{hp:sharpdecomp}
 g_j=g_{v,j}^{\,\lambda}-\Phi_{v,j,R}+\Psi_{v,j,R}+\ind_{\{\ell_\lambda>hR\}}g_j ,
\end{equation}
where
\[
 \Phi_{v,j,R}=\sum_{\substack{I\in\mathcal I_\lambda\\|I|>hR}}\varphi_I\int_I g_j,\qquad
 \Psi_{v,j,R}=\sum_{\substack{I\in\mathcal I_\lambda\\|I|\le hR}}\Big(\ind_I g_j-\varphi_I\int_I g_j\Big).
\]

For the first two terms of \eqref{hp:sharpdecomp} let $\mathcal A(\phi)$ be the left side of \eqref{hp:hen} with $g_{v,j}^{\,s}$ replaced by $\phi_{v,j,R}$, summed also over $R$ if the input depends on $R$. If $R|\tau_v|\le V_0$ on the Fourier support of $\phi_{v,j,R}$, allowing $V_0=\infty$, we claim
\[
 \Big\|\sup_{R\in 2^\Z}\ \sup_{R/2\le t\le R}|\mathcal D_{R,t}[\phi]|\Big\|_2
 \lesssim\min(1,V_0)\,\mathcal A(\phi)^{1/2}.
\]
Put $t_{d,i}=R/2+i2^{-d-1}R$ for $0\le i\le2^d$. For fixed $R$ and finitely many bands, disjointness of the intervals gives $\|\phi_{v,j,R}\|_1\lesssim\|g_j\|_1$ for both inputs. The kernels are bounded and continuous in $t$, so Fubini and dominated convergence give continuity for almost every output point. Approximating $t$ by dyadic points and suppressing $\phi$ gives
\begin{align*}
 \Big\|\sup_{R,t}|\mathcal D_{R,t}|\Big\|_2
 &\le\Big(\sum_R\|\mathcal D_{R,R/2}\|_2^2\Big)^{1/2}\\
 &\quad+\sum_{d\ge0}\Big(\sum_R\sum_{i=1}^{2^d}
 \|\mathcal D_{R,t_{d,i}}-\mathcal D_{R,t_{d,i-1}}\|_2^2\Big)^{1/2}.
\end{align*}
For an adjacent kernel difference $Q$, monotonicity of $\zeta$, oddness and integration by parts give
\[
 \|Q\|_1\lesssim2^{-d},\qquad
 |\wh Q(\tau_v)|\lesssim\min(2^{-d}U,2^{-d},U^{-1})
 \quad(U\le R|\tau_v|<2U).
\]
The initial kernel obeys the same bounds with $d=0$. At each frequency, Cauchy--Schwarz in $(v,j)$ uses \eqref{hp:alignA} and
\[
 \sum_j\min(r_j|\eta|,(r_j|\eta|)^{-1})\lesssim1\quad(\eta\ne0).
\]
For fixed $U$ and $\tau_v\ne0$ the inequality $U\le R|\tau_v|<2U$ determines $R$. Thus for inputs independent of $R$ the square sum counts the energy only once. By Plancherel the $L^2$ bound is at most $C\mathcal A(\phi)^{1/2}$ times
\begin{align*}
 &\sum_{d\ge0}2^{d/2}\sum_{U\le V_0}\min(2^{-d}U,2^{-d},U^{-1})\\
 &\qquad\lesssim\min(1,V_0)\sum_{d\ge0}(1+d)2^{-d/2}\lesssim\min(1,V_0).
\end{align*}
For $g_{v,j}^{\,\lambda}$, \eqref{hp:hen} gives $\mathcal A\lesssim\lambda A$. In $\Phi_{v,j,R}$ each interval with $hR<|I|\le R$ is counted at most $m$ times. For $|I|=2^lR$, $l\ge1$, it is counted once at fixed $l$, and $V_0=2^{-l-1}$. Apply \eqref{hp:hen} to these subfamilies. The first two maximal terms have combined $L^2$ norm at most
\[
 C(\lambda A)^{1/2}\Big(1+\sqrt m+\sum_{l\ge1}2^{-l}\Big)\lesssim\big((1+m)\lambda A\big)^{1/2}\lesssim(L\lambda A)^{1/2}.
\]

For $\Psi_{v,j,R}$ combine the first and last blocks of \eqref{hp:splitH} at height $\lambda$. Here $\sum_q\mathcal J_q\lesssim A$. Fix $v,q,k$ and put $R=2^la$, $l\ge m$. With $L_{k,a}=a\sum_j\psi_{r_j}*_y H_{j,a}$, integration by parts gives
\[
 \sup_{R/2\le t\le R}|K_{v,R,t}*_x\partial_x L_{k,a}(x,y)|^2
 \lesssim\frac1{hR^3}\int_{|s-x|\le 2R}|L_{k,a}(s,y)|^2\dd s .
\]
Integrate in $(x,y)$ and sum in $R$. By Plancherel in $y$ and \eqref{hp:primA},
\begin{align*}
 \sum_R\Big\|\sup_{R/2\le t\le R}|K_{v,R,t}*_x\partial_x L_{k,a}|\Big\|_2^2
 &\lesssim \sum_R\frac{\|L_{k,a}\|_2^2}{hR^2}\\
 &\lesssim2^{m-2l}\sum_{a,j}\|H_{j,a}\|_2^2\\
 &\lesssim2^{-98k+m-2l}\lambda 2^q\mathcal J_q .
\end{align*}
Use \eqref{hp:ctA} with $d=e=k+l+C$ as in the support estimate after \eqref{hp:primA}. The $L^1(\cE_v^c)$ bound is
\[
 CA\sum_{k\ge0,\ l\ge m}2^{-48k+(m-l)/2}\sqrt{1+k+l}\lesssim\sqrt{1+m}\,A\lesssim LA .
\]

For the last term of \eqref{hp:sharpdecomp}, Lemma~\ref{hp:lem-tubes}(i) removes $|I|\ge R$ on $\cE_v^c$, since the horizontal shift is at most $2R$. It remains to treat $hR<|I|<R$. For each output abscissa $x$ take the first of the three grids with an interval $I_0$ satisfying
\[
 |I_0|=32R,\qquad [x-3R,x+3R]\subset I_0 .
\]
Thus $I_0$ contains each contributing $I$ in full. At intercept $y'$ let $e_j$ select the points in these intervals $I\in\mathcal I_\lambda$, $I\subset I_0$, $hR<|I|<R$, for which
\[
 2^q\lambda\le\langle F_j(\cdot,y')\rangle_{I_0}<2^{q+1}\lambda .
\]
Uniformly for $R/2\le t\le R$ the corresponding output at $x$ is bounded by
\[
 Z_{I_0,q}(y)=\frac CR\int_{I_0}\left|\sum_j\psi_{r_j}*_y(e_j g_j)(w,y)\right|\dd w .
\]
Apply \eqref{hp:mixedA} with $M_0=2^{q+1}\lambda|I_0|$. Since $|I_0|=32R$ and each $I$ occurs at most $m$ times per grid,
\begin{gather*}
 \sum_{R,I_0}\|\ind_{I_0}Z_{I_0,q}\|_2^2\lesssim2^q\lambda\widetilde{\mathcal J}_q,\\
 \widetilde{\mathcal J}_q=\sum_{R,I_0,j}\int_{I_0\times\R}
        \frac{e_j|g_j|^2}{F_j},\qquad
 \sum_q\widetilde{\mathcal J}_q\lesssim mA .
\end{gather*}
If $|y-y'|\le r_j$, \eqref{hp:vert} and \eqref{hp:sel} give
\begin{align*}
 \langle F_j(\cdot,y)\rangle_{I_0}&\ge2^{q-2}\lambda,\\
 m_v(2^{m+6}r_j/|I_0|)&\ge m_v(r_j/|I|)
 >\frac{\lambda |I|}{\int_I F_j(\cdot,y')}>2^{-q-m-6}.
\end{align*}
Hence \eqref{hp:ctA} with $d=2$, $e=m+6$ gives
\[
 \sum_q\big\|\sup_{R,I_0}\ind_{I_0}Z_{I_0,q}\big\|_{L^1(\cE_v^c)}
 \lesssim\Big((1+m)A\sum_q\widetilde{\mathcal J}_q\Big)^{1/2}\lesssim LA ,
\]
which after integration in $v$ completes \eqref{hp:xyb} for the smooth difference kernels.

The error in passing from the smooth cutoff to the hard cutoff is supported where
\[
 t<|s|\sqrt{1+v^2}\le(1+h)t .
\]
Restrict $|\Omega|\dd\sigma$ separately to the current arc and its antipodal arc, denoting either restriction by $\nu_0$. For any finite set of radii $\mathcal R$ the error on each arc is bounded by $\mathcal M_{h,\mathcal R}(|w|)$. Lemma~\ref{hp:lem-annulus} and $\|w\|_1\lesssim A$ yield \eqref{hp:xyb}.

Fix a finite atomic sum and finitely many radii. First let the dyadic scales exhaust $2^\Z$. The multiplier bound after \eqref{hp:kk} gives $L^2$ convergence. The telescoping identity identifies the limit since
\[
 \left\|\frac{\Omega(y')}{|y|^2}\ind_{\{|y|>T_1\}}\right\|_{L^2(\dd y)}
 \lesssim\|\Omega\|_\infty/T_1 .
\]
The difference and annular kernels have uniformly bounded mass. We may therefore pass to the $L^2$ limit in the frequency bands and add the two cone components for each arc at the same radius. Applying Fatou's lemma in the integral form of \eqref{hp:trimb} proves the estimate for the finite tests.

For any $\Omega\in L^1(S^1)$, $g\in L^1(\R^2)$ and $M,t>0$, a ray meets a ball of radius $M$ in an interval of length at most $2M$. Thus polar coordinates and Fubini give
\[
 \int_{B(0,M)}\int_{|y|>t}\frac{|\Omega(y')|\,|g(x-y)|}{|y|^2}\dd y\dd x
 \le\log(1+2M/t)\,\|\Omega\|_1\|g\|_1 .
\]
Thus the truncated atomic sums converge in $L^1_{\mathrm{loc}}$ at each fixed positive radius. Use integer $M\ge1$ and positive rational $t$ to obtain a common set of full measure. On this set a smaller rational radius supplies an integrable majorant near every $t>0$, so
\[
 t\longmapsto T_\Omega^tf(x)\ \text{is continuous on }(0,\infty),\qquad
 T_\Omega^*f(x)=\sup_{t\in\mathbb Q,\ t>0}|T_\Omega^tf(x)|.
\]
For a finite set of radii pass to an almost everywhere convergent subsequence of atomic sums and use Fatou's lemma. Then exhaust the positive rational radii. This proves \eqref{hp:trimb} for $f\in H^1(\R^2)$ and normalized bounded odd $\Omega$, with $L\lesssim1+\log\log(100+\|\Omega\|_\infty)$.

Finally take odd $\Omega\in L\log\log L(S^1)$ and normalize so that $\int_{S^1}|\Omega|\ell_2(|\Omega|)\dd\sigma\le1$. Put
\[
 \Omega_k=\Omega\ind_{\{2^k\le\ell_2(|\Omega|)<2^{k+1}\}},\qquad
 \mu_k=\|\Omega_k\|_1\qquad(k\ge0),
\]
so $\sum_k2^k\mu_k\le1$. Omit zero pieces. Each $\Omega_k$ is odd and $\|\Omega_k\|_\infty\le\exp(\exp(2^{k+1}))$. Since
\[
 \mu_k\log\log(100+1/\mu_k)\lesssim
 \begin{cases}
 2^k\mu_k,&\mu_k\ge 2^{-2k},\\
 \sqrt{\mu_k}\le 2^{-k},&0<\mu_k<2^{-2k},
 \end{cases}
\]
we have
\[
 \mu_k\big(1+\log\log(100+\|\Omega_k\|_\infty/\mu_k)\big)
 \lesssim 2^k\mu_k+2^{-k}.
\]
Apply \eqref{hp:trimb} to $\Omega_k/\mu_k$ at height $2^k\lambda$ and multiply by $\mu_k$. We obtain sets $E_k$ and nonnegative $Z_k$ with
\[
 |E_k|\lesssim 2^{-k}A/\lambda,\qquad
 T_{\Omega_k}^*f\le2^k\mu_k\lambda+Z_k\quad\text{on }E_k^c,\qquad
 \|Z_k\|_1\lesssim(2^k\mu_k+2^{-k})A .
\]
On the common full-measure set for $|\Omega|$ and $|f|$ the angular sum is absolutely convergent simultaneously at all positive truncation radii. Hence
\[
 T_\Omega^*f\le\sum_k T_{\Omega_k}^*f\le\lambda+\sum_kZ_k
 \qquad\text{off }\bigcup_k E_k .
\]
It follows that
\[
 |\{T_\Omega^*f>2\lambda\}|
 \le\sum_{k\ge0}|E_k|+\frac1\lambda\sum_{k\ge0}\|Z_k\|_1
 \lesssim\frac{A}{\lambda}.
\]
Restoring the Luxemburg norm of $\Omega$ gives \eqref{eq:hardy-input} and completes the proof of Theorem~\ref{thm:hardy-input}.

\section*{Declaration of AI use}
OpenAI Codex assisted with parts of the proofs, their verification and manuscript preparation.

\Needspace{8\baselineskip}
\pdfbookmark[1]{\refname}{paper.bibliography}


\begin{thebibliography}{99}
\normalsize
\setlength{\itemsep}{2pt plus 1pt}

\bibitem{Bhojak}
A.~Bhojak,
\href{https://doi.org/10.5802/crmath.633}{\emph{On sharpness of $L\log L$ criterion for weak type $(1,1)$ boundedness of rough operators}},
C. R. Math. Acad. Sci. Paris \textbf{362} (2024), 1205--1213.

\bibitem{BM}
A.~Bhojak and P.~Mohanty,
\href{https://doi.org/10.1016/j.jfa.2023.109881}{\emph{Weak type bounds for rough maximal singular integrals near $L^1$}},
J. Funct. Anal. \textbf{284} (2023), no.~10, Paper No.~109881, 27~pp.

\bibitem{BS}
A.~Bhojak and S.~Shrivastava,
\href{https://arxiv.org/pdf/2602.21888v4}{\emph{Endpoint variation and jump inequalities for rough singular integrals}},
Preprint, \href{https://arxiv.org/abs/2602.21888v4}{arXiv:2602.21888v4} (2026).

\bibitem{CZ1956}
A.~P. Calder\'on and A.~Zygmund,
\href{https://doi.org/10.2307/2372517}{\emph{On singular integrals}},
Amer. J. Math. \textbf{78} (1956), no.~2, 289--309.

\bibitem{CFWZ}
J.~Chen, D.~Fan, M.~Wang, and D.~Zheng,
\emph{Endpoint estimates for planar homogeneous singular integrals},
Preprint, \href{https://arxiv.org/abs/2612.28700}{arXiv:2612.28700} (2026).

\bibitem{ChenJiWang2026}
Y.~Chen, Z.~Ji, and X.~Wang,
\emph{An answer to Stein's open problem on weak $(1,1)$ bounds for rough maximal operators},
Preprint, \href{https://arxiv.org/abs/2612.23352v1}{arXiv:2612.23352v1} (2026).

\bibitem{Christ}
M.~Christ,
\href{https://doi.org/10.2307/1971461}{\emph{Weak type $(1,1)$ bounds for rough operators}},
Ann. of Math. (2) \textbf{128} (1988), no.~1, 19--42.

\bibitem{CRdF1988}
M.~Christ and J.~L. Rubio~de Francia,
\href{https://doi.org/10.1007/BF01393693}{\emph{Weak type $(1,1)$ bounds for rough operators, II}},
Invent. Math. \textbf{93} (1988), no.~1, 225--237.

\bibitem{CW}
R.~R.~Coifman and G.~Weiss,
\href{https://doi.org/10.1090/S0002-9904-1977-14325-5}{\emph{Extensions of Hardy spaces and their use in analysis}},
Bull. Amer. Math. Soc. \textbf{83} (1977), no.~4, 569--645.

\bibitem{Colzani1982}
L.~Colzani,
\emph{Hardy and Lipschitz Spaces on Unit Spheres},
Ph.D. Thesis, Washington University in St.~Louis, 1982.

\bibitem{DHL}
F.~Di Plinio, T.~P.~Hyt\"onen, and K.~Li,
\href{https://doi.org/10.5802/aif.3354}{\emph{Sparse bounds for maximal rough singular integrals via the Fourier transform}},
Ann. Inst. Fourier (Grenoble) \textbf{70} (2020), no.~5, 1871--1902.

\bibitem{FS72}
C.~Fefferman and E.~M.~Stein,
\href{https://doi.org/10.1007/BF02392215}{\emph{$H^p$ spaces of several variables}},
Acta Math. \textbf{129} (1972), 137--193.

\bibitem{Grafakos2014}
L.~Grafakos,
\emph{Classical Fourier Analysis},
3rd ed., Graduate Texts in Mathematics, vol.~249, Springer, New York, 2014.

\bibitem{GS}
L.~Grafakos and A.~Stefanov,
\href{https://doi.org/10.1007/978-1-4612-2236-1_10}{\emph{Convolution Calder\'on--Zygmund singular integral operators with rough kernels}},
in \emph{Analysis of Divergence} (Orono, ME, 1997), Appl. Numer. Harmon. Anal., Birkh\"auser, Boston, MA, 1999, 119--143. \href{https://grafakos.missouri.edu/preprints/grafakos_stefanov_survey.pdf}{Authors' version}.

\bibitem{Hof}
S.~Hofmann,
\href{https://doi.org/10.1090/S0002-9939-1988-0938680-9}{\emph{Weak $(1,1)$ boundedness of singular integrals with nonsmooth kernel}},
Proc. Amer. Math. Soc. \textbf{103} (1988), no.~1, 260--264.

\bibitem{Lai2025}
X.~Lai,
\emph{Weak $(1,1)$ estimate for maximal truncated rough singular integral operator},
Preprint, \href{https://arxiv.org/abs/2508.17737v3}{arXiv:2508.17737v3} (2025).

\bibitem{LaiMi2026}
X.~Lai and H.~Mi,
\emph{Failure of weak type $(1,1)$ for singular integrals with spherical Hardy space kernels},
Preprint, \href{https://arxiv.org/abs/2612.26358v1}{arXiv:2612.26358v1} (2026).

\bibitem{Latter}
R.~Latter,
\href{https://doi.org/10.4064/sm-62-1-93-101}{\emph{A characterization of $H^p(\mathbb{R}^n)$ in terms of atoms}},
Studia Math. \textbf{62} (1978), no.~1, 93--101.

\bibitem{RicciWeiss1979}
F.~Ricci and G.~Weiss,
\emph{A characterization of $H^1(\Sigma_{n-1})$},
in \emph{Harmonic Analysis in Euclidean Spaces (Proc. Sympos. Pure Math., Williams Coll., Williamstown, Mass., 1978)}, Part~1, Proc. Sympos. Pure Math., vol.~35, Amer. Math. Soc., Providence, RI, 1979, pp.~289--294.

\bibitem{Seeger1996}
A.~Seeger,
\href{https://doi.org/10.1090/S0894-0347-96-00185-3}{\emph{Singular integral operators with rough convolution kernels}},
J. Amer. Math. Soc. \textbf{9} (1996), no.~1, 95--105.

\bibitem{ST}
A.~Seeger and T.~Tao,
\href{https://doi.org/10.1007/PL00004479}{\emph{Sharp Lorentz space estimates for rough operators}},
Math. Ann. \textbf{320} (2001), no.~2, 381--415.

\bibitem{Sun}
Z.~Sun,
\emph{A counterexample to the weak $(1,1)$ conjecture for Stein's rough maximal operator},
Preprint, Hexagon 2612.02087v1 (December 14, 2026), \url{https://hexagonmath.org/2612.02087v1}.

\bibitem{Tao}
T.~Tao,
\href{https://doi.org/10.1512/IUMJ.1999.48.1784}{\emph{The weak-type $(1,1)$ of $L\log L$ homogeneous convolution operators}},
Indiana Univ. Math. J. \textbf{48} (1999), no.~4, 1547--1584.

\bibitem{Tseng2026}
Tseng,
\emph{Failure of weak type $(1, 1)$ for rough singular integrals with spherical $H^1$ kernels},
Preprint (2026), \href{https://github.com/Tseng-math/spherical-hardy-counterexample/tree/274998f25572be64bf163624763dcd10c7522625}{Tseng-math/spherical-hardy-counterexample}, commit \texttt{274998f}.

\bibitem{WZ1965}
M.~Weiss and A.~Zygmund,
\href{https://doi.org/10.4064/sm-26-1-101-111}{\emph{An example in the theory of singular integrals}},
Studia Math. \textbf{26} (1965), no.~1, 101--111.

\end{thebibliography}
\end{document}